\documentclass[11 pt]{amsart}
\usepackage[utf8]{inputenc}
\usepackage[english]{babel}
\usepackage{pifont}
\usepackage{verbatim}
\usepackage{moresize}
\usepackage{xcolor}
\usepackage[tmargin=1in,bmargin=1in,lmargin=1in,rmargin=1in]{geometry}
\usepackage[toc,page]{appendix}
\usepackage{lmodern}
\usepackage{float}
\usepackage{amsmath}
\usepackage{amssymb}
\usepackage{mathtools}
\usepackage{proof}
\usepackage{enumitem}
\usepackage{physics}
\usepackage{bigfoot}
\usepackage{tikz-cd}
\usepackage{tikz}
\usetikzlibrary{fadings}
\usetikzlibrary{shadings}
\usepackage{ifthen}
\usepackage{bm}
\usepackage{verbatim}
\usepackage{graphicx}
\usepackage{caption, subcaption}
\usepackage{amsthm}
\usepackage{braket}
\usepackage{makecell, multirow}
\usepackage{subfiles}
\usepackage{faktor}
\usepackage{xfrac}
\usepackage{simpler-wick}
\usepackage{imakeidx}
\usepackage{hyperref}
\usepackage{ulem}
\usepackage{pdflscape}
\usepackage{afterpage}
\usepackage{upgreek}
\makeindex[columns=3, title=Alphabetical Index, intoc]

\pagecolor{white}

\theoremstyle{plain}
\newtheorem{theorem}{Theorem}[section]

\newtheorem{lemma}[theorem]{Lemma}
\newtheorem{claim}[theorem]{Claim}

\newtheorem{corollary}[theorem]{Corollary}

\newtheorem{proposition}[theorem]{Proposition}

\theoremstyle{definition}
\newtheorem{definition}{Definition}[section]
\newtheorem{assumption}{Assumption}
\newtheorem*{assumption*}{Assumption}

\theoremstyle{remark}
\newtheorem{remark}{Remark}[section]

\newtheorem{example}{Example}

\newcommand{\C}{\mathbb{C}} 
\newcommand{\Hp}{\mathbb{H}} 
 
\newcommand{\D}{\mathbb{D}} 
 
\newcommand{\R}{\mathbb{R}} 
 
\newcommand{\Z}{\mathbb{Z}} 
\newcommand{\Sp}{\mathbb{S}} 
\newcommand{\N}{\mathbb{N}} 

\newcommand{\mbbP}{\mathbb{P}}

\newcommand{\Expec}{\mathbb{E}}

\newcommand{\mcalC}{\mathcal{C}}

\newcommand{\mcalF}{\mathcal{F}}

\newcommand{\mcalK}{\mathcal{K}} 
\newcommand{\mcalL}{\mathcal{L}} 
\newcommand{\mcalM}{\mathcal{M}}

\newcommand{\al}{\alpha} 
\newcommand{\be}{\beta} 
\newcommand{\ga}{\gamma} 
\newcommand{\de}{\delta} 
\newcommand{\eps}{\varepsilon} 
 
\newcommand{\ka}{\kappa} 
\newcommand{\lam}{\lambda} 
\newcommand{\om}{\omega} 
\newcommand{\si}{\sigma}

\newcommand{\Om}{\Omega} 
\renewcommand{\phi}{\varphi} 

\newcommand{\inset}[1]{\left \{ #1 \right \}}
\newcommand{\paren}[1]{\left ( #1 \right )}

\DeclareMathOperator{\diam}{diam} 
\DeclareMathOperator{\width}{width} 
\DeclareMathOperator{\height}{height}

\DeclareMathOperator{\area}{area}
\DeclareMathOperator{\length}{length}

\DeclareMathOperator{\cle}{CLE} 
\DeclareMathOperator{\dist}{dist}

\newcommand{\Pb}[1]{\mathbb{P}\left(#1 \right)}

\newcommand{\E}[1]{\mathbb{E}\left[#1 \right]}

\newcommand{\da}[1]{\abs{\di #1 }^2}
\newcommand{\dil}[1]{\abs{\di #1 }}
\newcommand{\daz}{\da{z}}

\newcommand{\diz}{\dil{z}}

\newcommand{\ind}[1]{\mathbf{1}_{#1}}
\newcommand{\ann}[1]{\mathbb{A}_{#1}}

\newcommand{\di}{\mathrm{d}} 

\newcommand{\laweq}{\overset{\text{(d)}}{=}}

\newcommand{\restr}[1]{|_{#1}} 
\newcommand{\inv}[1]{\frac{1}{#1}}

\usepackage[T1]{fontenc}
\usepackage{xcolor}

\usepackage{enumitem}
\allowdisplaybreaks

\numberwithin{equation}{section}

\theoremstyle{definition}
\newtheorem{taggeddefx}{Definition}
\newenvironment{taggeddef}[1]
 {\renewcommand\thetaggeddefx{#1}\taggeddefx}
 {\endtaggeddefx}

\newcommand{\M}{\mathcal{M}}
\newcommand{\Mtb}{\mcalM^{\mathrm{tb}}}
\newcommand{\mtb}[3]{\mcalM^{\mathrm{tb}}_{#1, #2}(#3)}

\newcommand{\Xin}{\mathring{X}}

\newcommand{\fil}[1]{\mathrm{int}(#1)}
\newcommand{\filb}[1]{\overline{\fil{#1}}}
\renewcommand{\cross}[2]{\mathrm{Cross}_{#1}(#2)}
\newcommand{\outercross}[2]{\overline{\mathrm{Cross}}_{#1}^0(#2)} 
\newcommand{\outercrossz}[2]{\overline{\mathrm{Cross}}_{#1}^z(#2)} 

\newcommand{\Sig}{\Sigma}
\newcommand{\De}{\Delta}
\newcommand{\I}{\mathrm{i}}
\newcommand{\const}{c}
\newcommand{\loopset}{\mathfrak{L}}

\newcommand{\hc}{h^{\mathrm{circ}}}

\newcommand{\amod}{\mathrm{Area}}
\newcommand{\lmod}{\mathrm{Length}}
\newcommand{\atb}{\mathrm{Area}^{\mathrm{tb}}}
\newcommand{\ltb}{\mathrm{Length}^{\mathrm{tb}}}
\newcommand{\armA}{\mathrm{A}}
\newcommand{\armE}{\mathrm{E}}

\newcommand{\xc}{X^{\mathrm{circ}}}
\newcommand{\xcyl}{X^{\mathrm{cyl}}}
\newcommand{\dcyl}{D^{\mathrm{cyl}}}

\newcommand{\sdiam}{\mathbf{\Sigma}}

\newcommand{\spiky}{\varsigma}
\newcommand{\spikytot}{\varrho}
\newcommand{\clek}{\cle_\kappa}

\newcommand{\mloop}{\mu^{\mathrm{loop}}}

\title{Conformal uniformization of the CLE carpet}
\author{JUHAN ARU, PHILÉMON BORDEREAU, STEFFEN ROHDE AND BRENT WERNESS}

\begin{document}

\begin{abstract}
	For $8/3 < \kappa \leq 4$, $\mathrm{CLE}_\kappa$ is a random collection of loops giving a geometric description of scaling limits of several 2D statistical mechanics models at criticality. The set of points that do not lie inside any loop forms a Sierpiński carpet, i.e. the complement of the interiors of a countable dense collection of pairwise disjoint Jordan loops $(\ell_i)_{i \geq 1}$ whose diameters shrink to zero. We revisit the problem of uniformizing this carpet onto a round carpet (a carpet with circular boundaries), a quest initiated by the third and fourth authors back in 2012.

    Given a Sierpiński carpet, we study suitably normalized conformal maps $f_n$ from the complement of the first $n$ closed filled-in loops $(\ell_i)_{i =1}^n$ onto a circle domain. We identify two key conditions: the square summability of the diameters of the loops $(\ell_i)_{i \geq 1}$, and a new local analogue of it. Together, they imply that $(f_n)_{n \geq 1}$ converges uniformly along a subsequence, and that any limiting map is a homeomorphism onto a round carpet. Under further geometric assumptions, satisfied by a wide family of Sierpiński carpets, the modulus of continuity of the limiting homeomorphism can also be bounded explicitly.
    
    We then show that these two conditions hold almost surely for the $\mathrm{CLE}_\kappa$ carpet, by first proving that the random variable $\sum_{\ell \in \mathrm{CLE}_\kappa} \mathrm{diam}(\ell)^2$ has finite moments of all orders, uniformly over the subdomain $U \subset \D$ in which the CLE is sampled. The local condition is then obtained by exploring the CLE around a fixed point.
    
\end{abstract}

\maketitle

\tableofcontents

\section{Introduction and main results}

\subsection{Background and overview}

It is a classical result in complex analysis that every bounded domain $U \subsetneq \C$ is conformally equivalent to a domain obtained by removing a (possibly uncountable) set of horizontal line segments from the upper half-plane \cite{grotzschParallelschlitztheoremKonformenAbbildung1931}. By contrast, conformal equivalence to \textit{circle domains}, i.e. domains whose complementary components consist of closed disks or points, is less understood. A classical theorem of Koebe \cite{koebe_abhandlungen_1920} asserts that every finitely connected domain in $\hat \C$ is conformally equivalent to a circle domain, and Koebe further conjectured that the same should hold for domains of arbitrary connectivity. More than a century later, this conjecture remains open\footnote{A proof of this result was recently announced by OpenAI \cite{openai_koebes_nodate}, although at the time when this version was written it had not been verified nor formalized.}, despite major advances over the past thirty years \cite{herronGeometryUniformQuasicircle1987, heFixedPointsKoebe1993, schrammTransboundaryExtremalLength1995, esmayliConformalUniformizationDomains2026, karafylliaUniformizationGromovHyperbolic2024}; see also \cite{ntalampekosUniformizationProblemsPlane2026} for a survey.

Mario Bonk \cite{bonkUniformizationSierpinskiCarpets2011} considered a related uniformization problem for (often empty interior) sets of the form 
\begin{equation}\label{eq:defsierp}
X=\hat\C \setminus \bigcup_{k \geq 1} \fil{\ell_k},
\end{equation}
where $(\ell_k)_{k \geq 1}$ are Jordan loops with $\diam(\ell_k) \xrightarrow[]{} 0$ as $k \to \infty$, bounding pairwise disjoint closed Jordan regions whose interiors we denote by $\fil{\ell_k}$, see Section \ref{Sec:Conformal uniformization}. Under regularity assumptions on the carpet (such as the quasidisc property of each loop), he showed existence and uniqueness of the limit of suitably normalized conformal maps 
\begin{equation}
f_n: \hat\C \setminus \bigcup_{k=1}^{n+1} \filb{\ell_k} \to \D \setminus \bigcup_{k=1}^n D_k^n, 
\end{equation}
where each $D_k^n$ is a closed round disk.

\begin{figure}
\centering
    \begin{minipage}[t]{0.48\linewidth}
        \centering 
        \includegraphics[width=.8\linewidth]{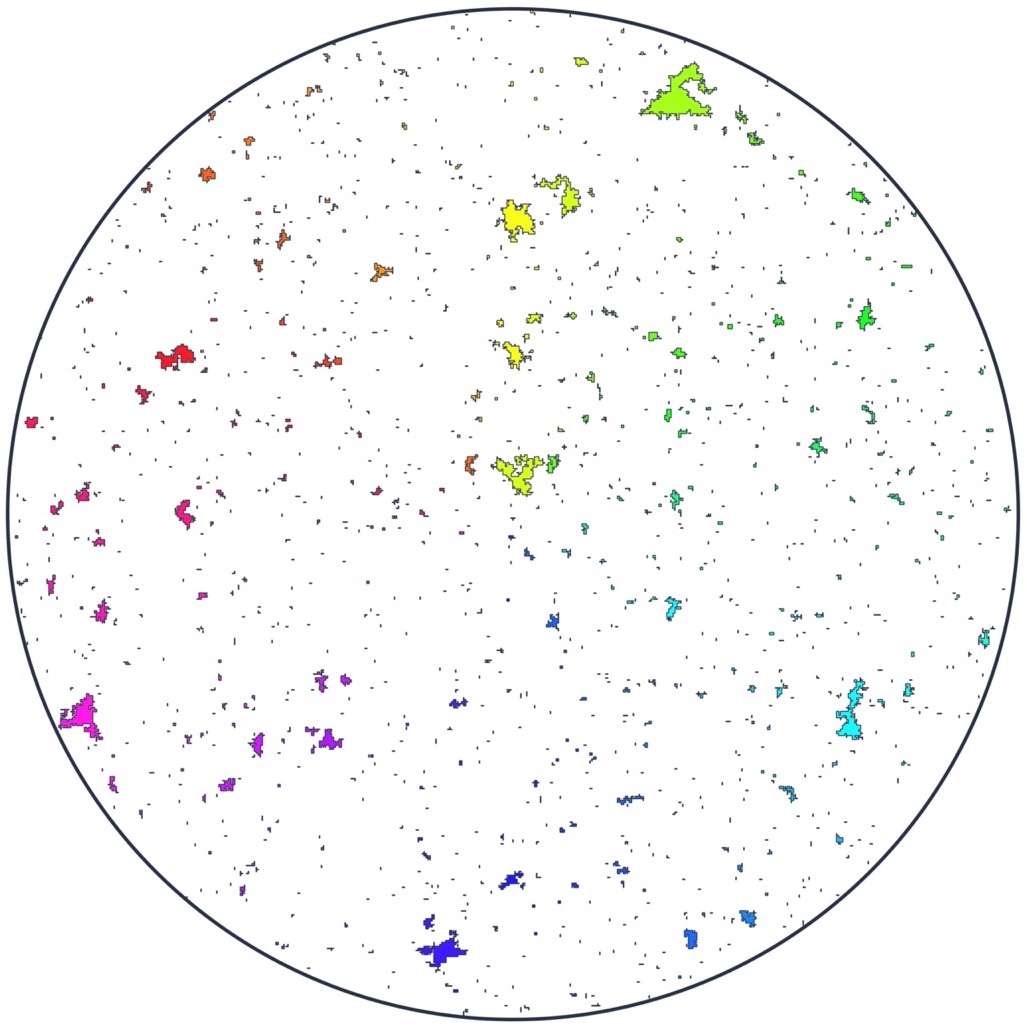}
    \end{minipage}
    \begin{minipage}[t]{0.48\linewidth}
        \centering 
        \includegraphics[width=.8\linewidth]{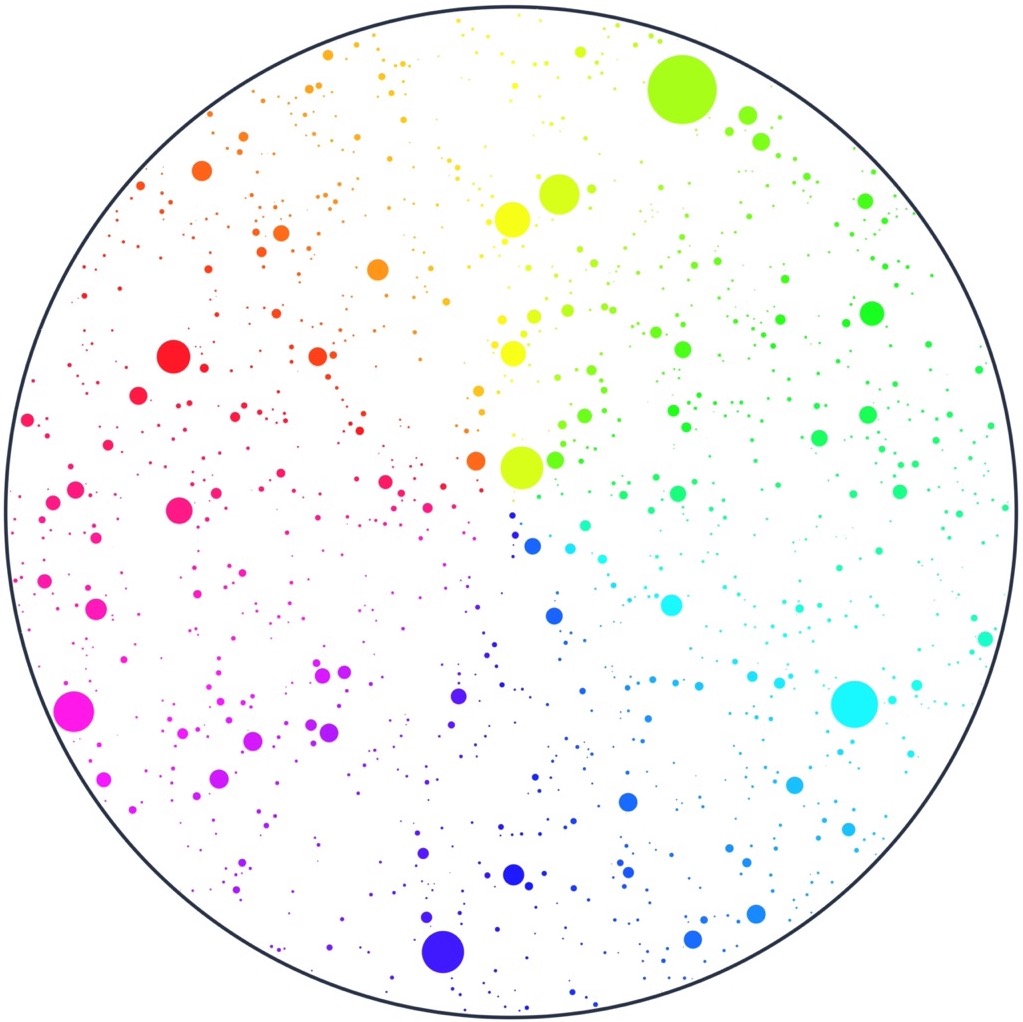}
    \end{minipage}
    \captionof{figure}{$\cle_{2.7}$ before (left) and after (right) uniformization.}
    \label{fig:cle27}

\vspace{0.1in}

    \begin{minipage}[t]{0.48\linewidth}
        \centering 
        \includegraphics[width=.8\linewidth]{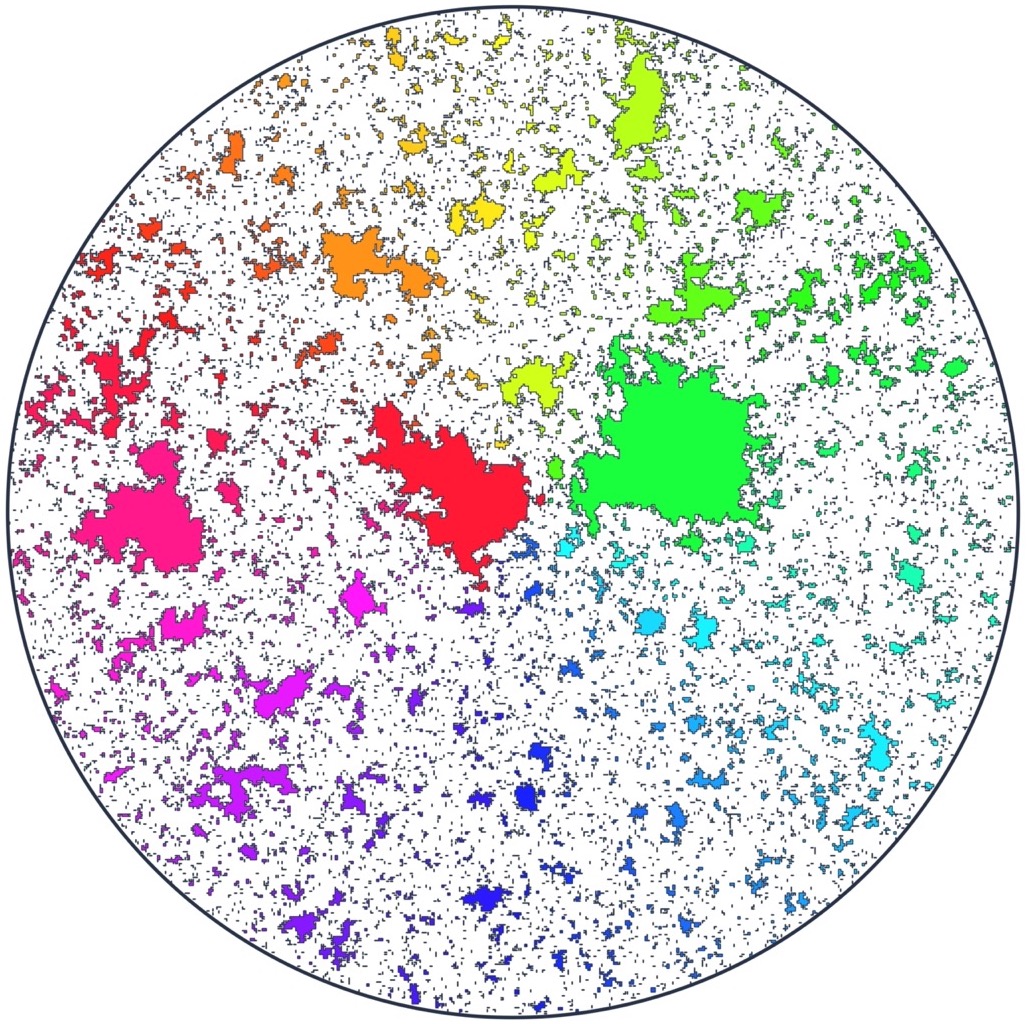}
    \end{minipage}
    \begin{minipage}[t]{0.48\linewidth}
        \centering 
        \includegraphics[width=.8\linewidth]{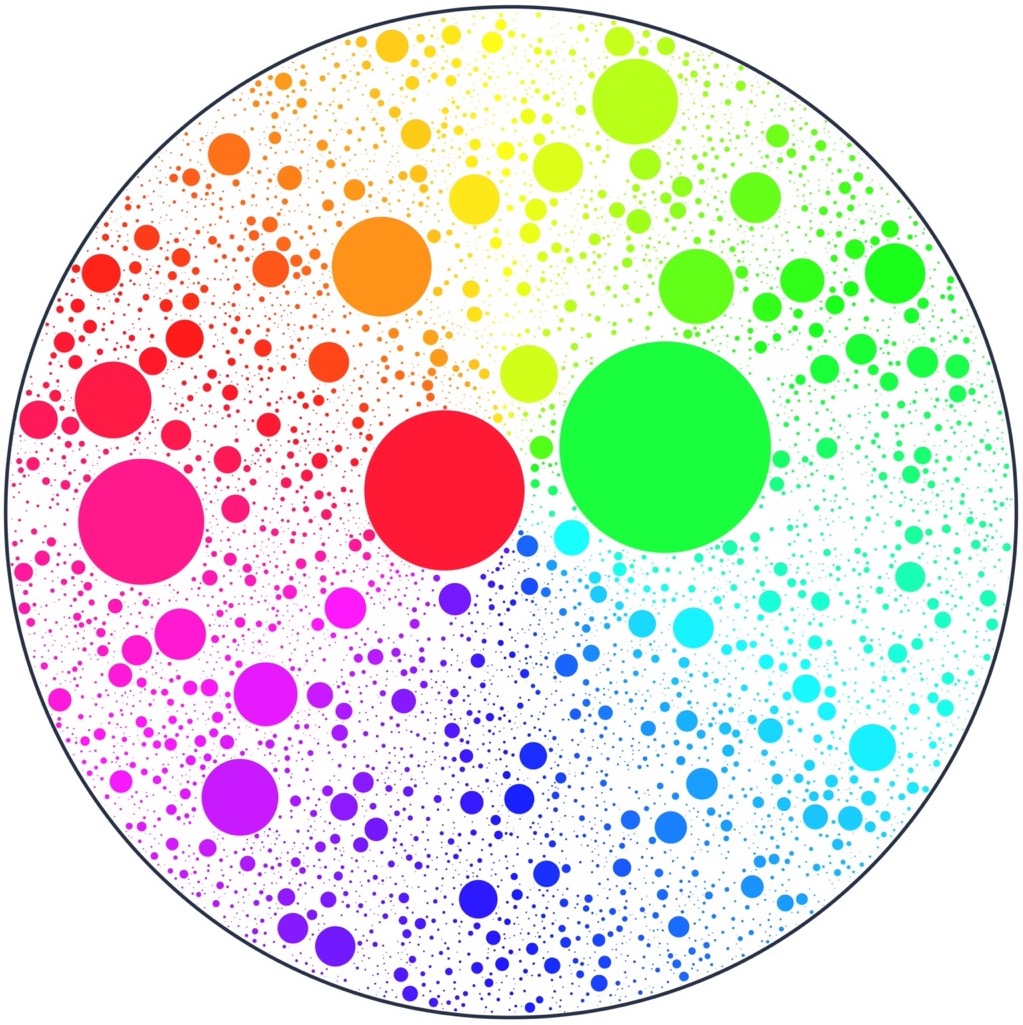}
    \end{minipage}
    \captionof{figure}{$\cle_{3}$ before (left) and after (right) uniformization.}
    \label{fig:cle3}

\vspace{0.1in}

    \begin{minipage}[t]{0.48\linewidth}
        \centering 
        \includegraphics[width=.8\linewidth]{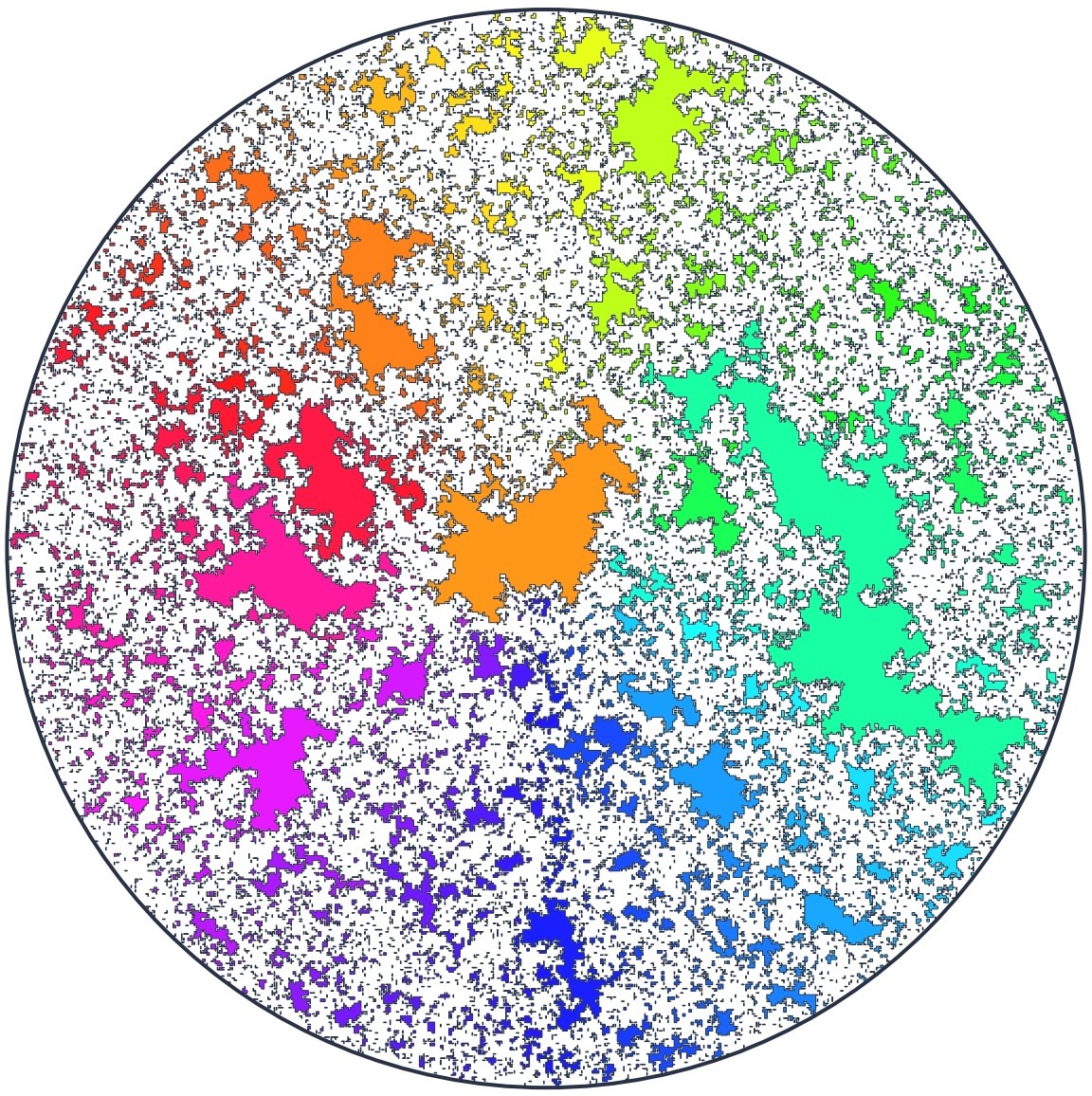}
    \end{minipage}
    \begin{minipage}[t]{0.48\linewidth}
        \centering 
        \includegraphics[width=.8\linewidth]{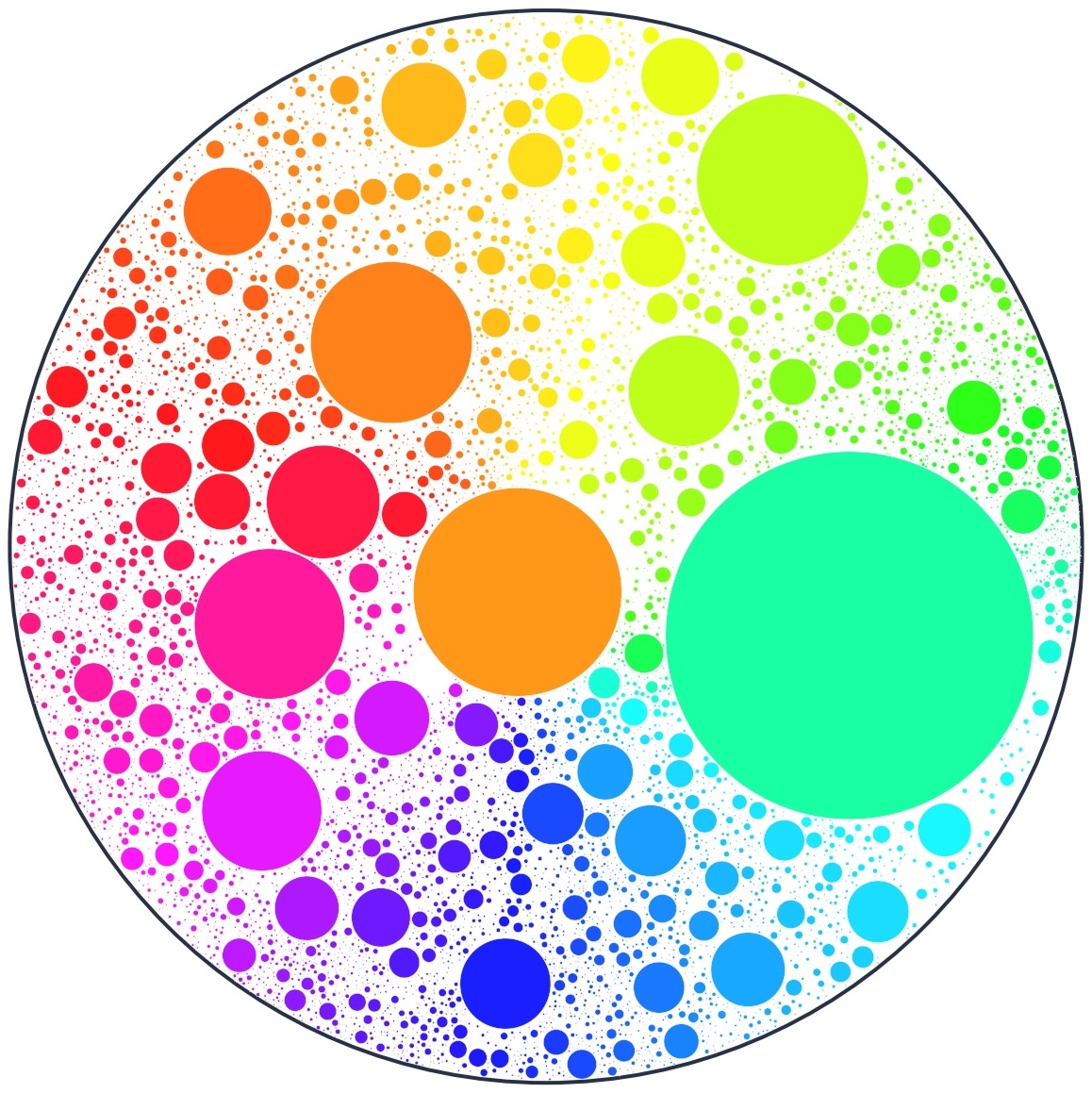}
    \end{minipage}
    \captionof{figure}{$\cle_{4}$ before (left) and after (right) uniformization.}
    \label{fig:cle4}
\end{figure}

In 2012, David Wilson did numerical experiments on closely related objects: he sampled (finite) collections of loops coming from discrete random models such as the Ising model, and circle-packed them using Ken Stephenson's circle packing program (see Figures \ref{fig:cle27}-\ref{fig:cle4} for similar simulations). By the known (and in some models only conjectured) convergence of such collections of loops to the conformal loop ensembles CLE \cite{camiaTwoDimensionalCriticalPercolation2006, benoistScalingLimitCritical2018, duminil-copinConformalInvarianceDouble2021}, this could be viewed as a numerical approximation to CLE-uniformization. The idea of conformally mapping the CLE loops to circles (or the question if this even makes sense) goes back to Rick Kenyon and others.  
Later in 2012, the third and fourth author established a weak version of CLE uniformization. They showed that what we call the global square summability (see below for a local version)
\begin{equation}\label{introGSS}
        \sum_{k=1}^{\infty} \diam(\ell_k)^2<\infty\tag{GSS}
\end{equation}
holds when considering CLE$_\kappa, 8/3<\kappa\leq4,$ and that with some further work this implies subsequential convergence of the sequence of circle domains $\D \setminus \bigcup_{k=1}^n D_k^n.$
More recently, Ntalampekos \cite{ntalampekos_potential_2020, ntalampekosConformalUniformizationPlanar2023} showed that the global square summability \eqref{introGSS} implies subsequential convergence of the sequence of inverse maps $f_n^{-1}$ to continuous (not necessarily injective) functions, and discussed properties of such limits that are reminiscent of classical conformality.

In this paper we introduce the new notion of {\it local square summability}. More precisely, we require that for every $z \in X$,
\begin{equation}\label{introLSS}
\liminf_{n \to +\infty} \inv{2^{-2n}} \sum_{k \geq 1} \diam(\ell_k \cap \ann{2^{-n-1},2^{-n}}(z))^2 < \infty. \tag{LSS}
\end{equation}
The factor $2^{2n}$ reflects the fact that the sum scales like $\lam^2$ under dilations $z \mapsto \lambda z$. 

We then show that local and global square summability together imply subsequential convergence of the $f_n$ to carpet homeomorphisms. Here injectivity of the map in fact only relies on \eqref{introGSS}, which is natural given Ntalampekos' result of subsequential convergence of $f_n^{-1}$ under that sole hypothesis.

\begin{theorem}\label{thm:introuniformiz}
    Let $X=\overline{\D} \setminus \bigcup_{k \geq 1} \fil{\ell_k}$ be a Sierpiński carpet satisfying assumptions \eqref{introGSS} and \eqref{introLSS}, and let $(f_n)_{n \geq 1}$ denote the sequence of conformal equivalences $f_n$ between $X_n=\D \setminus \bigcup_{k=1}^n \filb{\ell_k}$ and a circle domain $Y_n=\D \setminus \bigcup_{k=1}^n D_k^n$ such that $f_n(\ell_1)=\partial D_1^n$ is centered at $0$ and $f_n(1)=1$. When restricted to $X$, these maps converge uniformly along a subsequence to a homeomorphism $f:X \to Y$ where $Y$ is a round carpet.
\end{theorem}

As a key step towards proving the condition (LSS) for CLE, we obtain a version of the global square summability of $\clek$ that is uniform in the domain.

\begin{theorem}\label{thm:estimatecleintro}
    Let $8/3 < \kappa \leq 4$ and let $U \subseteq \D$ be a simply connected subdomain. There exists a universal constant $\spikytot$ independent of $U$ such that if $\om_{z,U}$ denotes the loop of a $\clek$ in $U$ surrounding $z$, then
    \[
        \E{\frac{\diam(\om_{z,U})^2}{\area(\om_{z,U})}}\leq \spikytot <+\infty,
    \]
    and consequently
    \[
        \E{\sdiam_U}\leq \spikytot \cdot \area(U) <+\infty, \quad\text{where } \sdiam_U\coloneqq\sum_{\om \in \clek(U)} \diam(\om)^2 .
    \]
    In fact, these random variables have finite moments of all orders, each uniformly bounded over $U \subset \D$.
\end{theorem}

Further results are a proof of the local square summability of $\clek$ (Proposition \ref{prop:spikypointsintro}) almost surely in the range $8/3 < \kappa \leq 4$, and quantitative estimates for the modulus of continuity of the CLE limit homeomorphisms (Theorem \ref{thm:introuniformizwithmodcont}) and the relevant CLE arm estimates (Proposition \ref{prop:armintro}).

In what follows we will unpack the results and methods further. First we explain the deterministic part of the story, i.e. the role of conditions (GSS), (LSS), Theorem \ref{thm:introuniformiz} and how to make it quantitative. Then we go into some further detail on our estimates on CLE$_\kappa$. We finish with some remarks and speculations.

\subsection{Conformal uniformization of Sierpiński carpets}\label{Sec:Conformal uniformization}

A \textit{Sierpiński carpet} is a subset $X$ of the Riemann sphere with empty interior and of the form
\[
X=\hat \C \setminus \bigcup_{k \geq 1} \fil{\ell_k},
\]
where $(\ell_k)_{k \geq 1}$ are Jordan loops bounding pairwise disjoint closed Jordan regions whose interiors we denote by $\fil{\ell_k}$, with $\diam(\ell_k)\xrightarrow[k \to \infty]{}0$. Applying a conformal equivalence $\hat \C \setminus \filb{\ell_1} \to \D$, we may and will identify $X$ with a subset of the unit disk, i.e. consider $X$ of the form $X=\overline{\D} \setminus \bigcup_{k \geq 1} \fil{\ell_k}$, $(\ell_k)_{k \geq 1}$ as above and contained in $\D$. A \textit{round carpet} is a Sierpiński carpet with all $\ell_k$, $k \geq 1$ given by circles.

Since $\mathrm{int}(X)=\emptyset$, one cannot ask for a uniformization map that is conformal on $X$ in the usual sense. On the other hand, it is a classical result of Whyburn \cite{whyburnTopologicalCharacterizationSierpinski1958} that all Sierpiński carpets are homeomorphic to one another. It was first shown in \cite{bonkUniformizationSierpinskiCarpets2011} that, under extra assumptions on the geometry of the boundary components and their relative distance, there exists a quasiconformal homeomorphism of $\hat \C$ that maps every boundary component of the carpet to a round circle. However, it is easy to see that the regularity conditions in \cite{bonkUniformizationSierpinskiCarpets2011} are almost surely not met by the $\cle$ carpet, and in fact it cannot be uniformized by a quasiconformal map on $\hat \C$ because the CLE loops are a.s. not quasicircles.

\subsubsection{A natural approximation}
A natural way to approximate a map uniformizing $X$, already employed by Bonk \cite{bonkUniformizationSierpinskiCarpets2011}, is to consider the maps $f_n$ uniformizing the finitely connected domains $X_n=\D \setminus \bigcup_{k=1}^n \filb{\ell_k}$ onto circle domains of the form $Y_n=\D \setminus \bigcup_{k=1}^n D_k^n$, where each $D_k^n$ is the closed round disk $D_k^n=\filb{f_n(\ell_k)}$. The existence of such maps again follows from Koebe’s theorem.
To analyze the subsequential convergence of the sequence $(f_n)_{n\ge1}$ and the regularity and conformality properties of a potential limiting map, one tool has proved to be of paramount importance: Schramm’s transboundary modulus, introduced in~\cite{schrammTransboundaryExtremalLength1995}.

\subsubsection{Schramm’s transboundary modulus}

The classical conformal modulus provides a conformally invariant notion of distance between two subsets of (the closure of) a domain $D$, defined in terms of the family of paths connecting them in $D$ \cite{ahlforsConformalInvariantsTopics2010}. However, when dealing with subdomains $D'$ of $D$ as in our setting, some of these paths may run through the ``holes'' (the connected components of $D\setminus D'$), and the classical modulus is no longer invariant under maps that are merely conformal on $D'$. Schramm's transboundary modulus (see Subsection~\ref{subsec:tbmod}), introduced in~\cite{schrammTransboundaryExtremalLength1995}, is a variant of the classical modulus that uses the holes of the domain and remains invariant even under conformal maps defined only outside of the holes. A natural approach to studying the convergence of the maps or of the image carpets, already present in the work of \cite{bonkUniformizationSierpinskiCarpets2011}, makes use of this conformal invariance, together with bounds relating the transboundary modulus and the classical modulus.

\subsubsection{Property \eqref{introGSS} }
We can now explain how the square summability property \eqref{introGSS} typically enters the arguments (see Section~\ref{sec:toy} for more details):
\begin{enumerate}
    \item By conformal invariance, the transboundary modulus is the same in $X_n$ and in $f_n(X_n)$;
    \item The transboundary modulus in $X_n$ (resp. in $f_n(X_n)$) can be bounded from above (resp. from below) by expressions involving the modulus in $X_n$ (resp. in $f_n(X_n)$) and the sum $\sum_{k=1}^{\infty} \diam(\ell_k)^2$;
    \item The necessary compatibility between the two sets of bounds then requires that the modulus in the image $f_n(X_n)$ is controlled from above by the modulus in $X_n$ and $\sum_{k=1}^{\infty} \diam(\ell_k)^2$.
\end{enumerate}

Using these steps, Rohde and Werness showed  the subsequential convergence of the circles $(f_n(\ell_j))$ (in the Hausdorff sense) for carpets satisfying \eqref{introGSS}. The first result in the direction of subsequential convergence of the maps under this criterion was subsequently obtained by Ntalampekos \cite{ntalampekos_potential_2020, ntalampekosConformalUniformizationPlanar2023}, who showed the existence of a limit of the inverse maps $(f_n^{-1})_{n \geq 1}$, corresponding to a map from a round packing to the Sierpiński carpet\footnote{Ntalampekos’ results are in fact formulated in the more general setting of Sierpiński packings as defined in \cite{ntalampekosConformalUniformizationPlanar2023}. Since the $\mathrm{CLE}_\kappa$ carpet is a Sierpiński carpet, we state our results in this more restrictive framework for clarity of exposition, but they can readily be rephrased in the broader context of Sierpiński packings.} that is continuous, surjective and satisfies a certain conformality condition (we refer to \cite{ntalampekosConformalUniformizationPlanar2023} for the precise definition).
However, this map is not injective in general, and Ntalampekos' sufficient conditions for injectivity are almost surely not satisfied by $\clek$ carpets (see Remark~\ref{rem:lsimplieshomeo} for a more detailed explanation).

\subsubsection{Local square summability (LSS)}\label{Sec:Local square summability}

As mentioned above, the key new tool to guarantee a limiting homeomorphism is a local analogue of \eqref{introGSS}, which we call the \textit{Local Square Summability} property (LSS).

This condition yields local equicontinuity of the maps $(f_n)_{n \geq 1},$ and combined with \eqref{introGSS}, this allows us to derive our main uniformization result Theorem \ref{thm:introuniformiz}. In the light of Whyburn’s theorem \cite{whyburnTopologicalCharacterizationSierpinski1958}, it is natural to ask to which extent the conformality of the $f_n$ is reflected in the limiting map. We will come back to this in Section~\ref{subsec:openq}, but for now let us look at improving on merely a homeomorphism in a quantitative way.

\subsubsection{Explicit modulus of continuity under uniformity assumptions}\label{subsubsec:scenarios}

\begin{figure}
    \begin{center}
        \includegraphics[scale=0.9]{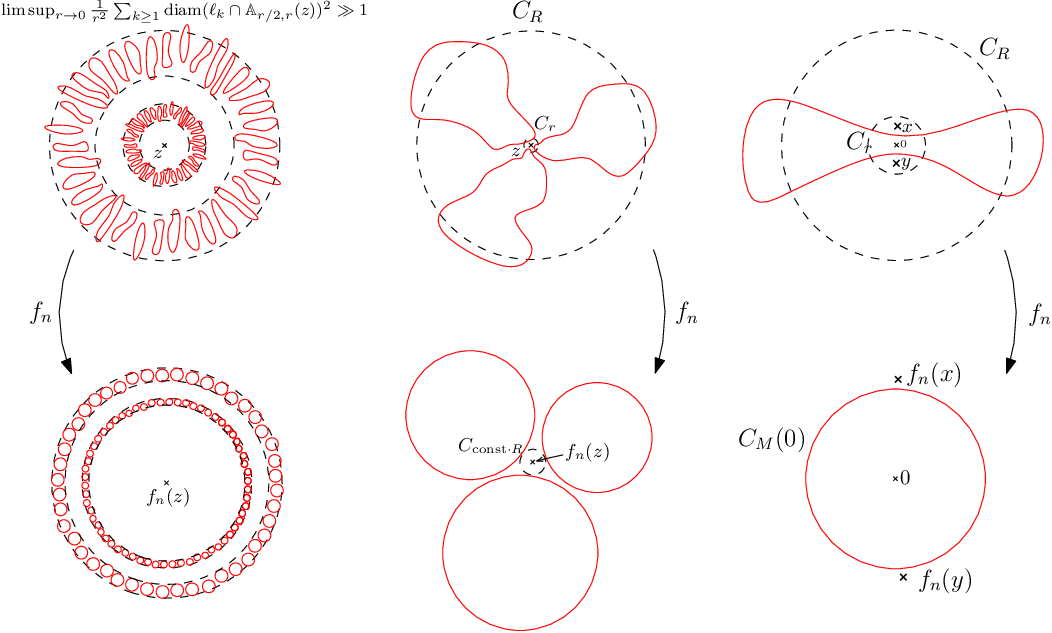}
  \end{center}
    \caption{Three scenarios that can lead to a large modulus of continuity of the limiting map: a point $z$ at which the local sum in \eqref{introLSS} is large, an annulus crossed by three loops, and an annulus crossed twice by a single loop.}
    
    \label{fig:scenarios}
    \end{figure}

Our methods also allow us to bound the modulus of continuity of the limiting map. Interestingly, there seem to be exactly three scenarios that might prevent a uniform modulus of continuity from holding:

\begin{enumerate}
    \item The $\liminf$ in property \eqref{introLSS} need not be bounded as a function of the point $z$, and the scales at which the sum is close to the $\liminf$ can be arbitrarily scarce: at points where the $\liminf$ is large, the distortion by $f_n$ tends to be large, too (see Fig.~\ref{fig:scenarios}, left, and Section~\ref{sec:toy} for a toy example). 

    \item There can be three distinct loops of $X$ that cross an annulus $\ann{r,R}$ with $R/r$ large (see Fig.~\ref{fig:scenarios}, middle). Because three disks cannot be simultaneously close to each other, the image of these three loops should "surround" a disk of radius bounded from below by $\mathrm{const}\cdot R$, resulting in an expansion by $f$ approximately equal to $R/r$ close to the center of the annulus.
    
    \item There can be bottlenecks formed by a single loop $\ell$ crossing an annulus $\ann{r,R}$ "twice" with $R/r$ large, in the sense that $\fil{\ell} \cap D_R$ has two connected components crossing $\ann{r,R}$, that are connected in $D_R$ (see Fig.~\ref{fig:scenarios}, right). Because the image of $\ell$ is a disk, if we center it at zero then two points $x$ and $y$ within distance $\leq r$ of the center of $\ann{r,R}$ may be pushed to a distance $\approx \text{const} \cdot R$ (consider for example $\ell$ given by a rectangle of dimensions $r \times R$, so that $M \approx \mathrm{const} \cdot R$ in Fig~\ref{fig:scenarios}).
\end{enumerate}

We verify that these scenarios can be uniformly controlled for a wide variety of carpets (see Assumption~\ref{assumption} and the following examples for precise statements). In particular:
\begin{itemize}
    \item For CLE, we prove that the property \eqref{introLSS} is satisfied uniformly and quantitatively: there exists a constant $\spiky$ such that the sum in \eqref{introLSS} remains $<\spiky$ at a controlled number of scales (logarithmically many), uniformly in $z \in \D$. The scenarios (2) and (3) are controlled by the decay of the corresponding arm-crossing probabilities \cite{wuAlternatingArmExponents2016, gao_up--constants_2025}, as we discuss after Proposition~\ref{prop:spikypointsintro} and prove in Section~\ref{sec:arms}.
    \item The property \eqref{introLSS} is also satisfied uniformly by a wide variety of carpets, such as carpets whose complementary components are uniformly fat, or uniform quasidisks. Furthermore, if these complementary components are uniformly relatively separated, or if their fatness constant is sufficiently close to that of the disk\footnote{In the sense of Definition~\ref{def:fatness}, which is \emph{not} the standard definition of fatness: see the discussion in Example~\ref{ex:3loops}. As an illustrative example of why these constants need to be close to those of the disk, observe that arbitrarily wide annuli may be crossed by three squares in the plane, but not by three octagons.} (see Examples~\ref{ex:3loops} and \ref{ex:bottleneck} for more precise statements) then scenarios (2) and (3) are also controlled.
\end{itemize}

Quantitative control over these assumptions gives us the following quantitative improvement over Theorem~\ref{thm:introuniformiz}:
\begin{theorem}\label{thm:introuniformizwithmodcont}
    There exist constants $c,c'$ such that if $f$ denotes any subsequential limit of the maps $(f_n)_{n \geq 1}$ of Theorem~\ref{thm:introuniformiz}, then:
    \begin{itemize}
        \item If $X$ is taken to be the $\clek$ carpet with $\kappa <4$, then there exists a constant $c_\kappa$ and a random $J \geq 1$ such that for $\abs{x-y} \leq 2^{-J}$,
        \[
            \abs{f(x)-f(y)} \leq c \paren{\log(c_\kappa \abs{\log(\abs{x-y})})}^{-1/4}.
        \]
        If $\kappa=4$, then there exists a constant $c_4>0$ such that, with $\chi(x,y)=2\inf_{\ga:x \leftrightarrow y \text{ in } X} \diam(\ga)$,
        \[
        		\abs{f(x)-f(y)} \leq c \paren{\log(c_4 \abs{\log(\chi(x,y))})}^{-1/4}.
        \]
        \item If the complementary components of $X$ are uniform quasidisks that are also uniformly relatively separated or sufficiently fat, then
        \[
            \abs{f(x)-f(y)} \leq c\paren{\abs{\log(c' \abs{x-y})}}^{-1/4}.
        \]
    \end{itemize}
\end{theorem}

\subsection{Geometric properties of Conformal Loop Ensembles}

We now turn to the discussion of the assumptions \eqref{introGSS} and \eqref{introLSS} in the context of the CLE carpet.

\subsubsection{Global square summability}
Consider $\kappa \in (8/3, 4]$, the regime in which the loops $\inset{\om_k}_{k \geq 1}$ of a $\clek$ are almost surely simple and disjoint (when this does not lead to confusion, we identify the data $\inset{\om_k}_{k \geq 1}$ of the CLE loops with the carpet $\Om$). For simplicity of the setup we work in the unit disk, which entails no loss of generality by conformal invariance.

In their unpublished work, Rohde and Werness proved that $\clek$ satisfies \eqref{introGSS} almost surely for all $8/3 < \kappa \leq 4$. In fact, they showed that the quantity $\sum_{\om \in \cle_\ka} \diam(\om)^2$ admits finite moments of all orders. This relies on the observation that, if $\om_z$ denotes the CLE loop that surrounds $z \in \D$ (existing for Lebesgue-almost all $z \in \D$), we can write
\[
\sum_{\om \in \cle_\ka} \diam(\om)^2 = \int_{\D} \frac{\diam(\om_z)^2}{\area(\fil{\om_z})} \ind{\om_z \text{ exists}} \daz.
\]
They then proceeded to show that
\begin{equation}\label{eq:cleloop}
\frac{\diam(\om_z)^2}{\area(\fil{\om_z})}
\end{equation}
has finite moments of all orders, exploiting the construction of CLE loops as outer boundaries of clusters in a Brownian loop soup, introduced by Sheffield and Werner in \cite{sheffieldConformalLoopEnsembles2012}.

In \cite{dohertySquareSummabilityCLE2025}, the same result was obtained by a different method based on the construction of $\cle$ that involves Schramm-Loewner Evolutions (SLE), for $\kappa \in (8/3,8)\setminus\inset{4}$. Whereas Rohde and Werness's argument does not apply to the range $\ka \in(4,8)$, which is a regime for $\cle$ where the Brownian construction is unavailable, it does cover the case $\kappa=4$. Taken together, these results establish square summability throughout the full CLE range $\ka \in (8/3,8)$.

We generalize and refine Rohde and Werness' argument by showing that \eqref{introGSS} holds \textit{uniformly in the domain}, i.e. that the expression in \eqref{eq:cleloop} has moments uniformly bounded in $z$ and in the domain $U \subset \D$ where the CLE is considered. This generalization is the content of Theorem \ref{thm:estimatecleintro} and is pivotal to the proof of the local property \eqref{introLSS} as explained below.

\subsubsection{Quantitative local square summability}

Since $\clek$ is conformally invariant, the sum of the squares of the diameters of the loops of a $\clek$ in $r\D$, $r>0$, has expected value a constant times $r^2$. One therefore should expect that around each point $z \in \D$, the sum
\[
\sdiam_n(z) = 2^{2n} \sum_{\om \in \clek(\D)}\diam(\om \cap \ann{2^{-n-1},2^{-n}}(z))^2
\]
behaves qualitatively like a stationary process in $n$, with relatively low dependence due to the Markovian property of CLE. Indeed, by revealing successively the loops of the CLE at decreasing scales, we can control $(\sdiam_n(z))_{n \geq 1}$ thanks to the uniform property \eqref{introGSS}, since, conditionally on the random domain determined by the loops at scale $n-1$, the loops appearing in $\sdiam_n(z)$ are distributed as an independent CLE. By carefully controlling the dependence over scales, we can thus prove that for a fixed $z$ the probability that $(\sdiam_n(z))$ remains $> \const$ over $N$ successive scales decays as $\exp(-g(c) N)$, for some $g$ with $g(c)\xrightarrow[c \to \infty]{}\infty$. A standard argument combining the union bound with discretizations and continuity allows to boost this fixed-point bound to an almost-sure result over all $z \in \overline{\D}$:

\begin{proposition}\label{prop:spikypointsintro}
    For $8/3 < \kappa \leq 4$, the $\clek$ carpet in the unit disk almost surely satisfies property \eqref{introLSS} in a uniform way: there exist a universal constant $\spiky$ and a random $J \in \N$ such that around each $z \in \overline{\D}$, for all $j \geq J$ there exists $2^j < n_j=n_j(z) \leq 2^{j+1}$ such that
    \begin{equation}
        2^{2n_j}\sum_{\om \in \clek(\D)}\diam(\om \cap \ann{2^{-{n_j}-1},2^{-{n_j}}}(z))^2 \leq \spiky. \tag{QLSS}
    \end{equation}
\end{proposition}

\subsubsection{Arm events for CLE}

Furthermore, bottlenecks or wide annuli crossed by three loops, which affect the modulus of continuity of the limiting map as outlined in Subsection~\ref{subsubsec:scenarios}, correspond respectively to the $4$-arm and $6$-arm crossing events for $\clek$. The probability of the former has been asymptotically determined (as $r \to 0$) in \cite{wuAlternatingArmExponents2016, gao_up--constants_2025} and follows a power-law decay with exponent $\xi_4(\ka)$; we establish the same decay for the six-arms with non-optimal exponent $\overline{\xi_6}(\ka)>\xi_4(\ka)$. For the values of $\ka$ such that these exponents are larger than two (which corresponds to $\ka\in(8/3,4)$, since in fact $\xi_4(4)=2$), a discretization argument allows to bound the width of the annuli that may be crossed in such a way, and yields the following properties which are necessary for Theorem~\ref{thm:introuniformizwithmodcont}:

\begin{proposition}\label{prop:armintro}
    Fix $\kappa \in (8/3,4]$. There exist constants $\be_4(\ka) \in (0,1)$, $\be_6 \in (0,1)$ independent of $\kappa$ and a random $J \geq 1$ such that almost surely, for all $z \in \D$ and $j \geq J$:
    \begin{enumerate}
        \item There are no three loops $\ell_1,\ell_2,\ell_3$ (possibly one equal to $\partial \D$) crossing $\ann{2^{-j}, 2^{-\be_6j}}(z)$.
        \item If $\kappa<4$, there is no loop $\ell$ such that $\ell \cap D_{2^{-\be_4 j}}(z)$ has two connected components crossing $\ann{2^{-j}, 2^{-\be_4j}}(z)$.
    \end{enumerate}
\end{proposition}

\subsection{Further comments and speculations}\label{subsec:openq}

We now discuss a few directions where more interesting mathematics is possibly hidden.\footnote{We apologise for the slightly non-standard vocabulary of this section, which we hope does not make it harder for experts and enthusiasts to see the content.}

\subsubsection{Conformality on carpets}

We show that our limiting map is a homeomorphism between the CLE carpet and a round carpet, and in fact satisfies an explicit modulus of continuity estimate. At each finite step of the approximation, the maps are also conformal. Next, it would be natural to try to determine the extent to which this conformality survives in the limit. However, there is no canonical notion of conformality for maps defined on sets with empty interior! 

Some aspects of conformality on carpets have been formalized through packing-conformality \cite{ntalampekosConformalUniformizationPlanar2023} or through Bonk's definition of carpet modulus \cite{bonkUniformizationSierpinskiCarpets2011}, but there is certainly room for different notions better suited to our setting.

\subsubsection{Uniqueness} Koebe's uniformization result for finitely connected domains onto circle domains \cite{koebe_abhandlungen_1920} includes a uniqueness statement: the map and the circle domain are unique up to Möbius transformations. Bonk's work also includes a uniqueness statement for sufficiently regular carpets.
This uniqueness question is also meaningful in the setting of general Sierpiński carpets, as already pointed out in \cite[Question 1.5]{ntalampekosConformalUniformizationPlanar2023}. 

As a first step, one might try to clarify the case of CLE, in terms of the uniqueness of its law either for the circle-packing itself or the map.

\subsubsection{Probabilistic connections} The aforementioned result of Whyburn \cite{whyburnTopologicalCharacterizationSierpinski1958} about homeomorphisms between Sierpiński carpets already leads to interesting consequences for CLE. Indeed, a natural question that arises when studying the relation between the Gaussian Free Field (GFF) and its level sets is whether the CLE carpet \textit{minus} its loops is still connected or path-connected. For example, when looking at convergence of excursion clusters from the metric graph GFF, the connectedness of such a set is related to the existence of macroscopically long filaments formed by microscopic clusters and not touching any macroscopic clusters or the boundary: this question was asked during the preparation of \cite{aruExcursionDecomposition2D2023}. Interestingly, this question can be easily answered using the existence of a homeomorphism between the CLE carpet and the classical Sierpiński carpet.

\begin{proposition}
    Given the loops $\inset{\om_k}_{k \geq 1}$ of a $\clek$ with $\ka \in (8/3,4]$ in the unit disk, the set $\Om' = \D \setminus \bigcup_{k \geq 1} \filb{\om_k}$ is almost surely (path-)connected.
\end{proposition}

\begin{proof}
    By \cite{whyburnTopologicalCharacterizationSierpinski1958}, $\Om$ is homeomorphic to the standard square Sierpinski carpet $S=\overline{C}\setminus\bigcup_{k\geq 1}C_k$, where $C$ is the open unit square and the $C_k$ the open squares removed in the construction. The set $S'\coloneqq C\setminus\bigcup_{k \geq 1}\overline{C_k}$ contains the horizontal and vertical lines $\inset{s}\times(0,1)$, $(0,1)\times\inset{s}$, with $s$ in the ternary Cantor set minus the endpoints of the removed intervals, and their scaled copies in the sub-carpets of the later stages; these lines form a dense connected set $T\subset S'$ in which any two points are joined by a path of length $\leq 2\abs{x-y}_1$. Concatenating such paths between rapidly convergent approximating points gives a path between any two points of $S'$; it follows that $S'$, hence $\Om'$, is path-connected.
\end{proof}

Thus understanding the uniformization onto the round carpet may have interesting probabilistic implications. Let us just mention some possible directions.

\begin{itemize}
\item From the side of Liouville Quantum Gravity (LQG), one can cut an LQG disk along the CLE loops into further LQG disks, conditionally independent given their boundary lengths \cite{millerSimpleConformalLoop2022}, and there is a notion of LQG area on the carpet itself \cite{millerExistenceUniquenessConformally2024}. What do this area and these boundary lengths become under the uniformization map, and can they lead to uniqueness in law of the uniformizing map or of the round carpet? Repeating the cutting inside each loop produces nested circle domains, whose metric structure is a further natural object to describe.
\item Another interesting link concerns the intrinsic distance between $\cle_4$ loops as discussed, for example, in \cite{wernerConformallyInvariantCLE2013, lupuRandomPseudometricGraph2018, aruExtremalDistanceConformal2022, watson_conformal_2015, kammerer_conformally_2026} \footnote{This was already asked by D. Wilson in 2012}. Is there a nice geometric way to encode these distances using the round carpet? Can one relate these distances to the transboundary modulus?
\item Finally, a more classical question would be to try to formulate conformality of maps between carpets using Brownian motion. Such an object has been defined on the classical Sierpiński carpet \cite{barlowConstructionBrownianMotion1989} and CLE$_\kappa$ gaskets for $\kappa \in (4,8)$ \cite{millerExistenceUniquenessCanonical2025}.
\end{itemize}

\subsection{Organization of the paper}

\begin{figure}
  \begin{center}
    \includegraphics[scale=0.8]{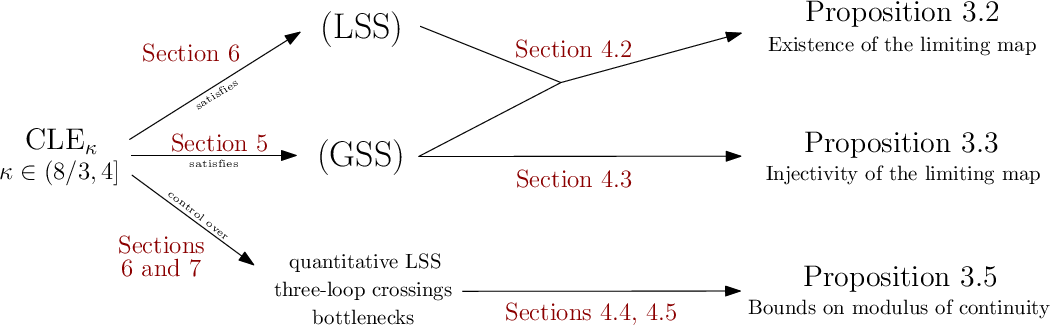}
  \end{center}
  \[
        \underbrace{\hspace{6.25cm}}_{\text{Probabilistic part}}
        \underbrace{\hspace{8cm}}_{\text{Complex analytic part}}
  \] 
\caption{Organization of the paper.}
\label{fig:orga}
\end{figure}

The paper is organized as follows (see also Fig.~\ref{fig:orga}). Section~\ref{sec:prelim} fixes the notation and collects the preliminaries on CLE, on the conformal modulus and on Schramm's transboundary modulus, together with the elementary geometric lemmas used in Sections~\ref{sec:toy} and~\ref{sec:uniformiz}. Section~\ref{sec:toy} presents three deterministic toy problems that motivate the conditions \eqref{introGSS} and~\eqref{introLSS} and illustrate the strategy of Section~\ref{sec:uniformiz}. Section~\ref{sec:uniformiz} proves the main result Theorem~\ref{thm:uniformiz}: it follows from Proposition~\ref{prop:conv} (existence of the limit under \eqref{introGSS} and \eqref{introLSS}) and Proposition~\ref{prop:inj} (injectivity under \eqref{introGSS}). It also contains the more quantitative version of the uniformization result. 
Sections~\ref{sec:globalsum} and~\ref{sec:spiky} establish \eqref{introGSS} and \eqref{introLSS} for the CLE carpet, and Section~\ref{sec:arms} establishes the arm events for CLE, i.e. Proposition~\ref{prop:armintro}. The last three sections contain the probabilistic material and estimates, while Sections \ref{sec:toy} and \ref{sec:uniformiz} are purely deterministic.

\subsection{Acknowledgements} 
We would like to thank Wendelin Werner for discussions and support of this work.
The first and second authors are supported by the Eccellenza grant 194648 of the Swiss National Science Foundation and are members of NCCR SwissMAP. The second author would like to thank Dimitrios Ntalampekos for his kind explanations of his results, Wei Qian for discussions around \cite{gao_up--constants_2025}, Émile Averous for suggesting an improvement in the proof of Lemma~\ref{lem:fattening} that yields exponential tails instead of skewed exponential, and Guillaume Blanc, Baptiste Cerclé, Rémy Mahfouf, Alex Rodriguez for many interesting discussions. The third author is supported by NSF grant DMS-2350481.

\subsection{AI statement}
AI was used for 1) proofreading: correcting mathematical and grammatical typos and mistakes, and checking consistency of the notation; 2) generating the code corresponding to the simulations in Figures~\ref{fig:cle27}, \ref{fig:cle3}, \ref{fig:cle4}; 3) providing a succinct proof for the elementary Lemma~\ref{lem:2disks} in Appendix~\ref{app:proofclaim}. It was not used for any of the other mathematical results (many of which were established and announced around early 2026, before the release of the more recent and more powerful models).

\section{Preliminaries}\label{sec:prelim}

We start by introducing relevant notation and preliminaries. Subsection~\ref{subsec:cle} concentrates the probabilistic prerequisites, while Subsections~\ref{subsec:mod} and \ref{subsec:tbmod} respectively cover the modulus and the transboundary modulus. We also collect elementary geometric lemmas in Subsection~\ref{subsec:geom} that will be useful in Sections~\ref{sec:toy} and \ref{sec:uniformiz}.

\subsection{Conventions and notation}
\begin{itemize}
    \item $\I$ denotes the imaginary unit. For real $p<q$ we write $[[p,q]]=[p,q] \cap \Z$.
	\item $\D$ denotes the open unit disk in $\C$ and $\Hp$ the open upper half-plane. For $z \in \C$ and $r,R>0$, we let $C_R(z)$ denote the circle of radius $R$ around $z$, $D_R(z)$ the closed disk of radius $R$ around $z$, and $\ann{r,R}(z)$ the closed annulus of inner and outer radii $r,R$ around $z$. When the center is $0$, we will denote $\ann{r,R}=\ann{r,R}(0)$.
	For $h>0$, we let $Z_h$ denote the cylinder $\Sp^1\times(0,h)$, where $\Sp^1\coloneqq\R/\Z$ is the circle of circumference $1$, and $R_h$ the rectangle $(0,1)\times (0,h\I)$. Given $K \subset \C$ compact, let $\width(K)$ (resp. $\height(K)$) denote the 1-dimensional Lebesgue measure of its projection onto the real (resp. imaginary) axis.

    \item A conformal map between two domains $D,D' \subseteq \C$ is an orientation-preserving holomorphic map that is globally injective. A conformal map on $D$, with $D'$ unspecified, is understood as a conformal map onto its image.
    
    \item For a curve $\eta:[0,t_\eta] \to U$ in a domain $U$ with $0 \leq t_\eta \leq + \infty$, we write $\eta_t:= \eta([0,t])$ for $t \in [0,t_\eta]$. If $\eta:[0,t_\eta] \to \overline{U}$, we abuse notation and write $\eta \subset U$ if $\eta(0,t_\eta) \subset U$, allowing $\eta(0),\eta(t_\eta) \in \partial U$. We call such an $\eta$ a curve from $\eta(0)$ to $\eta(t_\eta)$ in $U$ (notice that the direction of time in the parametrization of the curve is implicit here). If $t<t_\eta$, we write $\eta_t \subset U$ when $\eta(0,t] \subset U$.
    
    If $K_1,K_2 \subset \overline{U}$ where $U$ is a connected domain and $\eta$ is a curve in $U$ such that $\overline{U} \setminus \eta$ is disconnected with $K_1,K_2$ belonging to different connected components, then we say that $\eta$ separates $K_1$ from $K_2$.
    
    \item Let $K \subset \C$ be compact. There is a unique unbounded connected component $R$ of $\C \setminus K$, and we call $\fil{K}\coloneqq \C \setminus \overline{R}$ the filling of $K$. This is not to be confused with the topological interior, which will not appear in our paper: if $\om$ is a closed Jordan curve inside a domain $U$, then by Jordan's theorem its complement has a unique bounded connected component which in fact corresponds to $\fil{\om}$, and $\om=\partial(\fil{\om})$.
    
    When $\mcalC$ is a curve or a countable collection of curves, let $\area(\mcalC)$ be short for $\area(\fil{\mcalC})$. The Lebesgue measure of $\mcalC$ is always zero, so this should not lead to any confusion.

    \item $\loopset=\inset{\ell_k}_{k \geq 1}$ is a countable collection of disjoint Jordan curves in $\D$ that bound pairwise disjoint domains: we call such a collection a \emph{loop set}. We let $X_k \coloneqq \D \setminus \bigcup_{s=1}^k \filb{\ell_s}$, $\overline{X_k}=\overline{\D} \setminus \bigcup_{s=1}^k \fil{\ell_s}$, $X = \overline{\D} \setminus \bigcup_{s=1}^{+\infty} \fil{\ell_s}$ and $\Xin = \D \setminus \bigcup_{s=1}^{+\infty} \filb{\ell_s}$. Thus $X_k$ is the open finite approximation and $\overline{X_k}$ includes all of its peripheral curves and its outer boundary. The notation $\Xin$ denotes $X$ with all peripheral curves, including $\partial\D$, removed; it is not the topological interior of $X$. We will sometimes use the shorthand summation notation $\sum_\ell f(\ell)$ instead of $\sum_{j \geq 1} f(\ell_j)$.

    \item We will say that $X$ defined as above is \emph{locally finite} if $\diam(\ell_j) \xrightarrow[j \to \infty]{} 0$, i.e. if for all $\eps>0$, only finitely complementary components of $X$ have diameter greater than $\eps$.
    
    \item In the specific case of the CLE carpet in Sections~\ref{sec:globalsum} and \ref{sec:spiky}, we replace $X_k$ with $\Om_k$, $\ell_j$ with $\om_j$.

    \item $\Sig$ is defined as $\sum_{k \geq 1} \diam(\ell_k)^2$. When we consider a collection of Jordan curves in a subdomain $U \subset \D$, we might write $\Sig_U$ to stress the dependence on $U$.
    \item $\De, \spiky$ are other constants that will be defined throughout the paper: to simplify the expressions, we denote by $\const_I$ any constant depending on some set of parameters, indices or constants $I \subset \inset{\Sig, \De, \spiky, j,n,\dots}$ in an explicit way, although we do not keep track of this dependence.
\end{itemize}

\subsection{The Brownian loop measure and conformal loop ensembles}\label{subsec:cle}

The following reminders about the Brownian loop measure and loop soup are relevant for Sections~\ref{sec:globalsum} and \ref{sec:spiky} and can otherwise be skipped by the reader interested in Section~\ref{sec:uniformiz}.

\subsubsection{Brownian loop measure}

The Brownian loop measure $\mu_\C^{\text{loop}}$ is a measure on unrooted loops in the complex plane, introduced in \cite{lawlerBrownianLoopSoup2004} (see therein for a more precise exposition of the measure, including the $\si$-algebra on which it is considered). If $\abs{\di z}^2$ denotes the Lebesgue measure on $\C$ and $\mu_{\C, 1}^\#$ the probability measure corresponding to the law of a Brownian bridge in $\C$ from $0$ to $0$ of duration $1$, then it can be written as the pushforward of
\[
\abs{\di z}^2 \otimes \inv{4\pi t^3} \ind{t>0} \di t \otimes \mu_{\C,1}^\#,
\]
by the map $(z,t,\ga) \mapsto z+t\ga$. We choose the multiplicative factor $1/(4\pi)$ to be consistent with \cite{lawlerBrownianLoopSoup2004}, whereas other sources in the literature might set it to another value. For other domains $U \subset \C$, we may define $\mu_U^{\text{loop}}$ as the restriction of $\mu_\C^{\text{loop}}$ to loops remaining in $U$, so that the resulting family of measures satisfies a restriction property as well as the less obvious conformal invariance \cite[Proposition 6]{lawlerBrownianLoopSoup2004}. Notice also that the measures $\mu_U^{\text{loop}}$ are infinite, as they give infinite mass to loops of arbitrarily small diameter. However, for any two disjoint compact connected subsets $K_1,K_2$ of a domain $U \subsetneq \C$ (therefore with $\dist(K_1,K_2)>0$), the mass
\[
\mloop_U(K_1,K_2)= \mloop_U(\inset{\ga: \ga \cap K_1 \neq \emptyset, \ga \cap K_2 \neq \emptyset})
\]
is finite and non-zero whenever $K_1$ and $K_2$ contain more than one point.
The following lemma provides a standard way to bound the measure of Brownian loops intersecting $K_1$ and $K_2$.

\begin{lemma}\label{lem:decomploopmeas}
    Let $K_1$ and $K_2$ be piecewise smooth curves in a domain $U \subset \D$, at positive distance from one another. The following bound holds:
    \begin{align}\label{eq:decomploopmeas}
        \mloop_U(K_1,K_2) \leq -\log(p_{K_1,K_2,U}),
    \end{align}
    where $p_{K_1,K_2,U}$ is the infimum of the probabilities that a Brownian motion started at a point in $K_i$, $i=1$ or $2$ exits $U$ before hitting $K_{3-i}$.
\end{lemma}

\begin{proof}
    Given a continuous curve $\gamma:[0,t_\gamma] \to U$ with $\gamma(0)=x \in K_1$, let $N(\gamma)$ be the number of times that it crosses $K_1$ and $K_2$ in $U$, i.e. if
    \[
        T_1=0, \quad T_j \coloneqq \begin{cases} \inf \inset{t \geq T_{j-1}: \gamma(t) \in K_{2}} : j \text{ even} \\
        \inf \inset{t \geq T_{j-1}: \gamma(t) \in K_{1}}  : j \text{ odd}\end{cases},
    \]
    then $N(\gamma)$ is such that $T_{2N(\gamma)}\leq t_\gamma$ and $T_{2N(\gamma)+2}=+\infty$. The same definition extends to unrooted loops by choosing an arbitrary root. The measure of Brownian loops in $U$ intersecting $K_1$ and $K_2$ and with $N(\gamma)=n \geq 1$ can be constructed by concatenating $2n$ Brownian paths $\eta_1,\eta_1',\dots, \eta_n, \eta_n'$ sampled from the measure
    \begin{equation}\label{eq:idloops}
        \inv{n} \int_{K_1^n\times K_2^n} \prod_{i=1}^n \abs{\di x_i} \abs{\di y_i} \mu_{U \setminus K_2, x_i,y_i}(\di \eta_i) \mu_{U \setminus K_1,y_i,x_{i+1}}(\di \eta_i'),
    \end{equation}
    where $\mu_{U \setminus K_2, x_i,y_i}$ is the measure of Brownian motions in $U \setminus K_2$ that start at $x_i$ and hit $K_2$ at $y_i$ before exiting $U$, whose total mass is the Poisson kernel $H_{U \setminus K_2}(x_i,y_i)$ (and likewise for $\mu_{U \setminus K_1,y_i,x_{i+1}}$).
    The factor $1/n$ appears when considering the resulting concatenated loop $\ga$ as unrooted, to account for the fact that the same $\ga$ is counted $n$ times with different starting points on $K_1$ since it crosses $K_1$ and $K_2$ exactly $n$ times (see \cite[Proposition 2.2]{dubedatSLEFreeField2008}). Now, let
    \[
        1-p=1-p_{K_1,K_2,U}= \max_{i=1,2} \sup_{z \in K_i} \int_{K_{3-i}}H_{U \setminus K_{3-i}}(z,w) \abs{\di w},
    \]
    i.e. $p$ is the infimum of the probabilities that a Brownian motion started at a point in $K_1$ (resp. $K_2$) exits $U$ before hitting $K_2$ (resp. $K_1$). We can bound the terms in the product in \eqref{eq:idloops} using the definition of $1-p$ to obtain
    \[
        \mloop_U(\cdot \ind{N(\cdot)=n}) \leq \inv{n} (1-p)^n \cdot \max(\length(K_1), \length(K_2)) \leq \inv{n} (1-p)^n.
    \]

    It follows that
    \[
        \mloop_U(\cdot \ind{\ga \cap K_1 \neq \emptyset,\ga \cap K_2 \neq \emptyset}) = \sum_{n \geq 1} \mloop_U(\cdot \ind{N(\cdot)=n}) \leq -\log(p).\qedhere
    \]
\end{proof}

A similar bound also holds for the measure of loops that intersect two compact sets at positive distance and that do not surround one of the two sets:

    \begin{lemma}\label{lem:decayloopmeas}
    There exist positive constants $\beta,\tilde \const$ such that for all $n \geq 1, k \geq 0$, and all $z \in \overline{\D}$,
    \begin{equation}\label{eq:decayloopmeas}
        \mloop_\D(\inset{\ga: \ga \cap C_{2^{-k}}(z)\neq \emptyset, \ga \cap C_{2^{-k-n}}(z)\neq \emptyset, C_{2^{-k-n}}(z) \not\subset\fil{\ga}}) \leq \tilde \const e^{- \be n}.
    \end{equation}
    \end{lemma}

\begin{proof}
Following the same argument as in the proof of Lemma~\ref{lem:decomploopmeas}, the mass of loops crossing both circles $s$ times but not surrounding $C_{2^{-k-n}}(z)$ can be bounded by an expression as in \eqref{eq:idloops} by restricting each $\mu_{\D \setminus C_{2^{-k-n}}, x,y}, x \in C_{2^{-k}}, y \in C_{2^{-k-n}}$ to the event that the trace of the paths does not surround $C_{2^{-k-n}}(z)$:
\begin{align}\label{eq:idloops2}
        &\mloop_\D(\inset{\ga: \ga \cap C_{2^{-k}}(z)\neq \emptyset, \ga \cap C_{2^{-k-n}}(z)\neq \emptyset, C_{2^{-k-n}}(z) \not\subset\fil{\ga}}, N(\ga)=s) \nonumber\\
        &\quad\leq \inv{s} \int_{(C_{2^{-k}} \times C_{2^{-k-n}})^s} \prod_{i=1}^s \abs{\di x_i} \abs{\di y_i} \mu_{\D \setminus C_{2^{-k-n}}, x_i,y_i}(\di \eta_i) \mu_{\D \setminus C_{2^{-k}},y_i,x_{i+1}}(\di \eta_i') \ind{C_{2^{-k-n}}(z) \not\subset \fil{\eta_i}\cup \fil{\eta_i'}} \\
        &\quad\leq \inv{s}(1-p)^s \nonumber
    \end{align}
    where $p$ is the infimum of the probabilities that a Brownian motion started on $C_{2^{-k}}$ or $C_{2^{-k-n}}$ exits $\D$ or makes a loop around $z$ before hitting the other circle. Thus
    \begin{equation}\label{eq:idloops3}
        \mloop_\D(\inset{\ga: \ga \cap C_{2^{-k}}(z)\neq \emptyset, \ga \cap C_{2^{-k-n}}(z)\neq \emptyset, C_{2^{-k-n}}(z) \not\subset\fil{\ga}}) \leq -\log(p).
    \end{equation}
    We now bound this probability from below. By monotonicity (or the restriction property) of the Brownian loop measure, we may replace $\D$ with $D_3(z)$, and translate to assume that $z=0$. Now consider a BM in $3 \D$ started on $C_{2^{-k}}$. To reach $C_{2^{-k-n}}$, it must successively hit $C_{2^{-2i}}, k \leq 2i<k+n$, and at each such hitting time the Brownian motion has a probability $q>0$ (independent of $i$, by scaling) of realizing a loop in $D_{2^{-2i+1}} \setminus D_{2^{-2i-1}}$ before hitting $C_{2^{-2i-1}}$, which would result in the loop surrounding $C_{2^{-k-n}}(0)$. Therefore, the probability that it reaches $C_{2^{-k-n}}$ but does not surround $C_{2^{-k-n}}(0)$ is bounded above by $c(1-q)^{n/2}$. We conclude the desired exponential bound from \eqref{eq:idloops3} (using $-\log(p) \leq 2(1-p)$ for $p$ close enough to $1$).
\end{proof}

\subsubsection{Brownian loop soup and Conformal Loop Ensembles}\label{Sec:Brownian loop soup and Conformal Loop Ensembles}

In a simply connected domain $U \subsetneq \C$, for any $\al>0$, one may sample a Poisson point process $\mcalL$ with respect to the measure $\al \mu_U^{\text{loop}}$, commonly called the Brownian loop soup. For a given realization of $\mcalL$, we say that two loops $\ga, \ga'$ belong to the same cluster if there exists $\ga_1, \dots, \ga_n$ in $\mcalL$ with $\ga\cap\ga_1\neq\emptyset, \ga_1\cap\ga_2\neq\emptyset, \dots, \ga_n \cap \ga' \neq \emptyset$. When $\al>1/2$, $\mcalL$ has only one cluster almost surely; but when $\al \leq 1/2$, which is called the subcritical regime, there are infinitely many disjoint clusters \cite{sheffieldConformalLoopEnsembles2012}, and their closures constitute a countable collection of disjoint closed sets, some of which might be nested. The outer boundaries of the outermost elements of this collection then form a family of non-nested disjoint Jordan loops, which is called a Conformal Loop Ensemble (CLE) with parameter $\ka=\ka(\al)$. We will denote this family by $\cle_\ka(U)$, with $\ka$ an algebraic expression of $\al$ (the reason for this notation comes from another construction of CLE: for every $\ka \in (8/3,4]$, the loops of $\cle_\ka$ are Schramm--Loewner evolution curves with parameter $\ka$).

The fact that $\mu_U^{\text{loop}}$ gives infinite mass to the set of loops surrounding a given point implies that every fixed point $z \in U$ almost surely lies in the filling $\fil{\ell}$ of some loop $\ell$ of the CLE. However, for a given realization there are exceptional points that do not lie inside any loop: we call the set of those points $U \setminus \bigcup_{\ell \in \cle_\ka(U)} \fil{\ell}$ the CLE carpet; equivalently, this is the closure of the union of the loops in $U$.

It can be checked from this definition and the properties of the Brownian loop measure that CLE satisfies two important properties. First, it is conformally invariant, meaning that if $f:U \to U'$ is a conformal equivalence between simply connected domains $U,U' \subsetneq \C$, then the images under $f$ of the loops of a CLE in $U$ are distributed like a CLE in $U'$ (with the same $\ka$). Second, it satisfies a Markov property: if $\tilde U \subset U$, define $\tilde U^*$ as the random set obtained by removing from $\tilde U$ the filling of the loops of a CLE in $U$ that do not remain in $\tilde U$. Then, the conditional law of the remaining loops inside $\tilde U$ given $\tilde U^*$ is equal to the law of a CLE inside (the connected components of) $\tilde U^*$.

In the setting above and with $K_1,K_2$ disjoint compact subsets of $U$, we denote by $\cross{\mcalL}{K_1,K_2}$ the event that there exists a cluster $\mcalC$ in $\mcalL$ that crosses $K_1$ and $K_2$, i.e. $\mcalC \cap K_1 \neq \emptyset, \mcalC \cap K_2 \neq \emptyset$, or equivalently that there exists $\ga_1, \dots, \ga_n$ in $\mcalL$ with $K_1\cap\ga_1\neq\emptyset, \ga_1\cap\ga_2\neq\emptyset, \dots, \ga_n \cap K_2 \neq \emptyset$. Since for $\al \leq 1/2$ almost surely no cluster boundary intersects the boundary of the domain, by the Markov property the probability that there is a cluster $\mcalC$ such that $\overline{\mcalC}$ crosses $K_1$ and $K_2$ but $\mcalC$ does not is zero. In particular, when considering a $\clek(U)$ constructed from a subcritical loop soup, the event that a loop in $\clek(U)$ intersects $K_1$ and $K_2$ but no cluster in the loop soup crosses $K_1$ and $K_2$ has probability zero.

\subsection{Elementary geometric lemmas}\label{subsec:geom}

Before introducing the main complex analytic tool (transboundary modulus), we collect elementary geometric lemmas which will be important to our analysis.

\subsubsection{Geometry of disks}

The following two lemmas will be useful to get lower bounds on the transboundary modulus.

\begin{figure}[!ht]
	   \centering
	   \includegraphics[scale=0.6]{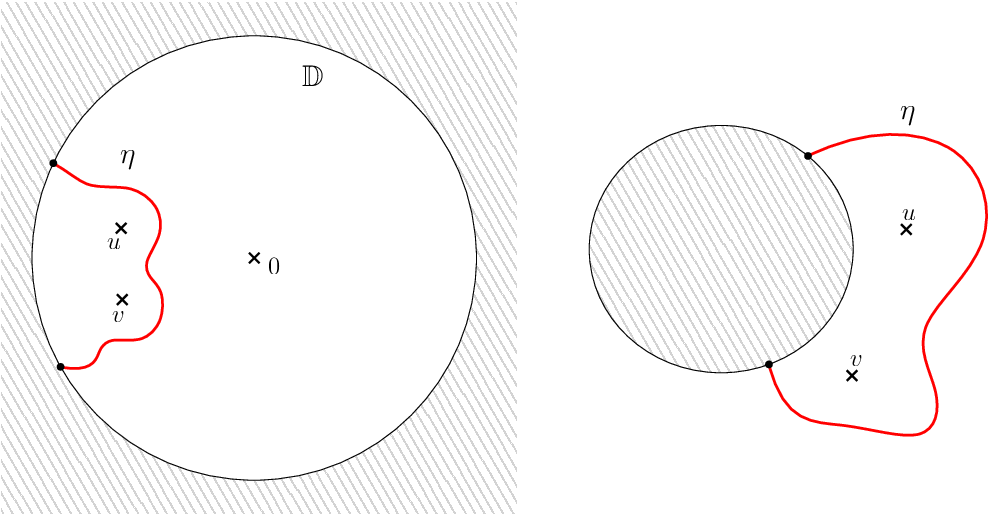}
     \caption{Sketch of the situations in Lemma~\ref{lem:1disk}: in both cases the diameter of the red curve is bounded below by $\abs{u-v}/5$.}
     \label{fig:1disk}
\end{figure}
\vspace{0.1in}

\begin{lemma}[Travelling outside of a disk]\label{lem:1disk}
    In the following situations (see Figure~\ref{fig:1disk})
    \begin{enumerate}
        \item $U=\D$, $u,v \in \overline{\D}$, and $\eta \subset U$ is a path with endpoints on $\partial \D$ that separates $u,v$ from $0$ in $\overline{U}$;
        \item $D \subset \D$ is a closed disk, $U=\C \setminus D$, $u,v \in \overline{U}$ and $\eta \subset U$ is a path with endpoints on $\partial D$ that separates $u,v$ from $\infty$ in $\overline{U}$;
    \end{enumerate}
    we have that
    \[
    \diam(\eta)>\abs{u-v}/5.
    \]
\end{lemma}

\begin{figure}[!ht]
	   \centering
	   \includegraphics[scale=0.6]{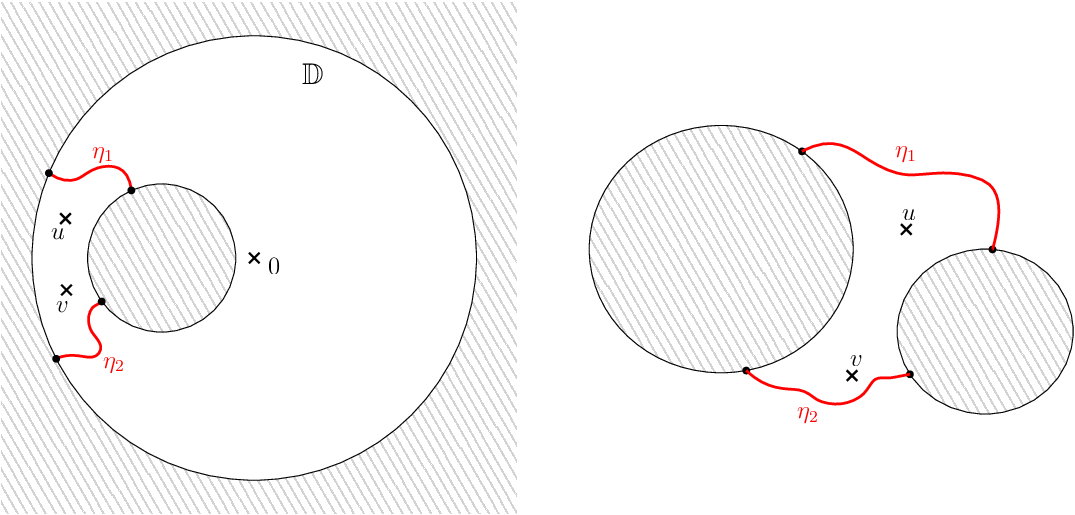}
     \caption{Sketch of the situations in Lemma~\ref{lem:2disks}: in both cases the maximum diameter of the two red curves is bounded below by $\const \cdot \abs{u-v}^2$.}
     \label{fig:2disks}
\end{figure}
\vspace{0.1in}

\begin{lemma}[Travelling outside of two disks]\label{lem:2disks}
    Consider the following configurations of points and separating paths (see Figure~\ref{fig:2disks}).
    \begin{enumerate}
        \item $D \subset \D \setminus \inset{0}$ is a closed disk, $U\coloneqq\D\setminus D$, $u,v \in \overline{U}$ and $\eta_1,\eta_2 \subset U$ are paths with one endpoint on each of $\partial \D$ and $\partial D$, that separate $u,v$ from $0$ in $U$ (i.e. that $u,v$ lie in a connected component of $\overline{U} \setminus (\eta_1\cup\eta_2)$ that doesn't contain $0$);
        \item $D,D' \subset \D$ are disjoint closed disks, $U\coloneqq\C \setminus (D\cup D')$, $u,v \in \overline{U}\cap \D$ and $\eta_1,\eta_2 \subset U$ are paths with one endpoint on each of $\partial D$ and $\partial D'$, that separate $u,v$ from $\infty$ in $U$.
    \end{enumerate}
    There exists a universal $\const>0$ such that
    \[
    \max(\diam(\eta_1), \diam(\eta_2))>\const \cdot \abs{u-v}^2.
    \]
\end{lemma}

Note that there is no clear analogue of these lemmas for three disks, since they can be arranged in a way that each pair intersects at one point, which already separates the region inside from infinity.

The following lemma bounds the number of disks that can cross a fixed annulus. It is a property satisfied more generally by $\tau$-fat sets; see Definition~\ref{def:fatness}.
\begin{lemma}\label{lem:fatcrossnb}
    Let $D_1, \dots, D_n$ be disjoint disks each crossing an annulus $\ann{1-\de,1}(z)$, i.e. such that each $D_i$ intersects both complementary components of $\ann{1-\de,1}(z)$. Then there exists $N=N_{\de}$ such that $n \leq N$.
\end{lemma}

\begin{proof}
    The proof is adapted from \cite[Lemma 8.5]{bonkUniformizationSierpinskiCarpets2011} and included for completeness.
    One first easily checks that for $D$ a disk, $z \in D$ and $r<\diam(D)/2$,
    \begin{equation}\label{eq:diskfat}
        \area(D \cap D_r(z)) \geq \inv{4} \area(D_r(z)).
    \end{equation}
    For $i=1, \dots, n$, pick $x_i \in D_i \cap D_{1-\de}(z)$. Since $D_i$ crosses $\ann{1-\de,1}(z)$, it must hold that $\diam(D_i)>\de$. Using \eqref{eq:diskfat} then gives
    \[
        \area(D_{\de/2}(x_i) \cap D_i) \geq \inv{4} \area(D_{\de/2}(x_i)) = \inv{16} \pi \de^2.
    \]
    Since the sets $(D_{\de/2}(x_i) \cap D_i)_{i=1}^n$ are pairwise disjoint and contained in $D_1(z)$,
    \[
        \pi = \area(D_1(z)) \geq \sum_{i=1}^n \area(D_{\de/2}(x_i) \cap D_i) \geq \inv{16} \pi \de^2n,
    \]
    which implies that $n \leq N$ with $N=\lceil  16/(\de^2) \rceil$.
\end{proof}

\subsubsection{Lower bound on length of curves away from loops}

Recall that we work throughout with $\loopset$ a countable collection of disjoint Jordan curves in $\D$ that bound pairwise disjoint domains, and $X=\overline{\D} \setminus \bigcup_{\ell \in \loopset} \fil{\ell}$. $X$ is furthermore called locally finite if for any $\eps>0$ there are finitely many $\ell$ with $\diam(\ell)>\eps$.

\begin{definition}[Separation constant]\label{def:sep}
    For $K\subset X \setminus \partial \D$ a connected compact set, let $\De_K^n=\De^n(K,\loopset)$ be the supremum of all $\de>0$ such that for all $n$-tuples of distinct loops $(\ell_{i})_{i=1}^n$, whenever $\gamma$ is a closed curve in $\D^\circ \setminus K$ that separates $K$ and $\partial \D$, then $\ga \setminus \paren{\bigcup_{i=1}^n\filb{\ell_i}}$ contains a connected component of diameter at least $\de$.
\end{definition}

\begin{proposition}\label{prop:finsepconst}
    If $X$ is locally finite and $K$ contains more than a point, then $\De_K^n>0$ for all $n \geq 1$.
\end{proposition}

\begin{proof}
    For $n \geq 1$, let $S_1$ be the set of loops with diameter greater than $\diam(K)/(2n)$, which is thus finite by the local finiteness assumption. Let $\de_{S_1}^n$ be the separation constant relative to $S_1$, i.e. the supremum of all $\de>0$ such that for all $n$-tuples of loops $(\ell_{i})_{i=1}^n \subset S_1$ (not necessarily disjoint), whenever $\gamma$ is a closed curve in $\D^\circ \setminus K$ that separates $K$ and $\partial \D$, then $\ga \setminus \paren{\bigcup_{i=1}^n\filb{\ell_i}}$ contains a connected component of diameter at least $\de$: finiteness of $S_1$ implies that $\de_{S_1}^n>0$. Continue now inductively to define $S_{j+1}$ as the union of $S_j$ with the set of loops with diameter greater than $\de_{S_j}^n/(2n)$, and $\de_{S_{j+1}}^n$ the separation constant relative to $S_{j+1}$, which is strictly positive by finiteness of $S_{j+1}$.
    
    We claim that $\De_K^n \geq \min(\de_{S_n}^n, \diam(K))/(2n)$. Indeed, consider $\ell_1, \dots, \ell_n \in \loopset$ (not necessarily disjoint), ordered by decreasing diameter w.l.o.g., and $\ga$ a closed curve in $\D^\circ \setminus K$ that separates $K$ and $\partial \D$, so that in particular $\diam(\ga) \geq \diam(K)$.
   
    If $\diam(\ell_1)<\diam(K)/(2n)$, which means in particular that all $\ell_i, 1 \leq i \leq n$ have diameter $< \diam(K)/(2n)$, then the diameter $\de$ of the largest connected component of $\ga \setminus \paren{\bigcup_{i=1}^n\filb{\ell_i}}$ must be such that $\de \geq \diam(K)/(2n)$ by the union bound or pigeonhole principle. Otherwise if $\diam(\ell_1)\geq \diam(K)/(2n)$ and thus $\ell_1 \in S_1$, then either $\diam(\ell_2)<\de_{S_1}^n/(2n)$, in which case again $\de \geq \de_{S_1}^n/(2n)$ by the union bound, or $\ell_2 \in S_2$. Iterating this argument concludes that either $\de \geq \de_{S_j}^n/(2n) \geq \de_{S_n}^n/(2n)$ at some step $j\leq n$, or at the end that $\ell_1, \dots, \ell_n \in S_n$, which implies $\de \geq \de_{S_n}^n$ by definition.
\end{proof}

\subsection{Conformal modulus}\label{subsec:mod}

The following subsections review notions of conformal modulus and transboundary modulus. These prerequisites are relevant for Section~\ref{sec:uniformiz} and can be skipped by the reader interested only in Sections~\ref{sec:globalsum} and \ref{sec:spiky}.

Consider an open set $U \subseteq \C$ and let $\Gamma$ be a set of locally rectifiable curves in $U$. For a Borel-measurable function $\rho: U \to [0,+\infty)$, we define
\[
\lmod_\rho(\gamma)\coloneqq\int_\gamma \rho \diz, \quad \quad \amod(\rho) \coloneqq \iint_{U} \rho^2 \daz,
\]
where $\diz$ is the arclength measure induced by the Euclidean metric on $\ga$. We also set $\lmod_\rho(\gamma)=+\infty$ when $\gamma$ is not rectifiable.
We say that $\rho$ is admissible for the modulus of $\Gamma$ if $\lmod_\rho(\ga)\geq 1$ for all $\ga \in \Gamma$. We now define the modulus
\[
\M_U(\Gamma) \coloneqq \inf_{\rho \text{ admissible}} \amod(\rho).
\]
When $S_1, S_2$ are disjoint connected subsets of $\overline{U}$, we define $\Gamma_U(S_1, S_2)$ as the set of open curves in $U$ having one endpoint in $S_1$ and the other in $S_2$, and 
\[
\M_U(S_1,S_2) \coloneqq \M_U(\Gamma_U(S_1,S_2)).
\]
If $\Gamma,\Gamma'$ are two path families in $U$ such that any $\gamma \in \Gamma$ contains a subcurve $\ga' \in \Gamma'$, then it is easy to see that $\M_U(\Gamma) \leq \M_U(\Gamma')$. In particular, in the setting above, if $S_2'$ is a connected subset of $\overline{U}$ disjoint from $S_1$ and containing $S_2$, then
\begin{equation}\label{eq:compmod}
\M_U(S_1,S_2) \leq \M_U(S_1,S_2').
\end{equation}

We recall the well-known property of conformal invariance of the modulus (see for instance \cite[Chapter 4]{ahlforsConformalInvariantsTopics2010} for a detailed exposition):

\begin{proposition}
    Let $U \subset \C$ be an open set and $\Gamma$ a set of rectifiable curves in $U$. For any conformal map $f:U \to f(U)$, we have
    \[
        \M_U(\Gamma)=\M_{f(U)}(f(\Gamma)).
    \]

\end{proposition}

Recall that $R_h$ is the rectangle $(0,1)\times(0,h\I)$ and $Z_h=\Sp^1 \times(0,h)$ is the cylinder. The following proposition is standard (see also \cite[Chapter 4]{ahlforsConformalInvariantsTopics2010}).

\begin{proposition}\label{prop:mod}
    Let $U \subset \C$ be a Jordan domain. The following statements hold:
    \begin{enumerate}
        \item\label{prop:hsq} If $x_1, x_2, x_3, x_4$ are distinct points on $\partial U$ listed in counterclockwise order, then there exist a unique $h >0$ and a unique conformal map $f:U \to R_{h}$ such that $f(x_1)=0, f(x_2)=1, f(x_3)=1+h\I, f(x_4)=h\I$. Furthermore, if $(x_1,x_2)$ (resp. $(x_3,x_4)$) denotes the arc of $\partial U$ from $x_1$ to $x_2$ (resp. from $x_3$ to $x_4$) counterclockwise, then
        \[
        \inv{h}=\M_U((x_1,x_2), (x_3, x_4)).
        \]
        \item If $\ell$ is a Jordan curve in $U$, then there exist a unique $h >0$ and a conformal map (unique up to postcomposition with a rotation) $f:U \setminus \filb{\ell} \to Z_h$ such that $f(\partial U) = \Sp^1 \times \inset{0}$ and $f(\ell) = \Sp^1 \times \inset{h}$. Furthermore, 
        \[
        \inv{h} = \M_{U \setminus \filb{\ell}}(\ell, \partial U).
        \]
    \end{enumerate}
\end{proposition}

The following lemma provides a useful comparison between the conformal modulus and Euclidean distance.

\begin{lemma}\label{lem:frommodtodisk}
    Let $K \subset (1/e)\D$ be a nondegenerate compact connected set containing $0$, and let $M$ be the largest integer such that $K \subset e^{-M}\D$. It holds that
    \[
        \frac{2\pi}{\M_\D(K, \partial \D)}-3 \leq M \leq \frac{2\pi}{\M_\D(K, \partial \D)}.
    \]
\end{lemma}

\begin{proof}
    First, given that $K \subset e^{-M}\D$, by the comparison principle~\eqref{eq:compmod}, $\M_\D(K, \partial \D) \leq \M_\D(e^{-M} \partial \D, \partial \D)$. Since the annular domain $\ann{e^{-M},1}(0)$ is conformally equivalent (under $\log/(2\pi)$) to $\Sp^1 \times (0,M/(2\pi))$, item (2) from Proposition~\ref{prop:mod} implies that
    \[
        \M_\D(K, \partial \D) \leq \M_\D(e^{-M} \partial \D, \partial \D) = \frac{2 \pi}{M}.
    \]
    For the other bound, we use that $K \not\subseteq e^{-M-1}\D$. As $K$ is connected, we must have $K \cap e^{-M-1} \partial\D \neq \emptyset$: up to rotating the disk, assume that it is the point $e^{-M-1}$ that lies in this intersection. By \cite[4-11]{ahlforsConformalInvariantsTopics2010} and conformal invariance,

    \[
    \M_\D(K, \partial \D) \geq \M_\D([0,e^{-M-1}], \partial \D) = \M_{\C \setminus \overline{\D}}([e^{M+1},+\infty), \partial \D).
    \]
    This modulus is computed in \cite[Section 4]{ahlforsConformalInvariantsTopics2010}, for instance by combining equations (4-14) and (4-21) therein:

    \[
        \M_{\C \setminus \overline{\D}}([e^{M+1},+\infty), \partial \D) \geq \frac{4\pi}{\log(16 \cdot e^{2(M+1)})} \geq \frac{2 \pi}{M+3}.
    \]
    The statement follows from rearranging the two bounds.

\end{proof}

\subsection{Schramm's transboundary modulus}\label{subsec:tbmod}

We now review the definition of Schramm's transboundary modulus. Consider as before an open domain $U \subseteq \C$, $\Gamma$ a set of curves in $\C$, and $\loopset$ a finite collection of Jordan curves in $U$ that bound pairwise disjoint Jordan subdomains. We say that $(\rho, (\rho_\ell)_{\ell \in \loopset})$, where $\rho:X \coloneqq U \setminus \bigcup_{\ell \in \loopset} \filb{\ell} \to [0,+\infty)$ is Borel-measurable and $(\rho_\ell)_{\ell \in \loopset} \subset [0,+\infty)$, is admissible for the transboundary modulus of $\Gamma$ if for all $\ga \in \Gamma$,
\[
\ltb_{(\rho, (\rho_\ell)_{\ell \in \loopset})}(\ga)\coloneqq \int_{\gamma \cap X} \rho \diz + \sum_{\ell \in \loopset} \rho_\ell \ind{\gamma \cap \filb{\ell} \neq \emptyset} \geq 1,
\]
whenever $\ga\restr{X}$ is locally rectifiable (and $\ltb_{(\rho, (\rho_\ell)_{\ell \in \loopset})}(\ga)=+\infty$ otherwise).
We then define the transboundary modulus
\begin{equation}\label{def:mtb}
\Mtb_{X}(\Gamma)=\inf_{(\rho, (\rho_\ell)_{\ell \in \loopset}) \text{ admissible}} \atb_U(\rho, (\rho_\ell))
\coloneqq\inf_{(\rho, (\rho_\ell)_{\ell \in \loopset}) \text{ admissible}} \iint_{X} \rho^2 \daz + \sum_{\ell \in \loopset} \rho_\ell^2.
\end{equation}

We define $\Mtb_{X}(S_1,S_2)$ as before (the corresponding path families are independent of $\loopset$). It is important here that the paths in the family $\Gamma(S_1,S_2)$ are open: otherwise if $S_1 = \ell, S_2 = \ell'$, the transboundary modulus of the set of closed paths joining $S_1$ and $S_2$ is bounded above by $1/2$, choosing the admissible metric $\rho_\ell = \rho_{\ell'}=1/2$, $\rho\equiv0$ and $\rho_{\ell''}=0$ for $\ell''\notin\inset{\ell,\ell'}$, independently of the geometry of $U$.

When $D \subset U$, it will be very convenient to consider the transboundary modulus restricted to metrics having support in $D$, i.e. where admissible metrics are of the form $(\rho, (\rho_\ell)_{\ell \in \loopset})$ with $\rho$ having support in $D$ and $\rho_\ell=0$ if $\filb{\ell} \cap D = \emptyset$: we will denote this modulus as $\mtb{D}{X}{\Gamma}$, so that the previous modulus corresponds to $\mtb{U}{X}{\Gamma}$: we will sometimes write it in this way to emphasize the domain in which admissible metrics can be supported.

The first fundamental result is conformal invariance of the transboundary modulus.

\begin{proposition}[Conformal invariance of transboundary modulus]\label{prop:confinftbmod}
    Let $U,U'$ be Jordan domains of $\C$, and $\loopset$ a finite collection of Jordan curves in $U$ bounding pairwise disjoint Jordan subdomains. Suppose $\Gamma$ is a path family in $U$ and $f:U \to U'$ is a homeomorphism that is conformal on $X=U \setminus \bigcup_{\ell \in \loopset} \filb{\ell}$. Set $X'= U' \setminus \bigcup_{\ell \in \loopset} \filb{f(\ell)}$ and $\Gamma'=f(\Gamma)$. Then
    \[
        \mtb{U}{X}{\Gamma} = \mtb{U'}{X'}{\Gamma'}.
    \]
\end{proposition}

\begin{remark}
Conformal invariance is here stated in a weaker form than in \cite[Section 1.1]{schrammTransboundaryExtremalLength1995} but is sufficient for our purposes. We will apply Proposition~\ref{prop:confinftbmod} with $X$ a finitely-connected domain as in the statement (of the form $U \setminus \bigcup_{\ell \in \loopset} \filb{\ell}$, with $U \subset \C$ a Jordan domain and $\loopset$ a finite collection of Jordan curves in $U$ bounding pairwise disjoint Jordan subdomains), and $\phi$ a conformal map on $X$ that maps every boundary component of $X$ to a circle, the existence of which is provided by Koebe's theorem\ \cite{koebe_abhandlungen_1920}. In this situation, $\phi$ can be extended to a homeomorphism on $\overline{X}$, and then inside each bounded complementary component of $X$ since those are assumed to be Jordan regions, by Schoenflies' theorem. This yields a map $f$ which is a homeomorphism on $U$ and to which the Proposition can be applied.
\end{remark}

\begin{proof}
    Given a transboundary metric $(\rho, (\rho_\ell)_{\ell \in \loopset})$ admissible for $\mtb{U}{X}{\Gamma}$, define the metric $(\rho', (\rho_{f(\ell)}')_{\ell \in \loopset})$ as follows:
    \[
        \rho'(f(x)) = \rho(x) \abs{f'(x)}^{-1} \; \forall x \in X, \qquad \rho_{f(\ell)}' = \rho_\ell \; \forall \ell \in \loopset.
    \]
    We claim that this metric is admissible. The contribution from the discrete weights is clearly the same, and admissibility for the continuous part $\rho'$ follows from
    \[
        \int_{f(\ga) \cap f(X)} \rho'(z') \abs{\di z'} =\int_{f(\ga) \cap f(X)} \rho(f^{-1}(z')) \abs{f'(f^{-1}(z'))^{-1}} \abs{\di z'} =\int_{\ga \cap X} \rho(z) \diz.
    \]
    Moreover, we claim that $\atb_{U'}(\rho', (\rho_{f(\ell)}'))=\atb_U(\rho, (\rho_\ell))$. This is again clear for the discrete part, and follows for the continuous part from conformality of $f$ on $X$:
    \[
        \iint_{f(X)} (\rho')^2(z') \abs{\di z'}^2
        = \iint_{f(X)} \rho^2(f^{-1}(z')) \abs{f'(f^{-1}(z'))}^{-2} \abs{\di z'}^2
        =\iint_{X} \rho^2(z) \daz.
    \]
    This shows that $\mtb{U'}{X'}{\Gamma'}\leq \mtb{U}{X}{\Gamma}$. A symmetric argument with $f^{-1}$ establishes the reverse inequality and the Proposition follows.
\end{proof}
The following two properties will also be useful in our analysis, in particular the second which says loosely speaking that the modulus is additive over path families that are contained in disjoint subsets of $U$ and use disjoint families of loops in $\loopset$.

\begin{proposition}\label{prop:tbmodprop}
    In the above setting, it holds that
    \begin{enumerate}[label=\ref*{prop:tbmodprop}.\arabic*]
        \item \label{modcomp} \textbf{Comparison principle}: if $\Gamma, \Gamma'$ are two path families in $U$ such that any $\gamma \in \Gamma$ contains a subcurve $\ga' \in \Gamma'$, then
        \[
        \mtb{U}{X}{\Gamma} \leq \mtb{U}{X}{\Gamma'}.
        \]
        \item \label{modadd} \textbf{Additivity principle}: if $\Gamma, \Gamma'$ are two path families such that there exist $D,D' \subset U$ disjoint with $\ga \cap U \subset D$ for all $\ga \in \Gamma$ (resp. $\ga'  \cap U\subset D'$ for all $\ga' \in \Gamma'$), and no $\ell \in \loopset$ is s.t. $\filb{\ell}$ intersects both $D$ and $D'$, then
        \[
            \mtb{U}{X}{\Gamma \cup \Gamma'} = \mtb{D}{X}{\Gamma} + \mtb{D'}{X}{\Gamma'}.
        \]
    \end{enumerate}
\end{proposition}

\begin{proof}
    The first item is immediate: a metric $(\rho, (\rho_\ell))$ that is admissible for $\mtb{U}{X}{\Gamma'}$ is also admissible for $\mtb{U}{X}{\Gamma}$.

    For the second item, given a metric $(\rho, (\rho_\ell))$ admissible for $\mtb{U}{X}{\Gamma \cup \Gamma'}$, the metric $(\tilde \rho, (\tilde \rho_ \ell))$ defined by $\tilde \rho = \rho \ind{D \cup D'}$ and $\tilde \rho_\ell= \rho_\ell$ if $\filb{\ell} \cap (D \cup D') \neq \emptyset$ and $0$ otherwise $0$ otherwise yields a metric that is also admissible since it preserves the length of curves in $D \cup D'$, and has $\atb_U(\tilde \rho, (\tilde \rho_\ell)) \leq \atb_U(\rho, (\rho_\ell))$: call such a metric "relevant". Similarly, for $\mtb{D}{X}{\Gamma}$ it is also enough to consider "relevant" admissible metrics that are supported in $D$ and the loops of $X$ that intersect it (resp. $D'$ for $\mtb{D'}{X}{\Gamma'}$). Consequently, relevant admissible metrics for $\mtb{U}{X}{\Gamma \cup \Gamma'}$ can be exactly decomposed as a sum of two relevant metrics for $\mtb{D}{X}{\Gamma}$ and $\mtb{D'}{X}{\Gamma'}$, since no loop $\ell \in \loopset$ intersects both $D$ and $D'$. This also implies that the area of this sum is equal to the sum of the areas of the two terms and we obtain the equality.
\end{proof}

\subsubsection{Bounds on transboundary modulus}

We consider hereon a countable collection $\loopset=\inset{\ell_i}_{i=1}^{+\infty}$ of Jordan curves in $\D$ that bound pairwise disjoint Jordan subdomains, and the finitely connected domains $X_n = \D \setminus \bigcup_{\ell \in \loopset_n} \filb{\ell}$ for $\loopset_n = \inset{\ell_i}_{i=1}^n$.

The modulus of a family of curves can easily be bounded from above when one knows a uniform lower bound on the diameter of the curves, since it is then easy to construct an admissible metric. For reasons that will become clear in Sections~\ref{sec:toy} and \ref{sec:uniformiz}, we will need a slightly more general version of this observation, when we disallow the metrics to charge certain complementary components of $X_n$.

\begin{lemma}\label{lem:upperboundmod}
    If $S \subset \loopset_n$ and $\Gamma$ is a family of curves in $V \subseteq \D$ such that for all $\ga \in \Gamma$ there exists a connected component of $\ga \setminus \bigcup_{\ell \in S} \filb{\ell}$ of diameter at least $\eps$, then
    \[
        \Mtb_{\D \setminus \bigcup_{\ell \in S} \filb{\ell}, X_n}(\Gamma)
        \leq \frac{\area(V) + \sum_{\ell \in \loopset \setminus S: \filb{\ell} \cap V \neq \emptyset} \diam(\ell)^2}{\eps^2}.
    \]
\end{lemma}

\begin{proof}
    Consider the metric $(\rho, (\rho_{\ell})_{\ell \in \loopset_n \setminus S})$ given by $\rho \equiv 1/\eps$ on $V \setminus \bigcup_{\ell \in \loopset_n :\filb{\ell} \cap V \neq \emptyset} \filb{\ell}$, $\rho_{\ell} = \ind{\filb{\ell}\cap V \neq \emptyset} \diam({\ell})/\eps  $. It is admissible because, for all $\ga \in \Gamma$, by assumption there exists a subcurve $\eta \subset \gamma \setminus \bigcup_{\ell \in S} \fil{\ell}$ of diameter $\geq \epsilon$, so that
    \[
        1 \leq \frac{\diam(\eta)}{\eps} \leq \frac{\length(\eta \cap X_n)}{\eps} + \sum_{\ell \in \loopset_n \setminus S:\filb{\ell} \cap \eta \neq \emptyset} \frac{\diam({\ell})}{\eps} \leq \ltb_{(\rho, (\rho_\ell)_{\ell \in \loopset_n \setminus S})}(\ga). 
    \]
    Then, the transboundary area of $\rho$ can be computed as
    \begin{align*}
        \atb_\D(\rho, (\rho_\ell)) &= \inv{\eps^2}\area \Big(V \setminus \bigcup_{\substack{\ell \in \loopset_n \setminus S \\ \filb{\ell} \cap V \neq \emptyset}} \fil{\ell} \Big)+\inv{\eps^2}\sum_{\substack{\ell \in \loopset_n \setminus S \\ \filb{\ell} \cap V \neq \emptyset}} \diam(\ell)^2 \\
        &\leq \frac{\area(V) + \sum_{\ell \in \loopset: \filb{\ell} \cap V \neq \emptyset} \diam(\ell)^2}{\eps^2}. \qedhere
    \end{align*}
\end{proof}

On the other hand, the following lower bound will be involved in almost all arguments relying on the transboundary modulus.

\begin{lemma}\label{lem:lowerboundmod}
    Let $\Gamma$ be the set of rectifiable non-contractible closed paths in the annulus $\ann{r/2, r}(z)$, and suppose that the loops of $\loopset$ satisfy
    \[
        \inv{r^2} \sum_{\ell \in \loopset} \diam(\ell \cap \ann{r/2,r}(z))^2 \leq \spiky
    \]
    for some constant $\spiky$. Then
    \[
        \Mtb_{\D, X_n}(\Gamma) \geq \inv{4\pi+4\spiky}.
    \]
\end{lemma}

\begin{proof}
Consider a transboundary metric $(\rho, (\rho_{\ell})_{\ell \in \loopset_n})$ admissible for $\Mtb_{\D, X_n}(\Gamma)$. For $t \in [r/2,r]$, the circle $C_t(z)$ belongs to $\Gamma$, hence it must be that
    \[
        1 \leq \int_{C_t(z) \cap X_n} \rho \diz + \sum_{\substack{\ell \in \loopset_n \\ \filb{\ell} \cap C_t(z) \neq \emptyset}} \rho_{\ell}.
    \]
    Integrating over the range of $t$ and using Cauchy-Schwarz, we have 
    \begin{align*}
	\frac{r}{2} &\leq \int_{r/2}^{r} \int_{C_t(z) \cap X_n} \rho \diz \di t + \sum_{\substack{\ell \in \loopset_n \\ \filb{\ell} \cap \ann{r/2, r}(z) \neq \emptyset}} \rho_{\ell} \int_{r/2}^{r} \ind{\ell \cap C_t(z) \neq \emptyset} \di t \\
	&\leq \Bigg(\iint_{\ann{r/2, r}(z)} \abs{\rho}^2 \daz + \sum_{\substack{\ell \in \loopset_n \\ \filb{\ell} \cap \ann{r/2, r}(z) \neq \emptyset}} \rho_{\ell}^2 \Bigg)^{1/2} \Bigg(\area(\ann{r/2, r}(z)) + \sum_{\substack{\ell \in \loopset_n \\ \filb{\ell} \cap \ann{r/2, r}(z) \neq \emptyset}} \diam(\ell \cap \ann{r/2, r}(z))^2 \Bigg)^{1/2} \\
	&\leq \Bigg(\iint_{\ann{r/2, r}(z)} \abs{\rho}^2 \daz + \sum_{\substack{\ell \in \loopset_n \\ \filb{\ell} \cap \ann{r/2, r}(z) \neq \emptyset}} \rho_{\ell}^2 \Bigg)^{1/2} \paren{r^2 \pi  +r^2\spiky }^{1/2}
    \end{align*}
    where we used $\area(\ann{r/2,r}(z))=3 \pi r^2/4 \leq \pi r^2$ and the assumption of the statement in the last line. It follows that
    \begin{equation}\label{eq:modannulus}
    	\Mtb_{\D, X_n}(\Gamma) \geq \inv{4 \pi + 4 \spiky}.\qedhere
    \end{equation}
\end{proof}

\section{Strategy of the proof: three toy models}
\label{sec:toy}

This section presents three toy problems that we believe illustrate the ideas behind the proof of Theorems~\ref{thm:introuniformiz} and~\ref{thm:introuniformizwithmodcont}. The first one aims to showcase basic uses of the transboundary modulus. The other two aim to paint a more accurate depiction of the ideas leading to existence of a uniformizing map for carpets satisfying \ref{introGSS} and \ref{introLSS}: we attempt to provide intuition for the results and outline the strategy for the upcoming proof. In particular, this section is written in a somewhat informal style, and does not include any result that is strictly speaking necessary for Section~\ref{sec:uniformiz}, which contains the proofs in full detail.

\subsection{Toy problem I: uniformization of a rectangle}\label{subsec:toyrect}

This first example illustrates the  use of transboundary modulus: the reader knowledgeable about this tool can jump to the next subsection for an analysis more representative of our problem.

\begin{figure}
    \begin{center}
        \includegraphics[width=0.9\textwidth]{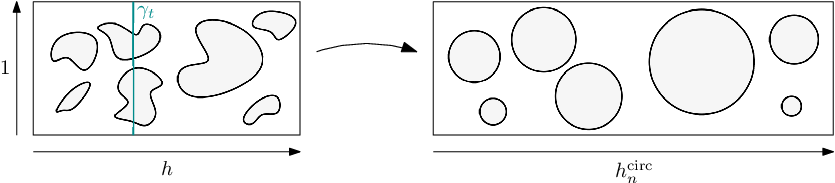}
        \caption{Uniformization of a carpet in a rectangle (the rectangles are drawn horizontally rather than vertically to optimize space).\label{fig:toyrect}}
 \end{center}
 \end{figure}

For $h > 0$ let $R_h$ be a rectangle of width $1$ and height $h$. Consider $\loopset=(\ell_j)_{j=1}^{+\infty}$ an infinite collection of Jordan curves in this rectangle bounding pairwise disjoint Jordan domains, and set $X_n=R_h \setminus \bigcup_{j=1}^n \filb{\ell_j}$ for $n \geq 1$. By the classical Brandt-Harrington uniformization theorem (for the form used here, see for instance \cite{harrington_conformal_1982}), there exist $\hc_n>0$, a collection $(D_n^j)_{j=1}^{n}$ of disjoint closed disks contained in $R_{\hc_n}$, and a conformal map $f_n:X_n \to \xc_n\coloneqq R_{\hc_n} \setminus \bigcup_{j=1}^n D_n^j$ mapping $\ell_j$ to $\partial D_n^j$ for all $1 \leq j \leq n$ as well as each corner of $R_h$ to the corresponding corner of $R_{\hc_n}$. Denote by $\partial_0 \coloneqq (0,1)\times\inset{0}$ and $\partial_h \coloneqq (0,1)\times\inset{h\I}$ the bottom and top sides of $R_h$. Let us show that
$f_n(\partial_h)$  converges subsequentially  to a non-trivial limit as $n \to \infty$, by showing that $(\hc_n)_{n \geq 1}$ is bounded above and below.
\begin{proposition}\label{prop:boundshcirc}
    Suppose $\loopset$ satisfies $\sum_{\ell \in \loopset} \diam(\ell)^2\eqqcolon\Sig<+\infty$. Then $\hc_n$ is bounded above and below independently of $n$:
    \begin{equation}\label{eq:boundshcirc}
    	\frac{h^2}{2(h+\Sig)} \leq \hc_n \leq 2(h+\Sig).
    \end{equation}
\end{proposition}

\begin{proof}
    Let $\Gamma$ be the set of curves in $R_h$ joining the two vertical sides, and $\Gamma'=f_n(\Gamma).$\footnote{Choosing an arbitrary extension of $f_n$ to a homeomorphism from $R_h$ to $R_{\hc_n}$, as in Proposition~\ref{prop:confinftbmod}.}
    By conformal invariance of the transboundary modulus (Proposition~\ref{prop:confinftbmod}), we have
    \begin{equation}\label{eq:eqmod}
        \Mtb_{X_n}(\Gamma) = \Mtb_{\xc_n}(\Gamma').
    \end{equation}
    Let us bound both terms from above and below. First, all $\ga \in \Gamma$ have diameter $\geq 1$; by Lemma~\ref{lem:upperboundmod},
    \begin{align}
        \Mtb_{X_n}(\Gamma) &\leq \area(X_n) + \sum_{\ell} \diam(\ell)^2, \nonumber\\
        \Mtb_{\xc_n}(\Gamma') &\leq \area(\xc_n) + \sum_{D} \diam(D)^2. \label{eq:boundmoddiskdom1}
    \end{align}
    Second, to bound the moduli from below, we can replicate the argument from Lemma~\ref{lem:lowerboundmod} in the rectangle, along the family of curves $\gamma_t=[0,1]+t\I$, $t \in [0,h]$. If $(\rho, (\rho_\ell))$ is admissible for $\Mtb_{X_n}(\Gamma)$, then $\ltb_{(\rho, (\rho_\ell))}(\ga_t)\geq 1$, and integrating w.r.t. $t \in [0,h]$ yields
    \begin{align}
	h \leq \int_{0}^h \ltb_{(\rho, (\rho_\ell))}(\ga_t) \di t &\leq \int_{0}^{h} \int_{0}^{1} \rho(x+t\I) \di x \di t + \sum_{\ell} \rho_{\ell} \int_{0}^{h} \ind{\ell \cap ([0,1]+t\I) \neq \emptyset} \di t \nonumber\\
	&\leq \Bigg(\iint_{R_h} \abs{\rho}^2 \daz + \sum_{\ell} \rho_{\ell}^2 \Bigg)^{1/2} \Bigg(\area(R_h) + \sum_{\ell} \diam(\ell)^2 \Bigg)^{1/2} \nonumber\\
	&\leq \Bigg(\iint_{R_h} \abs{\rho}^2 \daz + \sum_{\ell} \rho_{\ell}^2 \Bigg)^{1/2} \paren{h + \sum_{\ell} \diam(\ell)^2}^{1/2}, \label{eq:lowerboundtoyrect}
    \end{align}
    which upon reorganizing and taking the infimum over $(\rho, (\rho_\ell))$ admissible yields
    \[
        \Mtb_{X_n}(\Gamma) \geq \frac{h^2}{h + \sum_{\ell} \diam(\ell)^2}.
    \]
    The exact same bound for $\xc_n$ gives
    \begin{equation}\label{eq:boundmoddiskdom2}
        \Mtb_{\xc_n}(\Gamma') \geq \frac{(\hc_n)^2}{\hc_n + \sum_{D} \diam(D)^2}.
    \end{equation}
    Now, since for a disk $\diam(D)^2 = \frac{4}{\pi} \area(D)$, \eqref{eq:boundmoddiskdom1} and \eqref{eq:boundmoddiskdom2} imply in particular
    \[
        \frac{\hc_n}{2} \leq \Mtb_{\xc_n}(\Gamma') \leq 2 \hc_n.
    \]
    Combining \eqref{eq:eqmod} with the four bounds above yields \eqref{eq:boundshcirc}.
\end{proof}

\subsection{Toy problem II: equicontinuity of the uniformizing maps}\label{subsec:toycont}

\begin{figure}
    \begin{center}
        \includegraphics[width=0.85\textwidth]{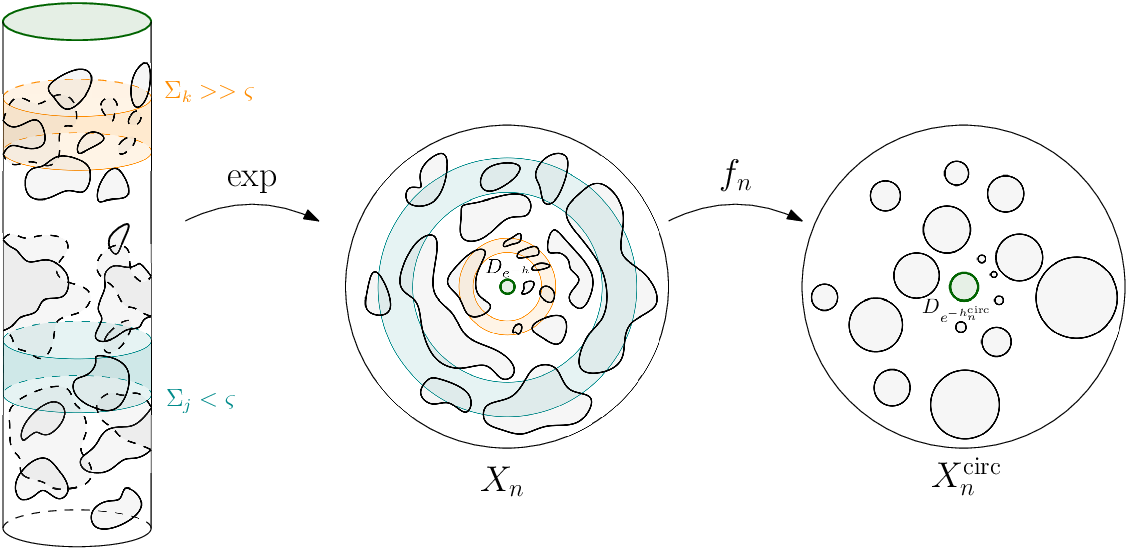}
        \caption{Uniformization of a disk carpet: equicontinuity.}
 \end{center}
 \end{figure}

Let us consider a toy model illustrating equicontinuity of the maps $(f_n)_{n \geq 1}$ around $0$, in the case that $0 \in X$, i.e. when $0$ is not surrounded by any loop. More precisely, consider a loop set $\loopset \subset \D$ and let us define $X_n$ by removing only those loops from the annulus that are contained in the annulus, $X_n = \ann{e^{-h},1} \setminus \bigcup_{j=1}^n \filb{\ell_j^*}$ where $\ell_j^*$ is empty if $\ell_j\not\subset \ann{e^{-h},1},$ and equal to $\ell_j$ otherwise. Let $f_n$ be a conformal map uniformizing $X_n$ onto a circle domain $\xc_n$, with $f_n(C_{e^{-h}})=C_{e^{-\hc_n}}$. We aim to prove the following proposition. 

\begin{proposition}\label{prop:toycont}
    If $\loopset$ is such that there exists an increasing subsequence $(m_j)_{j \geq 1}$ with
    \[
        \inv{\diam(A^{m_j})^2} \sum_{\ell \cap A^{m_j}} \diam(\ell \cap A^{m_j})^2<+\infty
    \]
    for $A^{m_j}=\ann{2^{-m_j-1},2^{-m_j}}$, then $\hc_n$ is bounded from below by an increasing function of $h$.
\end{proposition}

This condition corresponds to \eqref{introLSS}: let us first explain why it comes up. In the previous example, proving that $\hc_n$ was bounded from below amounted to finding a lower bound on $\Mtb_{X_n}(\Gamma)$ in terms of $h$, and an upper bound on $\Mtb_{\xc_n}(f_n(\Gamma))$ in terms of $\hc_n$, for $\Gamma$ the curves separating the top from the bottom of the rectangle. In our setup it is natural to look at closed curves separating $C_{e^{-h}}$ from $\partial \D$.

To find a lower bound on $\Mtb_{X_n}(\Gamma)$, one is tempted to replicate an argument similar to before: we can integrate the transboundary metric along a family of curves in $\Gamma$ that "fibrate" $\ann{e^{-h},1}$, such as the circles $\gamma_t = C_t(0)$, $e^{-h} < t < 1$.
This time the measure obtained by integrating along these slices is not the uniform measure, but rather the measure $\abs{z}^{-2} \abs{\di z}^2$. Following steps similar to those in \eqref{eq:lowerboundtoyrect}, this yields the inequality
\[
h \leq (A_{\ann{e^{-h},1}}^{\text{tb}}(\rho, (\rho_\ell)))^{1/2} \paren{h + \sum_{\ell \in \loopset_h} \log(\frac{\max_{z \in \ell} \abs{z}}{\min_{z \in \ell} \abs{z}})^2}^{1/2}.
\]
Since $\abs{z}^{-2} \abs{\di z}^2$ is the pullback of the flat metric on the cylinder under the exponential map, one can work on the cylinder $Z_h$ instead, so that the expression above reads better
\[
h \leq \const (A_{Z_h}^{\text{tb}}(\tilde \rho, (\tilde \rho_\ell)))^{1/2} \paren{h + \sum_{\ell \in \loopset_h} \height(\log(\ell))^2}^{1/2}.
\]
The carpets we work with satisfy $\sum_{\ell \in \loopset} \diam(\ell)^2<+\infty$ in $\D$, but the sum $\sum_{\ell \in \loopset_h} \height(\log(\ell))^2$ in the second factor need not be bounded independently of $h$! Closing the argument above would require $\liminf_{h \to 0} \Sig_h/h<+\infty$, but the new idea is that in fact it suffices that at infinitely many scales $\Sp^1 \times [k,k+1]$ the sum of squared diameters of loops intersecting this scale is controlled. Precisely stated in the disk, this is the property \eqref{introLSS} restated in Proposition~\ref{prop:toycont}.

Under this assumption we can wrap up the previous argument by retaining only these "non-spiky" scales in the computation.

\begin{proof}[Proof of Proposition~\ref{prop:toycont}]
Consider the families of curves $(\Gamma_{m_j})_{j=1}^N$, with $\Gamma_{m_j}$ given by the set of non-contractible closed paths in $A^{m_j}$, and $N$ such that $m_N<h$. Up to taking a subsequence of $(m_j)_{j \geq 1}$ we can assume that no loop $\ell \in \loopset_h$ can intersect $A^{m_j}$ and $A^{m_k}$ for $j \neq k$: this is so that when setting $\Gamma=\bigcup_{j=1}^N \Gamma_{m_j}$, we can apply additivity of the transboundary modulus and conformal invariance to obtain
\begin{equation}\label{eq:addmodtoycont}
    \sum_{j=1}^N \mtb{\D}{X_n}{\Gamma_{m_j}} = \mtb{\D}{X_n}{\Gamma} =\mtb{\D}{\xc_n}{f_n(\Gamma)}.
\end{equation}
Lemma~\ref{lem:lowerboundmod} then supplies a lower bound for $\mtb{\D}{X_n}{\Gamma_{m_j}}$:

\begin{equation}
    \mtb{\D}{X_n}{\Gamma_{m_j}} \geq \frac{1}{4 \pi + 2^{2m_j} \sum_{\ell \in \loopset: \ell \cap A^{m_j} \neq \emptyset} \diam(\ell)^2} \geq \inv{4 \pi + \spiky}.
\end{equation}

On the other hand, all loops $f_n(\gamma) \in f_n(\Gamma)$ surround $C_{e^{-\hc_n}}$, so that their diameter is at least $e^{-\hc_n}$; Lemma~\ref{lem:upperboundmod} implies that
\begin{equation}\label{eq:modtoycontlow}
    \mtb{\D}{\xc_n}{\Gamma'} \leq \frac{\pi+\sum_{D}\diam(D)^2}{e^{-2\hc_n}} \leq 10 e^{2\hc_n}.
\end{equation}
Altogether, the two bounds applied to \eqref{eq:addmodtoycont} conclude that
\[
\frac{N}{4 \pi + \spiky} \leq 10 e^{2\hc_n},
\]
i.e.
\[
\hc_n \geq \inv{2} \log(\frac{N(h)}{10(4 \pi + \spiky)}). \qedhere
\]
\end{proof}

\subsection{Toy problem III: injectivity of the limiting map}\label{subsec:toyinj}

\begin{figure}
    \begin{center}
        \includegraphics[width=0.85\textwidth]{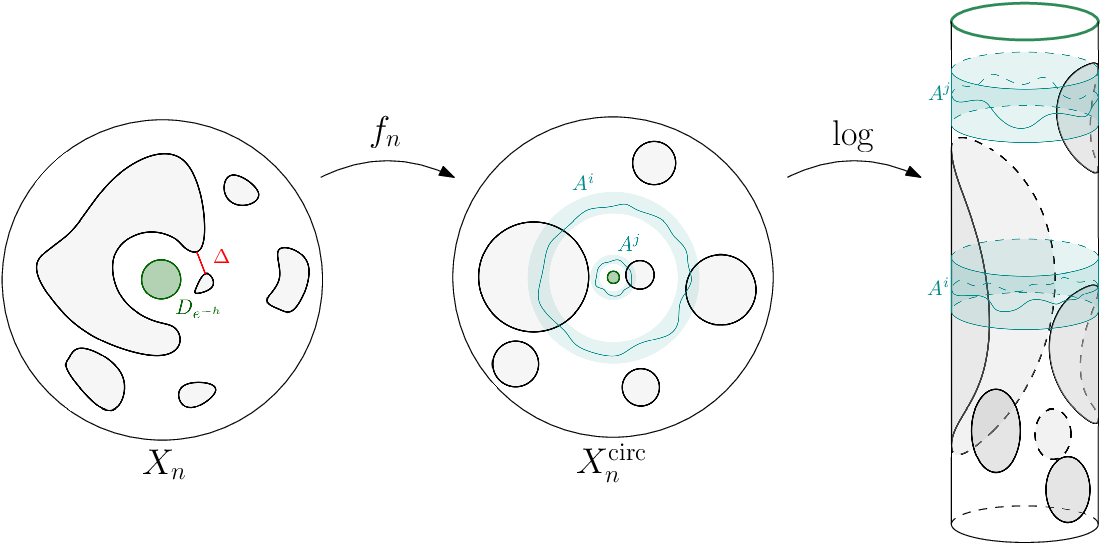}
        \caption{Uniformization of a disk carpet: injectivity.}
        \label{fig:toyinj}
 \end{center}
 \end{figure}

We now aim to understand if $(\hc_n)_{n \geq 1}$ can degenerate to $+\infty$, to probe injectivity of a subsequential limit of $(f_n)_{n \geq 1}$.

\begin{proposition}
    If $\loopset$ is such that $\sum_{\ell \in \loopset} \diam(\ell)^2\eqqcolon\Sig<+\infty$, then there exists a constant $\const_h$ depending on $h$ and $\loopset$ but not on $n$ such that $\hc_n \leq \const_h$ for all $n$.
\end{proposition}

\begin{proof}
We proceed in the opposite direction to before, trying to find an upper bound on $\Mtb_{X_n}(\Gamma)$ in terms of $h$, and a lower bound on $\Mtb_{\xc_n}(f_n(\Gamma))$ in terms of $\hc_n$, for $\Gamma$ a well-chosen set of non-contractible curves in $\ann{e^{-h},1}$.

For this latter bound, we can again integrate the transboundary metric along a family of curves in $f_n(\Gamma)$ that "fibrate" $\D \setminus D_{e^{-\hc_n}}$, such as the circles $\gamma_t = C_t(0)$, $e^{-\hc_n} < t < 1$. This is most natural to spell out in the cylinder, i.e. considering the maps $g_n=\log f_n$ that uniformize $X_n$ onto a cylinder $\xcyl_n \coloneqq Z_{\hc_n} \setminus \bigcup_{j=1}^n \dcyl_j$ with each $\dcyl_j$ mapped onto a disk by the exponential map, and $\hc_n$ the height of this cylinder (see Figure~\ref{fig:toyinj}). The integration yields

\begin{align*}
\hc_n \leq \paren{A_{Z_{\hc_n}}^{\text{tb}}(\rho, (\rho_{\dcyl_j})_{j=1}^n)}^{1/2} \paren{\area(\xcyl_n) + \sum_{j=1}^n \height(\dcyl_j)^2}^{1/2}.
\end{align*}

The previous toy problem was closed by using that for disks, $\diam(D)^2 = (4/\pi) \area(D)$, which then makes the area of $Z_{\hc_n}$ (which is equal to $2 \pi \hc_n$) appear to bound the second bracket term above. Here however, $(\dcyl_j)$ project onto disks under the exponential map, but their area is not comparable to their squared height when this height goes to infinity. For this reason, we must disallow the transboundary metrics to charge long disks.

For $0 \leq i \leq \hc_n/2 - 2$, define $A^i = \Sp^1 \times [2i,2i+1]$, $\Gamma_i'$ as the set of non-contractible closed paths in $A^i$, $S_i'$ the set of disks $\dcyl_j$ that intersect $A^i$ and either $A^{i+1}$ or $A^{i-1}$. Now for $\Gamma' = \bigcup_{i=0}^{\hc_n/2 - 2} \Gamma_i'$, $\Gamma=f_n^{-1}(\Gamma')$, by additivity of the modulus:

\begin{align}\label{eq:addmodtoyinj}
    \mtb{\D \setminus \filb{S'}}{\xc_n}{\Gamma'} = \mtb{\D \setminus \filb{S'}}{\xc_n}{\bigcup_{i=0}^{\hc_n/2 - 2} \Gamma_i'}= \sum_{i=0}^{\hc_n/2 - 2} \mtb{\D \setminus \filb{S_i'}}{\xc_n}{\Gamma_i'}.
\end{align}

The terms in the sum in the right-hand side can again be bounded using Lemma~\ref{lem:lowerboundmod}, given that any disk intersecting the annulus $\ann{e^{-2(j+1)}}$ remains in $D_{e^{-2(j-1)}}$. Indeed
\[
    e^{4 j} \sum_{D:D \cap A^j \neq \emptyset} \diam(D)^2 \leq \frac{4}{\pi} e^{4 j} \area(D_{e^{-2(j-1)}}) = 4 e^{4},
\]
and Lemma~\ref{lem:lowerboundmod} then yields
\[
    \mtb{\D \setminus \filb{S_i'}}{\xc_n}{\Gamma_i'} \geq \inv{4 \pi + 16 e^{4}}.
\]

To bound $\mtb{\D \setminus \filb{S'}}{\xc_n}{\Gamma'}$, one observation is crucial: only a bounded number of disks can intersect more than one scale: $\abs{S_i} \leq 100$ independently of $i$. It is not hard to see from local finiteness of $X_n$ that $100$ fixed loops cannot be arbitrarily close to separating $C_{e^{-h}}$ from $C_1$: any curve $\ga \in f_n^{-1}(\Gamma_i')$ is s.t. $\gamma \cap \fil{S_i}$ has a connected component of diameter larger than some (loop set dependent) constant $\Delta_h$ (see Definition~\ref{def:sep} and Lemma~\ref{lem:fatcrossnb}).  In consequence, Lemma~\ref{lem:upperboundmod} implies that
\[
\mtb{\D \setminus \filb{S}}{X_n}{\Gamma} \leq \frac{\pi+ \Sig}{(\De_h)^2}.
\]
Combining the two bounds on \eqref{eq:addmodtoyinj}, we conclude that
\[
 \frac{\hc_n/2-2}{4 \pi + 16 e^{4}} \leq \frac{\pi+ \Sig}{(\De_h)^2}
\]
which gives the desired upper bound on $\hc_n$ upon rearranging.
\end{proof}

\section{Subsequential convergence of conformal map approximations to a homeomorphism}\label{sec:uniformiz}

This section's two main results are existence of a uniformizing map and injectivity thereof. We first state our results and then turn to their proofs.

\subsection{Main results}
\subsubsection{Subsequential convergence without modulus of continuity}

Throughout this section, we consider a Sierpiński carpet $X=\overline{\D} \setminus \bigcup_{k \geq 1} \fil{\ell_k}$ in the unit disk. We recall the two main assumptions on $X$ outlined in the introduction.

\begin{taggeddef}{GSS}\label{def:GSS}
	$X$ is said to satisfy the \emph{global square summability} (GSS) property if
	\[
		\sum_{k \geq 1} \diam(\ell_k)^2 < +\infty.
	\]
\end{taggeddef}

\begin{taggeddef}{LSS}\label{def:LSS}
	$X$ is said to satisfy the \emph{local square summability} (LSS) property if for any $z \in \overline{\D}$,
	\[
		\liminf_{n \to \infty} \inv{2^{-2n}} \sum_{k \geq 1} \diam(\ell_k \cap \ann{2^{-n-1},2^{-n}}(z))^2 < +\infty.
	\]
\end{taggeddef}

For each $n \geq 1$, by virtue of Koebe's theorem, the domain $X_n = \D \setminus \bigcup_{k=1}^n \filb{\ell_k}$ can be uniformized onto a circle domain $\D \setminus \bigcup_{i=1}^n D_i^n$, where $D_i^n=\filb{f_n(\ell_i)}$ are closed disks, by a map $f_n$ that is unique up to post-composition with a Möbius map that we fix by requiring that $D_1^n$ is centered at $0$ and $f_n(1)=1$. The main result of this section is the following.

\begin{theorem}\label{thm:uniformiz}
    If the carpet $X$ satisfies \eqref{def:LSS} and \eqref{def:GSS}, then the uniformizing maps $(f_n)_{n \geq 1}$, restricted to the carpet, converge subsequentially uniformly to a homeomorphism $f$ mapping $X$ onto a round carpet.
\end{theorem}

Its proof will be divided into the following two propositions.

\begin{proposition}\label{prop:conv}
    If $X$ satisfies \eqref{def:LSS} and \eqref{def:GSS}, then the uniformizing maps $(f_n)_{n \geq 1}$, restricted to $X$, converge subsequentially uniformly to a continuous function $f$.
\end{proposition}

\begin{proposition}\label{prop:inj}
    If $X$ satisfies \eqref{def:GSS}, then any uniform subsequential limit of $(f_n)_{n \geq 1}$ on $X$ must be injective.
\end{proposition}

The fact that the complementary components of the image carpet are disks only enters the picture through the Koebe uniformization theorem for finitely connected domains, Lemmas~\ref{lem:1disk} and \ref{lem:fatcrossnb}. The generalization of the former theorem to domains whose complementary components are not round but homotheties of prescribed compact simply connected\footnote{Requiring here in particular the set to be connected and locally connected.} non-degenerate sets is the well-known Brandt-Harrington uniformization theorem \cite{harrington_conformal_1982}. The proof of Lemma~\ref{lem:fatcrossnb} immediately extends its result when the disks are replaced by homotheties of a compact connected fat set. For Lemma~\ref{lem:1disk}, a similar extension also holds for simply connected compact sets, with a domain-dependent lower bound on the length: see Appendix~\ref{app:lem1diskgen} for a precise statement and proof. In particular, our methods imply the following corollary:
\begin{corollary}\label{cor:uniffatsets}
    Let $X$ satisfy \eqref{def:GSS} and \eqref{def:LSS} and $Q$ be a compact simply connected non-degenerate fat set with $Q = \filb{Q}$. The sequence of conformal maps $(f_n)_{n \geq 1}$ uniformizing $X_n$ onto a domain of the form $Y_n = \D \setminus \bigcup_{i=1}^n Q_i^n$, where $Q_i^n$ is an homothety of $Q$, admit a convergent subsequence to a homeomorphism $f$ when restricted to $X$.
\end{corollary}

Subsection~\ref{subsec:conv} is devoted to the proof of Proposition~\ref{prop:conv}. In Subsection~\ref{subsec:inj} we establish Proposition~\ref{prop:inj} and the conclusion of Theorem~\ref{thm:uniformiz} from a key lemma, Lemma~\ref{lem:bilipschitz}. Before doing so, we revisit in Subsection~\ref{subsec:modcont} the arguments of Subsection~\ref{subsec:conv} to provide, under extra assumptions on the carpet, an explicit modulus of continuity for $f$. We detail those results below.

\subsubsection{Control on the modulus of continuity of the limiting map}

As mentioned already in Subsubsection~\ref{subsubsec:scenarios} of the introduction and in Fig.~\ref{fig:scenarios}, there are three scenarios that can prevent a uniform modulus of continuity of the limiting map from existing: a non-uniform LSS property, and arbitrarily large annuli crossed by three or more loops, or crossed twice by a single loop. We introduce three criteria to control these scenarios.

\begin{assumption}\label{assumption} We say that $X$
\begin{itemize}
    \item satisfies the \emph{quantitative local square summability} property if there exist $\spiky>0$, $J \in \N$ and an increasing unbounded sequence $(N_j)_{j \geq J}$ such that for any $z \in \overline{\D}$ and $j \geq J$, there exists $N_j < n_j=n_j(z) \leq N_{j+1}$ such that
	\begin{equation}\label{QLSS}
		\inv{2^{-2n_j}} \sum_{k \geq 1} \diam(\ell_k \cap \ann{2^{-n_j-1},2^{-n_j}}(z))^2 < \spiky. \tag{QLSS}
	\end{equation}
    \item satisfies a \emph{three-loop crossing estimate} if there exist an unbounded increasing function $h_6$ with $h_6(r)<r$ for all $r>1$ and a number $r_6^*>0$ such that for all $z \in \overline{\D}$ and $r>r_6^*$, there do not exist three boundary components of $X$ (counting $\partial\D$) crossing $\ann{2^{-r},2^{-h_6(r)}}(z)$.

    It is convenient in the proof that follows to combine these two assumptions and replace $(N_j)_{j \geq 1}$ with a subsequence (that we do not relabel) such that for all $z \in \D$ and $j \geq 1$ there are at most two loops intersecting $\ann{2^{-n_j-1},2^{-n_j}}(z)$ and $\ann{2^{-n_{j+1}-1},2^{-n_{j+1}}}(z)$, with $\partial\D$ understood as a loop. We call $(n_j(z))_{j \geq 1}$ \emph{non-spiky scales} around $z$.

    \item satisfies a \emph{bottleneck estimate} if there exist an unbounded increasing function $h_4$ with $h_4(r)<r$ for all $r>0$ and a number $r_4^*>0$ such that for all $z \in \D$ and $r>r_4^*$, there is no single loop $\ell$ such that $\ell \cap D_{2^{-h_4(r)}}(z)$ has two connected components crossing $\ann{2^{-r},2^{-h_4(r)}}(z)$.
\end{itemize}
\end{assumption}

\begin{example}[Quantitative LSS]\hfill
    \begin{itemize}
        \item CLE: we will show in Section~\ref{sec:spiky} that for all $\ka \in (8/3,4]$, the $\clek$ carpet satisfies the quantitative LSS property with $J$ random (almost surely finite) and $N_j=2^j$.
        \item Cofat carpets are easily seen to satisfy \eqref{QLSS} at all scales, i.e. $N_j=j$. 
    \end{itemize}
\end{example}

\begin{example}[Three-loop crossing estimate]\label{ex:3loops}\hfill
    \begin{itemize}
    \item CLE: we will argue in Section~\ref{sec:arms} that $\clek$, $\ka \in (8/3,4]$ satisfies the three-loop crossing estimate with $h_6(r)=\be_6r$, $\be_6>0$, $r_6^*$ random a.s. finite. This relies on the six-arm exponent of CLE, which was computed in \cite{wuAlternatingArmExponents2016, gao_up--constants_2025}. We can then take $N_j=\be_6^{-1} 2^j$, rather than $N_j=2^j$ as in the previous example, as the sequence controlling non-spiky scales in Assumption~\ref{assumption}; the value of the constant only affects the multiplicative constant in the bounds on the modulus of continuity, which we assume to be irrelevant.

    \item Carpets with uniformly separated boundary components are immediately seen to satisfy the three-loop crossing estimate with $h_6(r)=r-c_6$. We can therefore take $N_j=c_6 j$.

    \item For cofat carpets, there can be arbitrarily wide annuli $\ann{2^{-n-k}, 2^{-n}}$ that are crossed by three boundary components. In fact, while this is not possible for disks---the only fat sets with $\tau=1/4$ \cite{schrammTransboundaryExtremalLength1995}---for any annulus it is possible to find three sets with fatness constant arbitrarily close to $1/4$ that cross it. However, we can adjust the definition of fatness to allow some sets to be fat with $\tau$ a bit bigger than $1/4$: 
        \begin{definition}\label{def:fatness}
            A compact set $K \subset \C$ is called $\tau$-fat if for every $z \in K$ and every $r<\diam(K)/2$, we have
            \[
                \area(K \cap D_r(z)) \geq \tau \area(D_r(z)).
            \]
        \end{definition}
        
        This definition of fatness only differs from Schramm's in that $r$ is required to be less than $\diam(K)/2$, rather than being required to satisfy $D_r(z) \not\supset K$. It is trivial to see that a set is $\tau$-fat w.r.t. Definition~\ref{def:fatness} iff it is $\tilde \tau$-fat w.r.t. Schramm's standard definition, for some $\tilde \tau \leq \tau$. The upshot is that under Definition~\ref{def:fatness} it can easily be checked that disks are $\tau_*$-fat with $\tau_*=2/3 - \sqrt{3}/(2\pi)\approx 0.39>1/3$. The following statement is then non-vacuous (see Appendix~\ref{app:fat} for an elementary proof):
        \begin{lemma}\label{lem:fatcrosssize}
            For all $\de>0$ there exists $r_*=r_*(\de)>0$ such that if three pairwise disjoint $\tau_i$-fat sets $K_i$, $i=1,2,3$ (in the sense of Definition~\ref{def:fatness}) cross $\ann{r,1}$ with $0<r<r_*$, then $\min_{i=1,2,3}\tau_i < 1/3+\de$.
        \end{lemma}

        A corollary is that if a carpet is $\tau$-cofat (i.e. its complementary components are $\tau$-fat) in the sense of Definition~\ref{def:fatness} with $\tau >1/3+\eps$ for some $\eps>0$, then it satisfies the three-loop crossing estimate with $h_6(r)=r-c_6$ for $c_6 = -\log_2 r_*(\eps)$.

        As a very concrete example, carpets whose boundary components are octagons satisfy the three-loop crossing estimate, whereas for hexagons they may not.
    \end{itemize}
\end{example}

\begin{example}[Bottleneck estimate]\label{ex:bottleneck}\hfill
    \begin{itemize}
        \item CLE: we will argue in Section~\ref{sec:arms} that for all $\ka \in (8/3,4)$, there exists $0<\be_4<1$ such that the $\clek$ carpet satisfies a bottleneck estimate with $h_4(r)=\be_4 r$, $r_4^*$ random a.s. finite. This essentially relies on the four-arm exponent of CLE, computed in \cite{wuAlternatingArmExponents2016, gao_up--constants_2025}. At $\kappa=4$, this exponent is equal to $2$ and our methods do not answer whether $\cle_4$ satisfies a bottleneck estimate.
        \item Carpets whose boundary components are uniform quasicircles are easily seen to satisfy a bottleneck estimate, with $h_4(r)=r-c_4$, where $c_4>0$ can be expressed as an explicit function of the uniform quasicircle constant.
    \end{itemize}
\end{example}

The results are then as follows:

\begin{proposition}\label{prop:convwithmod}
    Assume $X$ satisfies \eqref{def:LSS} and \eqref{def:GSS} and let $f$ be a subsequential limit as in Theorem~\ref{thm:uniformiz}; then under Assumption~\ref{assumption}, there exists an explicit increasing function $g:[0,+\infty) \to [0,+\infty)$ with $g(0)=0$ such that, for all $x,y \in X$,
    \begin{equation}\label{eq:modcont}
        \abs{f(x)-f(y)} \leq g(\abs{x-y}).
    \end{equation}
\end{proposition}

\begin{corollary}\label{cor:explicitmod}
    For $\clek$ with $\kappa <4$, for which $h_i(r)=\be_i r$, $i=4,6$, we have
    \[
        \abs{f(x)-f(y)} \leq \paren{c_\spiky\abs{\log(\be_6\abs{\log(2\abs{x-y}^{\be_4})})}}^{-1/4}
    \]
    for $\abs{x-y}<2^{-J}$, where $J$ is random and a.s. finite (see the examples above as well as Section~\ref{sec:arms}).
    For carpets for which $h_i(r)=r-c_i$, $i=4,6$, such as carpets with complementary components given by uniform quasidisks that are also uniformly relatively separated or sufficiently fat, we have
    \[
        \abs{f(x)-f(y)} \leq \paren{\frac{c_\spiky\abs{\log(2^{c_4+1} \abs{x-y})}}{c_6}}^{-1/4}, \qquad \abs{x-y}<2^{-c_4}
    \]
\end{corollary}

\subsection{Subsequential convergence of the conformal maps}\label{subsec:conv}

We prove Proposition~\ref{prop:conv}, based on the strategy outlined in Subsection~\ref{subsec:toycont}, by showing (local) equicontinuity of the maps $(f_n)_{n \geq 1}$ around each point $x \in \D$. We need to distinguish two cases depending on whether $x$ lies on a loop or on $\partial \D$, or not.
\begin{proof}[Proof of Proposition~\ref{prop:conv}]

We aim to prove that $(f_n\restr{X})_{n \geq 1}$ is equicontinuous. Since $X$ is compact, it is enough to show that for all $x \in X$ and $\eps>0$, there exists $\de=\de(x,\eps)>0$ such that $\abs{f_n(x)-f_n(y)}<\eps$ for all $n \geq 1$ and all $y \in D_\de(x)\cap X$.
Let $\chi$ be determined later and take $\de$ small enough so that all points in $D_{\de}(x)\cap X$ can be reached from $x$ by a path in $D_{\chi}(x)\cap X$: this is always possible since $\diam(\ell_i) \xrightarrow[i \to \infty]{}0$.

\emph{Case 1: $x$ does not belong to a loop or to $\partial \D$:} let us first run the argument in this simpler case. Given that by assumption $X$ satisfies \eqref{def:LSS}, let
\[
\spiky(x) \coloneqq \max(2\liminf_{n \to \infty} \inv{2^{-2n}} \sum_{k \geq 1} \diam(\ell_k \cap \ann{2^{-n-1},2^{-n}}(x))^2,1) <+\infty
\]
and consider the scales $(n_j)_{j \geq 1}$ at which the quantity in the $\liminf$ is less than $\spiky(x)$. Since the number of loops intersecting $A^j \eqqcolon \ann{2^{-n_j-1},2^{-n_j}}(x)$ and $A^{j+2} \eqqcolon \ann{2^{-n_{j+2}-1},2^{-n_{j+2}}}(x)$ is finite (at most $2\spiky(x)$), we can take a subsequence of $(A^j)_{j \geq 1}$ (which we do not relabel to avoid making the notation heavier) such that $A^1 \subset \D$ and that for all $j \geq 1$ there are no loops intersecting both $A^j$ and $A^{j+1}$: here we are using the assumption that $x$ lies neither on a loop nor on $\partial \D$. Now let $N=N(\chi)$ be the largest integer such that $2^{-n_{N}-1}>\chi$: $N$ goes to infinity as $\chi \to 0$.

Let $\Gamma=\bigcup_{j=1}^N \Gamma_j$, where $\Gamma_j$ is the set of all rectifiable non-contractible closed paths in $A^j$. Additivity of the modulus (property~\ref{modadd}) and the lower bound of Lemma~\ref{lem:lowerboundmod} then imply that
    \begin{equation}\label{eq:claimmodsumsimple}
        \Mtb_{\D, X_n}(\Gamma)= \sum_{j=1}^N \Mtb_{\D, X_n}(\Gamma_{j}) \geq \frac{N}{4 \pi + 4 \spiky(x)}.
    \end{equation}
    
To conclude the proof, let us now bound the modulus from above in the image of $f_n$. If $\ga$ is a rectifiable non-contractible curve in $f_n(A^j)$ for some $1 \leq j \leq N$ (with any extension of $f_n$ inside the loops), then $f_n(x),f_n(y) \in \fil{\ga}$: in particular $\diam(\gamma) \geq \abs{f_n(x)-f_n(y)}$. It thus follows from Lemma~\ref{lem:upperboundmod} and the fact that $\diam(D)^2 \leq 2 \area(D)$ for disks that
\[
\Mtb_{\D, f_n(X_n)}(f_n(\Gamma)) \leq \frac{2\pi}{\abs{f_n(x)-f_n(y)}^2}.
\]
Together with \eqref{eq:claimmodsumsimple}, we conclude that
\[
\abs{f_n(x)-f_n(y)} \leq c_{\spiky(x)} N^{-1/2}.
\]
Since $N\xrightarrow[\chi \to 0]{} \infty$, we can choose $\chi$ small enough so that the expression above implies that $\abs{f_n(x)-f_n(y)}<\eps$ for all $y \in D_\de(x)\cap X$.\\

\emph{Case 2: $x$ belongs to a loop or to $\partial \D$:}
The argument above requires a few adjustments. Let us write $\ell$ for either the loop that contains $x$ or for $\partial \D$ if $x \in \partial \D$. Again, let $\chi$ be determined later, and recall that we took $\de$ small enough so that all points in $D_{\de}(x)\cap X$ can be reached from $x$ by a path in $D_{\chi}(x)\cap X$.

Given the scales $(n_j)_{j \geq 1}$ where $2^{2n_j} \sum_{k \geq 1} \diam(\ell_k \cap \ann{2^{-n_j-1},2^{-n_j}}(x))^2<\spiky(x)$, we can again take a subsequence (not relabeled) such that $2^{-n_1}<\dist(\ell_1, \partial \D)$, and that for all $j \geq 1$ no loop other than $\ell$ (including $\partial \D$, if $\ell \neq \partial \D$) intersects $A^j$ and $A^{j+1}$.

We follow the same argument as before, except now $\ell$ may intersect many different scales: to use additivity of the modulus \ref{modadd}, we consider instead $\Mtb_{\D \setminus \filb{\ell}, X_n}(\Gamma)$, for which again 
\begin{equation}\label{eq:claimmodsum}
        \Mtb_{\D \setminus \filb{\ell}, X_n}(\Gamma)= \sum_{j=1}^N \Mtb_{\D \setminus \filb{\ell}, X_n}(\Gamma_{j}) \geq \sum_{j=1}^N \Mtb_{\D, X_n}(\Gamma_{j}) \geq \frac{N}{4 \pi + 4 \spiky(x)}
    \end{equation}
by Lemma~\ref{lem:lowerboundmod}.

To find an upper bound on the transboundary modulus in the image through Lemma~\ref{lem:upperboundmod}, we must now find a lower bound on the diameter of $f_n(\ga) \setminus \fil{f_n(\ell)}$ for all $\ga\in \Gamma$ (assuming that $\ga \cap \ell \neq \emptyset$ as otherwise the bound is trivial). This is provided by Lemma~\ref{lem:1disk}.

If $\ell \neq \partial \D$, then since $\ga \cap \partial \D = \emptyset$, we can consider $u=f_n(x),v=f_n(y), D=\filb{f_n(\ell)}$: since there is a path from $x$ to $y$ in $D_{\chi}(x)\cap X$, $u,v$ are indeed connected in $\filb{f_n(\ga)}\setminus D$, and we can extract a subcurve $\eta$ of $f_n(\ga)$ with endpoints on $D$ that separates $u,v$ from $\infty$ in $\hat \C \setminus \fil{f_n(\ell)}$. The second part of the claim then applies.
If $\ell = \partial \D$, then we apply the first part of the claim to $u=f_n(x),v=f_n(y), D=\D$. The fact that $f_n(\ga)$ separates $f_n(x),f_n(y)$ from $0$, and thus that it contains a subcurve with endpoints on $\partial \D$ separating $u,v$ from $0$ in $\D$, is a consequence of our assumption that $2^{-n_1}<\dist(\ell_1, \partial \D)$.

In both cases, we see that the curves $\inset{\eta(\ga):\ga \in \Gamma}$ involved in $\Mtb_{\D \setminus \filb{\ell}, X_n}(\Gamma)$ have diameter greater than $\abs{f_n(x)- f_n(y)}/5$, and another application of Lemma~\ref{lem:upperboundmod} completes the proof. 
\end{proof}

\subsection{Explicit modulus of continuity of the limiting homeomorphism}\label{subsec:modcont}

We now revisit the proof of the previous section to provide an explicit modulus of continuity of the limiting map under geometric assumptions on the carpet. Assumption~\ref{assumption} allows us to control the quantities involved in the proof of Proposition~\ref{prop:conv}:
\begin{enumerate}
    \item The number of non-spiky scales allows us to bound $N$, {the number of non-spiky scales that surround $D_\chi(x)$, i.e. the largest integer such that $2^{-n_N-1}>\chi$};
    \item The bottleneck estimate allows us to compare $\chi$ and $\de$, {where $\de$ was previously chosen small enough so that all points in $D_{\de}(x)\cap X$ can be reached from $x$ by a path in $D_{\chi}(x)\cap X$.}
\end{enumerate}

In the previous proof of Proposition~\ref{prop:conv} we could select scales such that for all $1 \leq j \leq N-1$ there are no loops crossing $A^j, A^{j+1}$, or at most one in the case where $x$ lies on a loop. We refine the argument to show that in fact it is enough that no more than two loops cross consecutive scales. Then, the three-loop crossing estimate from Assumption~\ref{assumption} ensures that we can retain a sufficiently large subset of scales such that no more than two loops cross different scales.

\begin{proof}[Proof of Proposition~\ref{prop:convwithmod} and Corollary~\ref{cor:explicitmod}] $ $ \newline
\emph{Step 1: bound on $N$ with \eqref{QLSS}:}
Assumption~\ref{assumption} provides us with scales $(n_j)_{j=1}^N$ (those indices depend on $x$, but $N$ does not) such that if $A^j = \ann{2^{-n_j-1},2^{-n_j}}(x)$, then $2^{2n_j} \sum_{k \geq 1} \diam(\ell_k \cap A^j)^2<\spiky$, and for all $1 \leq j \leq N-1$ there are at most two loops crossing $A^j, A^{j+1}$ (and $\spiky$ doesn't depend on $x$ anymore either). In the previous proof of Proposition~\ref{prop:conv}, we could assume that there was in fact only one such crossing loop, so we have to refine the argument.

As before, we assume up to increasing $n_1$ and shifting the indices that $2^{-n_1}<\dist(\ell_1, \partial \D)$. It will in fact be handy to additionally assume up to increasing $n_1$ that no loop of diameter $\geq 1/2$ comes less than $2^{-n_1}$ close to $\partial \D$: this will come into play when we try to use Lemma~\ref{lem:2disks}.

Given $j \leq N$, let $S_j$ be the set of loops $\ell$ with $\ell \cap A^j \neq \emptyset$ and $\ell \cap A^{j+1} \neq \emptyset$ (with possibly $S_j \cap S_k \neq \emptyset$ for $j \neq k$). We will first construct a set of (indices of) scales $I$ such that for each $i \in I$ no loops except possibly those in $S_i$ intersect the other scales.
One can for instance proceed inductively: first require that $I \ni 1$, and given $i \in I$, consider the first index $k > i$ such that one of the loops in $S_i$ does not intersect $A^k$, if $S_i \neq \emptyset$ (otherwise add $i+1$ to $I$ and repeat). If there is no other loop in $S_i$, define $[[i,k]] \cap I = [[i,k]] \setminus \inset{k-1}$. If there is another loop in $S_i$ and it intersects $A^k$ but not $A^{k+1}$, define $[[i,k+1]] \cap I = [[i,k+1]] \setminus \inset{k-1,k}$; if it intersects $A^{k+1}$, then define $[[i,k]] \cap I = [[i,k]] \setminus \inset{k-1}$.
This entails the following two properties:
\begin{enumerate}
    \item If a loop $\ell \in S_k$ for some $k \in I \setminus \inset{i}$ intersects $A^i$, then $\ell \in S_i$. Indeed, first consider the case $k<i$. Since $\ell$ also intersects $A^{i-1}$, we have $\ell \in S_{i-1}$. If $S_{i-1} = \inset{\ell}$, then by construction for $i$ to belong to $I$ we must have that $\ell$ intersects $A^{i+1}$, so $\ell \in S_i$. If $S_{i-1} = \inset{\ell, \ell'}$, then if $\ell$ does not intersect $A^{i+1}$ then $i$ will not be picked up by the construction ($k=i+1$ in this case and $k-1$ is never picked), which is a contradiction. Otherwise, if $k>i$ then for $\ell$ to intersect $A^i$ it must also intersect $A^{i+1}$ so that it belongs to $S_i$.
    
    \item The size of $I$ is at least $N/3$, since at least one of three consecutive integers in $[[1,N]]$ must belong to $I$.
\end{enumerate}

Then consider $\Gamma=\bigcup_{i \in I} \Gamma_i$ and abuse notation by denoting $\fil{S_i}=\bigcup_{\ell \in S_i} \fil{\ell}$, $\fil{S}=\bigcup_{i \in I} \fil{S_i}$. The first property of the construction of $I$ implies that the curves in $\Gamma_i$ and $\Gamma_j$ may share only the loops in $S_i \cap S_j$, so that the modulus splits additively (as in property \ref{modadd}) 
\begin{equation}
        \Mtb_{\D \setminus \filb{S}, X_n}(\Gamma)= \sum_{j \in I} \Mtb_{\D \setminus \filb{S_j}, X_n}(\Gamma_{j}) \geq \sum_{j \in I} \Mtb_{\D, X_n}(\Gamma_{j}) \geq \frac{\abs{I}}{4 \pi + 4 \spiky} \geq \frac{N}{12 \pi + 12 \spiky}
    \end{equation}
by Lemma~\ref{lem:lowerboundmod}.

The upper bound on the transboundary modulus in the image by $f_n$ in terms of $\abs{f_n(x)-f_n(y)}$ again follows from Lemma~\ref{lem:upperboundmod} once we have found a lower bound for the diameter of (one connected subcurve of) $f_n(\ga) \setminus \fil{f_n(S)}$ for all $\ga \in \Gamma$. Since each $\ga$ may intersect at most two disks in $f_n(S)$, we aim to apply Lemma~\ref{lem:2disks}: this requires a bit of care in our situation.

If $\abs{S_j}<2$ then we are brought back to Lemma~\ref{lem:1disk}. Otherwise, if $S_j = \inset{\ell,\ell'} \not\ni \partial \D$, then we may take $D=\filb{f_n(\ell)}$, $D' = \filb{f_n(\ell')}$, $U=\C \setminus (D \cup D')$, $u=f_n(x)$, $v=f_n(y)$ with the notation of the second part of the claim. By construction, $x$ and $y$ are connected in $\fil{\ga} \setminus (\fil{\ell} \cup \fil{\ell'})$. To extract $\eta_1, \eta_2$ from $f_n(\ga)$, consider for instance a path from $\infty$ to $u$ in $\overline{U}$: the connected component in $f_n(\ga)\cap U$ of its first intersection with $f_n(\ga)$ yields a path $\eta_1$. If its endpoints lie on the same disk, then it already separates $u,v$ from $\infty$ in $\overline{U}$ and we can in fact apply Lemma~\ref{lem:1disk} to bound its length from below in terms of $\abs{u-v}$. Otherwise, the set $U \setminus \eta$ remains connected, and considering another path from $\infty$ to $u$ in that domain, set $\eta_2$ as the connected component in $f_n(\ga)\cap U$ of its first intersection with $f_n(\ga)$. 

In the other case that $S_j = \inset{\partial \D,\ell'}$, then we are looking to apply the first part of the claim to $u=f_n(x),v=f_n(y)$, $D=\filb{f_n(\ell')}$, which doesn't contain $0$ given that $\ell'\neq \ell_1$ (the first scale $n_1$ is chosen so that $2^{-n_1}<\dist(\ell_1, \partial \D)$) and $\filb{f_n(\ell_1)}\ni 0$. In particular, $f_n(\ga)$ separates $f_n(x),f_n(y)$ from $0$. We now extract two subpaths of $f_n(\ga)$ as before, but using importantly that by choice of the first scale $n_1$ at the very beginning of Step 1, $\diam(\ell') <1/2$. For instance, since $\ga$ intersects $\partial \D$ at two points $a,b$, the connected components in $\ga \cap \D$ of each such point are arcs whose images we can define as $\eta_1,\eta_2$. The set $\D \setminus(\filb{\ell} \cup \eta_1 \cup \eta_2)$ has exactly two connected components: the fact that $x,y$ lies in a different one than $0$ is a consequence of the fact that $\diam(\ell') <1/2$ and $\diam(\ga)<1/2$. One can for instance follow a straight line from $0$ to $\partial \D$ that doesn't hit $\ga$, then follows $\partial \D$ until meeting $a$ or $b$, then reaches $x$ or $y$ without hitting $\ga$ again: this path from $0$ to $u$ hits $\ga$ just once and shows that the two points must lie in different components.

The claim then implies in both cases that each $f_n(\ga)\setminus f_n(S_j)$, $\ga \in \Gamma_j$ contains a subpath $\eta$ with diameter greater than $\const \cdot \abs{f_n(x)-f_n(y)}^2$. Lemma~\ref{lem:upperboundmod} then implies that

\begin{equation}\label{eq:concluarea}
c_\spiky N \leq \abs{f_n(x)-f_n(y)}^{-4}.
\end{equation}

By definition, $N$ can be expressed as
    \[
        N(\chi)=\sup \inset{j \geq 1: 2^{-n_j-1}>\chi},
    \]
and 
\[
\chi(x,y)=2 \inf_{\gamma: x \leftrightarrow y \text{ in } X} \diam(\gamma).
\]
    In particular,
    \begin{itemize}
        \item If $n_j=c_6 j$, then $N(\chi)\asymp \abs{\log(\chi)}/c_6$, and \eqref{eq:concluarea} reads
        \begin{equation}\label{eq:modfat}
            \abs{f_n(x)-f_n(y)} \leq \paren{\frac{c_\spiky\abs{\log(\chi)}}{c_6}}^{-1/4}.
        \end{equation}
        \item If $n_j \in [[2^{j}/\be_6, 2^{(j+1)}/\be_6]]$, then $N(\chi) \asymp \abs{\log(\be_6\abs{\log(\chi)})}$ (minus a random constant), and \eqref{eq:concluarea} reads
        \begin{equation}\label{eq:modcle}
            \abs{f_n(x)-f_n(y)} \leq \paren{ c_\spiky\abs{\log(\be_6\abs{\log(\chi)})}}^{-1/4}.
        \end{equation}
    \end{itemize}

\emph{Step 2: bound on $\de$ with three-loop crossing/bottleneck estimate}

Let $x,y \in X$. Step 1 was applied to $\chi$ given by $\chi(x,y)=2 \inf_{\gamma: x \leftrightarrow y \text{ in } X} \diam(\gamma)$.
The bottleneck estimate allows us to bound it in terms of the Euclidean distance between $x$ and $y$. Indeed, if $\chi(x,y)$ were greater than $2r$ there would be a loop $\ell$ that makes four crossings in $\ann{\abs{x-y},r}(\frac{x+y}{2})$, i.e. such that $\ell$ contains four disjoint subcurves with endpoints on both circles delimiting the annulus. This is impossible if $r=2^{-h_4(-\log_2\abs{x-y})}$.
\begin{itemize}
    \item If $h_4(r)=r-c_4$ (the case for uniformly quasicircle carpets or sufficiently cofat carpets), then $\chi \leq 2^{c_4+1}\abs{x-y}$, and \eqref{eq:modfat} becomes
    \[
        \abs{f_n(x)-f_n(y)} \leq \paren{\frac{c_\spiky\abs{\log(2^{c_4+1} \abs{x-y})}}{c_6}}^{-1/4}, \qquad \abs{x-y}<2^{-c_4}
    \]
    \item If $h_4(r)=\be_4 r$ (the case for CLE, $\kappa<4$), then $\chi \leq 2\abs{x-y}^{\be_4}$ for $\abs{x-y}<2^{-r_4^*}$ (with $r_4^*$ random), and \eqref{eq:modcle} becomes
    \[
        \abs{f_n(x)-f_n(y)} \leq \paren{c_\spiky\abs{\log(\be_6\abs{\log(2\abs{x-y}^{\be_4})})}}^{-1/4}
    \]
    as $\abs{x-y}\to 0$.\qedhere
\end{itemize}

\end{proof}

\subsection{Injectivity of the limiting map}\label{subsec:inj}

\subsubsection{Non-degeneracy of images of compact sets and boundary components}

The key ingredient to proving injectivity of the limiting map (Proposition~\ref{prop:inj}) is the following bound, which prevents compact connected sets of positive diameter to become too small in the image.

\begin{lemma}\label{lem:bilipschitz}
    For each compact connected set $K \subset X\setminus\partial\D$ containing more than one point, there exists a constant $\const_{\Sig, K}$ depending only on $K$ and the loop configuration $\inset{\ell_i}_{i \geq 1}$ such that for all $n \geq 1$,
    \begin{equation*}
        \const_{\Sig, K} \leq \M_\D(f_n(K), \partial \D).
    \end{equation*}
\end{lemma}

We follow the strategy outlined in Subsection~\ref{subsec:toyinj}, and refer to this section for intuition over the result as well.

\begin{proof}[Proof of Lemma~\ref{lem:bilipschitz}]
Let us first post-compose the uniformizing maps $(f_n)_{n \geq 1}$ with a Möbius map such that for each $n \geq 1$ the image of $f_n(K)$ (which we do not rename) is contained in a disk $D_{e^{-M}}$: this is just to make the following argument easier to present. By Lemma~\ref{lem:frommodtodisk} it further holds that $M \geq 2\pi/\M_{\D}(f_n(K),\partial \D)-3$.

Define now $\Gamma_i'$ as the set of non-contractible loops in $A^i \coloneqq \ann{e^{-2i-1}, e^{-2i}}$, for $0 \leq i \leq M/2-1$, and
\[
S_i' = \inset{f_n(\ell_j)| f_n(\ell_j) \cap A^i \neq \emptyset, (f_n(\ell_j) \cap A^{i-1} \neq \emptyset \text{ or } f_n(\ell_j) \cap A^{i+1} \neq \emptyset)}.
\]
Writing $S'=\bigcup_{i=0}^{M/2-1} S_i'$ and $S=f_n^{-1}(S')$, $\Gamma'=\bigcup_{i=0}^{M/2-1} \Gamma_i'$ and $\Gamma=f_n^{-1}(\Gamma')$, additivity and monotonicity of the modulus give 
\begin{align}\label{eq:addmodinj}
    \mtb{\D \setminus \filb{S'}}{f_n(X_n)}{f_n(\Gamma)} = \mtb{\D \setminus \filb{S'}}{f_n(X_n)}{\bigcup_{i=0}^{M/2-1} \Gamma'_{i}}= \sum_{i=0}^{M/2-1} \mtb{\D \setminus \filb{S_i'}}{f_n(X_n)}{\Gamma'_{i}}.
\end{align}
The terms in the sum can be bounded using Lemma~\ref{lem:lowerboundmod} and the fact that for any $f_n(\ell_j)$ that intersects $A^i$ but does not belong to $S_i$', $f_n(\ell_j) \subset D_{e^{-2 i + 2}}$, so that
\[
e^{4i}\sum_{f_n(\ell_j) : f_n(\ell_j) \cap A^{i}\ne\emptyset} \diam(f_n(\ell_j))^2 \leq \frac{4}{\pi} e^{4i} \area(D_{e^{-2 i + 2}}) = 4 e^{4}.
\]
Lemma~\ref{lem:lowerboundmod} then yields
\begin{equation}\label{eq:lowerboundmodinj}
    \mtb{\D \setminus \filb{S_i'}}{f_n(X_n)}{\Gamma'_i} \geq \inv{4 \pi + 16 e^{4}}.
\end{equation}
For the second step, we bound $\mtb{\D \setminus \filb{S}}{X_n}{\Gamma}$ from above.
First, Lemma~\ref{lem:fatcrossnb} implies that $\abs{S_i'} \leq H$ for all $i$ for some constant $H$. Then, let $\De_K^H=\De^H(K,\loopset)$ be the separation constant as in Definition~\ref{def:sep}: the supremum of all $\de>0$ such that for all $H$-tuples of distinct loops $(\ell_{i})_{i=1}^H$, whenever $\gamma$ is a curve in $\D$ that separates $K$ and $\partial \D$, then $\ga \setminus \paren{\bigcup_{i=1}^H\filb{\ell_i}}$ contains a connected component of diameter at least $\de$. Since $X$ is locally finite (implied by square summability of the diameters), Proposition~\ref{prop:finsepconst} implies that $\Delta_K^H$ is strictly positive, and Lemma~\ref{lem:upperboundmod} immediately yields
\[
\mtb{\D \setminus \filb{S}}{X_n}{\Gamma} \leq \frac{\pi + \Sig}{(\Delta_K^H)^2}.
\]
Wrapping up \eqref{eq:lowerboundmodinj} and \eqref{eq:addmodinj} we obtain:
\[
\frac{\lfloor M/2 \rfloor}{4 \pi + 16 e^{4}} \leq \frac{\pi + \Sig}{(\Delta_K^H)^2},
\]
which gives the desired bound after reorganizing. \qedhere
\end{proof}

Another ingredient to the proof of injectivity controls the image of the loop surrounding the origin; it is almost a consequence of Lemma~\ref{lem:bilipschitz}, which in fact directly implies one part of the result below.
\begin{lemma}\label{lem:l1}
    The disks $f_n(\ell_1)$ converge subsequentially in the Hausdorff sense to a centered disk $D_1$ of radius $0<r<1$.
\end{lemma}

\begin{proof}[Proof of Lemma~\ref{lem:l1}]
    As $(f_n(\ell_1))_{n\geq1}$ are centered disks, the limit of any subsequence converging in the Hausdorff sense must be a centered disk.
    Lemma~\ref{lem:bilipschitz} applied to $K=\ell_1$ readily implies that its radius $r$ is positive, and it remains to show that $r<1$. 
    
    Consider $n \geq 1$ fixed, $\Gamma$ the family of paths in $\D$ that connect $K$ to $\partial \D$, and $r_n=\diam(f_n(\ell_1))/2$. First, by considering the metric $\rho=1/\dist(\ell_1, \partial \D)$, $\rho_i = \diam(\ell_i)/\dist(\ell_1, \partial \D)$, we have that
    $$\Mtb_{\D,X_n}(\Gamma)\leq (\pi + \Sig)/\dist(\ell_1, \partial \D)^2.$$
    On the other hand, consider the radial segments $\ga_\theta=(r_ne^{i\theta},e^{i\theta}) \in f_n(\Gamma), \theta \in [0,2\pi)$. Any transboundary admissible metric $(\rho, (\rho_i)_{i=1}^n)$ for $\Mtb_{\D, f_n(X_n)}(f_n(\Gamma))$ must give transboundary length at least one to such segments, and integrating over $\theta \in [0,2\pi)$ yields
    \begin{align*}
        2 \pi &\leq \int_0^{2\pi} \int_{\ga_\theta \cap f_n(X_n)} \rho(z, \theta) \diz \di \theta + \sum_{i=2}^n \rho_i \int_0^{2\pi} \ind{\ga_\theta \cap f_n(\ell_i) \neq \emptyset} \di \theta  \\
        &\leq \inv{r_n} \iint_{f_n(X_n)} \rho \daz + \frac{2}{r_n}\sum_{i=2}^n \rho_i \diam(f_n(\ell_i)) \\
        &\leq \frac{4}{r_n} \paren{\iint_{f_n(X_n)} \abs{\rho}^2 \daz + \sum_{i=2}^n \rho_i^2}^{1/2} \area(\D \setminus f_n(\ell_1))^{1/2}.
    \end{align*}
    We conclude that $\Mtb_{\D, f_n(X_n)}(f_n(\Gamma)) \geq \frac{\pi r_n^2}{4(1-r_n^2)}$. Altogether this implies that
    \[
        \pi \frac{r_n^2}{4(1-r_n^2)} \leq \Mtb_{\D, f_n(X_n)}(f_n(\Gamma)) \leq \Mtb_{\D, X_n}(\Gamma)\leq (\pi + \Sig)/\dist(\ell_1, \partial \D)^2
    \]
    and thus $(r_n)_{n \geq 1}$ remains bounded away from $1$.
\end{proof}

The same conclusion follows similarly for the other disks $f_n(\ell_j)$ (except they are not centered), and one may extract a diagonal subsequence of $(f_n)_{n \geq 1}$ along which all $f_n(\ell_j)$ converge to disks $D_j$. Furthermore, with the knowledge that $(f_n(\ell_1))_{n \geq 1}$ converges subsequentially to a centered disk of non-trivial radius, it is easy to adapt the arguments of the proof of Lemma~\ref{lem:bilipschitz} to show a similar bound with $\partial \D$ replaced by $\partial f_n(\ell_1)$, namely that for each compact connected set $K \subset X\setminus\ell_1$ containing more than one point, there exists a constant $\const_{\Sig, K}'$ depending only on $K$ and the loop configuration $\inset{\ell_i}_{i \geq 1}$ such that for all $n \geq 1$,
    \begin{equation}\label{eq:injell1}
        \const_{\Sig, K}' \leq \M_\D(f_n(K), f_n(\ell_1)).
    \end{equation}
This will be useful to prevent continua from collapsing to a point on the boundary of $\partial \D$. 

\subsubsection{Proof of injectivity}

We are now ready to prove injectivity, corresponding to Proposition~\ref{prop:inj} and Theorem~\ref{thm:uniformiz}.

\begin{proof}[Proof of Proposition~\ref{prop:inj} and Theorem~\ref{thm:uniformiz} assuming Lemmas~\ref{lem:bilipschitz} and \ref{lem:l1}]
    First, we extend $(f_n)_{n \geq 1}$ to homeomorphisms $(F_n)_{n \geq 1}$ of the unit disk so that the sequence remains equicontinuous. Since $f_n:\overline{X_n} = \overline{\D} \setminus \bigcup_{i=1}^n \fil{\ell_i} \to \overline{\D} \setminus \bigcup_{i=1}^n D_i^n$ is a homeomorphism onto its image, $f_n\restr{\ell_i}: \ell_i \to \partial D_i^n$ is a homeomorphism too. One way to extend a homeomorphism $g : \Sp^1 \to \Sp^1$ is to set $G(z)=\abs{z}g(z/\abs{z}), G(0)=0$ (and note that $\sup_{z \in \overline{\D}}\abs{G} = \sup_{z \in \Sp^1} \abs{g}$). Thus given for each $i\leq n$ a homeomorphism $\psi_i: \filb{\ell_i} \to \overline{\D}$ provided by Schönflies' theorem, we define, for $z \in \fil{\ell_i}$ and $c_i^n$ the center of $D_i^n$,
    \begin{equation}\label{eq:extension}
        F_n(z)=\abs{\psi_i(z)} (f_n(\psi_i^{-1}(\frac{\psi_i(z)}{\abs{\psi_i(z)}}))-c_i^n) + c_i^n, \quad F_n(\psi_i^{-1}(0))=c_i^n.
    \end{equation}

    The resulting extensions are still locally equicontinuous. Let $\eps>0$. Given $z \in \overline{\D}$, if $z \in \fil{\ell_i}$ for some $i$ then first consider the case $z \neq \psi_i^{-1}(0)$. For $\eps>0$ and $x=\psi_i^{-1}(\frac{\psi_i(z)}{\abs{\psi_i(z)}})$, let $\de$ and $N$ be such that $\abs{f_n(y)-f_n(x)}<\eps$ on $D_\de(x)\cap \ell_i$ for $n \geq N$. Then for $\chi$ small enough (in particular smaller than $\min(\dist(z, \ell_i), \dist(z,\psi_i^{-1}(0)))$), $\inset{\psi_i^{-1}(\frac{\psi_i(w)}{\abs{\psi_i(w)}}): w \in D_\chi(z)}\subset D_\de(x)$ which implies that
    \[
        \sup_{D_\chi(z)} \abs{F_n(y)-F_n(z)} \leq \sup_{D_\de(x) \cap \ell_i} \abs{f_n(y)-f_n(x)} \leq \eps.
    \]
    If $z = \psi_i^{-1}(0)$, then choose $\chi$ small enough so that $\abs{\psi_i}<\eps/\sup_{\ell_i} \abs{f_n}$ on $D_\chi(z)$. If $z \in X$, let $\de$ and $N$ be such that $\abs{F_n(z)-F_n(y)}=\abs{f_n(z)-f_n(y)}<\eps$ for any $y \in X \cap D_\de(z)$ and $n \geq N$, and let $\chi \leq \de$ be small enough so that all loops $\ell_i$ that intersect $D_\chi(z)$ have diameter $\leq \de/2$, by local finiteness of the carpet. Those loops therefore lie entirely inside $D_\de(z)$, and by the choice of the extension for any $y$ inside such a loop we have $\abs{F_n(z)-F_n(y)}<\eps$. We conclude that $\abs{F_n(z)-F_n(y)}<\eps$ for all $y \in D_\chi(z)$.

    Since $f$ was obtained as the limit of $(f_n)_{n \geq 1}$ along a subsequence $(n_k)_{k \geq 1}$, by Arzelá-Ascoli (or arguing directly that $(F_{n_k})_{k \geq 1}$ converges to the extension $F$ of $f$, by an argument similar to the one above), the sequence $(F_{n_k})_{k \geq 1}$ converges to a continuous map $F:\overline\D \to \overline\D$. It is easily seen that $F \restr{X}=f$, and $F$ in fact corresponds to extending $f$ inside each $\ell_i$ in the same fashion as \eqref{eq:extension}. Furthermore, $F(X)\cap F(\fil{\ell_i}) = \emptyset$ for all $i \geq 1$ by construction.
    As $F$ is a uniform limit of homeomorphisms in the unit disk, it is a monotone map, i.e. preimages of points are compact connected sets: this is a consequence of the well-known theorem of Youngs \cite{youngs_homeomorphic_1948}. This theorem in fact establishes a correspondence between monotone maps on say the unit disk and uniform limits of homeomorphisms, but we are actually only interested in one direction, which is the easy one: we thus include a proof for the sake of completeness.

    Suppose for contradiction that there exists $z \in \overline{\D}$ such that $F^{-1}(z)$ is not connected, i.e. that there exist disjoint compact sets $A,B$ partitioning $F^{-1}(z)$. These sets can be separated by a curve $\gamma$, either closed if one of $A$ or $B$ is at positive distance from $\partial \D$, or with endpoints on $\partial \D$, so that $A$ and $B$ belong to different connected components in $\C \setminus \ga$ (resp. $\D \setminus \ga$). By uniform subsequential convergence, for $n$ large enough $\dist(F_n(\ga), z)>\dist(F(\ga),z)/2=\de$, but $F_n(A \cup B) \subset D_{\de/2}(z)$. This contradicts Jordan's theorem as then a continuous path from $F_n(A)$ to $F_n(B)$ in $\D \setminus F_n(\ga)$ would yield a continuous path from $A$ to $B$ that does not intersect $\ga$.

    Let us now conclude the proof of Proposition~\ref{prop:inj}. Given $z \in f(X)\setminus\partial \D$, the preimage $f^{-1}(z)=F^{-1}(z)$ is connected (and compact), and at positive distance from $\partial \D$ since $f_n(\partial \D) = \partial \D$ for all $n \geq 1$. If $f^{-1}(z)$ contained more than one point, then $\M_\D(f_n(f^{-1}(z)), \partial \D)$ would be bounded from below by Lemma~\ref{lem:bilipschitz}, but at the same time would converge subsequentially to $\M_\D(\inset{z}, \partial \D)=0$. For $z \in \partial \D$, the same argument applied to $\M_\D(f_n(f^{-1}(z)), \partial f_n(\ell_1))$ using \eqref{eq:injell1} shows that $f^{-1}(z)$ is a single point on $\partial \D$, and hence concludes that $f$ is injective.

    We finally deduce Theorem~\ref{thm:uniformiz}. From the choice of extension it is clear that injectivity of $f$ yields injectivity of $F$: for all $i \geq 1$, $F(\ell_i)$ is thus a Jordan curve and we may write
    \[
        f(X)=F(X)=F(\overline{\D}\setminus \bigcup_{i \geq 1} \fil{\ell_i}) = \overline{\D} \setminus \bigcup_{i \geq 1} \fil{F(\ell_i)}.
    \]
Furthermore, since $(f_n(\ell_i))_{n \geq 1}$ must converge subsequentially in Hausdorff distance to $f(\ell_i)=F(\ell_i)$ and $f_n(\ell_i)$ is a circle for all $n \geq i$, $f(\ell_i)$ must be a circle too. The diameters of these circles tend to zero since $\sum_i\diam(F(\ell_i))^2=\frac4\pi\sum_i\area(\fil{F(\ell_i)})\leq 4$. Finally, $f(X)$ has empty interior since $X$ has empty interior and $f$ is a homeomorphism.
    We conclude that $f(X)$ is a round carpet. 
\end{proof}

\section{Global square summability of the diameters of CLE loops}\label{sec:globalsum}

We now turn to the probabilistic core of our paper. In this section, we prove Theorem~\ref{thm:estimatecleintro}, recalled here, which establishes the property~\ref{def:GSS} of the CLE carpet. Note that we do {\it not} assume $U$ to be connected.

\begin{theorem}\label{thm:estimatecleintext}
    Let $8/3 < \kappa \leq 4$ and $U \subseteq \D$ be an open subset of $\D$ whose connected components are all simply connected. There exists a constant $\spikytot$ independent of $U$ such that if $\inset{\om_k}_{k \geq 1}$ denotes the loops of $\clek$ in $U$, we have
    \[
        \sdiam_U\coloneqq\sum_{k=1}^{+\infty} \diam(\om_k)^2,\qquad \E{\sdiam_U}\leq \spikytot \area(U) <+\infty,
    \]
    and in fact this random variable has finite moments of all orders, each uniformly bounded over $U \subset \D$.
\end{theorem}

$\sdiam_U$ corresponds to $\Sig_U$ in the previous sections, but we denote it in bold in the context of the CLE carpet to highlight that it is a random variable. Recall from Subsection~\ref{subsec:cle} that $\clek$ can be constructed from a Poisson point process of intensity $\alpha=\alpha(\ka)$ times the Brownian loop measure: we henceforth fix $\kappa$ and make the dependence of the constants below on $\kappa$ (or $\alpha$) implicit.

As explained in the introduction, this global estimate on the size of the CLE loops in fact boils down to a local estimate about the regularity of the `aspect ratio' of a single loop. Indeed, given a point $z$ in $U$, let $\om_z$ denote the loop surrounding $z$ (when it exists, which it does for Lebesgue-almost every $z \in U$) and recall the convention that $\area(\om_z)=\area(\fil{\om_z})$. We can write
\[
\sum_{\om \in \cle_\ka, \, \om \subset U} \diam(\om)^2 = \int_{U} \frac{\diam(\om_z)^2}{\area(\om_z)} \ind{\om_z \text{ exists}} \daz.
\]
It is then enough to show that $\frac{\diam(\om_z)^2}{\area(\om_z)}$ has finite moments of all orders, uniformly in $z$ and $U$ (by Jensen's inequality, higher moments of this ratio control higher moments of $\sdiam_U$). In what follows, we first present the result when $z=0$ and $U=\D$ for the sake of illustrating the argument, before working towards the general case.

\subsection{Global square summability: the bulk case}

We start by studying the shape of the cluster surrounding the origin in the unit disk.

\begin{proposition}\label{prop:estimatedisk}
    Consider $\cle_\ka$ in $\D$ and let $\om_0$ denote the loop that surrounds $0$ (such a loop exists almost surely). For all $q > 0$, we have $\E{\left(\diam^2(\om_0)/\area(\om_0)\right)^q}<+\infty$.
\end{proposition}

Let us first explain the ideas. For $j\geq0$,
write
\[
    D_j:=D_{2^{-j}}(0)=2^{-j}\D,\qquad C_j:=C_{2^{-j}}(0)=\partial D_j.
\]
Suppose for now that $\omega_0$ is of unit order. More concretely, suppose it intersects $D_1^c$. In this case, we can bound the diameter by $2$, and it becomes a question of whether the loop can have a small area. We consider two cases:

\begin{itemize}
    \item If $\om_0$ contains $D_2$, then the ratio $\diam^2(\om_0)/\area(\om_0)$ is bounded by $100$. 
    \item If $\om_0$ does not contain $D_2$, the cluster has to cross the annulus $\ann{1/4, 1/2}$. Lemma~\ref{lem:areacrossingD} below shows that the probability that the area of such a crossing is less than $\eps$ decays like $\exp(-c/\sqrt{\eps})$, which also gives the integrability of $\area(\mcalC)^{-q}$ for every $q>0$.
\end{itemize}

In the proof below, the only additional detail is that we have to sum over the scale of the cluster. For this, we will argue that the probability $\Pb{\om_0 \subset D_n}$ decays exponentially in $n$, and does so in a way that allows us to discover the cluster independently and apply the unit-scale argument.

Let us start by stating the above-mentioned lemma.

\begin{lemma}\label{lem:areacrossingD}
    Let $\mcalL_\D$ be a Brownian loop soup in $\D$ of intensity $\al \leq 1/2$, and consider the event $\outercross{\mcalL}{C_{1/4}, C_{1/2}}$ that the outermost cluster of $\mcalL_\D$ surrounding the origin, denoted $\mcalC$, crosses $C_{1/4}$ and $C_{1/2}$. Then there exists a constant $\tilde c'=\tilde c'(\al)$ such that for all $r>0$,
    \[
        \Pb{\outercross{\mcalL_\D}{C_{1/4}, C_{1/2}} \cap \inset{ \area(\mcalC) < r}} \leq \inv{\tilde c'}e^{- \al \tilde c'/r^{1/2}}.
    \]
    In particular, $\ind{\outercross{\mcalL_\D}{C_{1/4}, C_{1/2}}}/\area(\mcalC)$ has finite moments of all orders.
\end{lemma}

We first prove the proposition, and then return to this lemma.
\begin{proof}[Proof of Proposition \ref{prop:estimatedisk}]

Fix $8/3<\ka\leq 4$, and couple $\cle_\ka$ in $\D$ with a Brownian
loop soup $\mcalL$ of intensity $\al=\al(\ka)\leq 1/2$. For $j\geq0$,
write $\mcalL_j:=\inset{\ga\in\mcalL:\ga\subset D_j}$ and $\mcalF_j:=\si(\mcalL_j)$.  Let $\mcalC_0$ denote the outermost cluster surrounding the origin, and $\om_0=\partial(\fil{\mcalC_0})$ its outer boundary.

The decomposition over scales runs as follows. 
Consider the variables $(X_j)_{j\geq 0}$, where $X_j$ is the indicator that the loop soup contains a loop which is
contained and non-contractible in $D_j\setminus\overline{D_{j+1}}$.
The variables $(X_j)_{j\geq0}$ are i.i.d. Bernoulli, and we write
\[
    p\coloneqq \Pb{X_0=1}>0.
\]
The events
\begin{align*}
B_{n} \coloneqq \inset{\om_0 \subset D_{n-1}, \om_0 \not \subset D_{n}}, \quad n \geq 1,
\end{align*}
form a partition of the probability space up to a null set (the loop $\om_0$ exists almost surely), and
\begin{equation}\label{eq:H_n}
B_n \subset H_n \coloneqq \inset{X_0 = \dots = X_{n-2}=0}, \qquad \Pb{H_n} = (1-p)^{n-1}.
\end{equation}
To see the inclusion, suppose that $X_j=1$ for some $j\leq n-2$. Then the corresponding loop surrounds the origin and lies outside $D_{n-1}$. If it belongs to $\mcalC_0$, then $\mcalC_0$ is not contained in $D_{n-1}$; if it belongs to another cluster, that cluster surrounds $\mcalC_0$, contradicting the outermost choice of $\mcalC_0$. Both alternatives contradict $B_n$. The event $H_n$ is also independent of $\mcalF_{n-1}$.

We now decompose $B_n = B_{n,o} \cup B_{n,\times}$ with
\[
B_{n,o} = \inset{\om_0 \subset D_{n-1}, \om_0 \not \subset D_{n}, D_{n+1} \subset \fil{\om_0}}
\]
and 
\[
B_{n,\times} = \inset{\om_0 \subset D_{n-1}, \om_0 \not \subset D_{n}, D_{n+1} \not \subset \fil{\om_0}}.
\]
In the first case 
$\diam^2(\om_0)/\area(\om_0)$ is bounded by $100$, and we have
 \begin{equation}\label{eq:B_no}
        \E{\left(\frac{\diam(\om_0)^2}{\area(\om_0)} \ind{B_{n,o}}\right)^q} \leq 100^q \Pb{H_n} \leq 100^q(1-p)^{n-1}.
    \end{equation}
In the second case, we observe that $B_{n, \times} \subseteq H_n \cap \outercross{\mcalL_{n-1}}{C_{n+1}, C_{n}}$. Furthermore, because $H_n$ is independent of $\mcalF_{n-1}$, the two events are independent. Using scale invariance of the loop soup, we can then map $D_{n-1}$ to $\D$ and apply Lemma~\ref{lem:areacrossingD} to conclude that 
 \begin{equation}\label{eq:B_nx}
        \E{\left(\frac{\diam(\om_0)^2}{\area(\om_0)} \ind{B_{n,\times}}\right)^q} \leq c_q \Pb{H_n} \leq c_q(1-p)^{n-1},
    \end{equation}
    for some constant $c_q > 0$.
Combining the two equations gives
\[
\E{\left(\frac{\diam(\om_0)^2}{\area(\om_0)} \ind{B_n}\right)^q} \leq (100^q+c_q)(1-p)^{n-1}
\]
and summing over $n$ concludes the proof.
\end{proof}

We now turn to the proof of Lemma~\ref{lem:areacrossingD}. We establish an important intermediate result.

\begin{lemma}[Fattening lemma]\label{lem:fattening}
    For any $0<\eps<1/2$, consider a Brownian loop soup $\mcalL$ of intensity $0<\al\leq 1/2$ in $\D$ restricted to loops having diameter $\leq \eps$, and for $0<r<\eps/8$ let $\mcalL_r \subset \mcalL$ be the set of loops that are contained and non-contractible in some annulus $\ann{r/2,2r}\subset \D$. There exists $\tilde \const$ independent of $r$ such that for any curve $\eta \subset (1/2)\D$ with $\diam(\eta)\geq 1/4$ and $\mcalC_\eta^{\eps}$ the union of $\eta$ and all loops of $\mcalL$ that intersect it,
    \begin{equation}\label{eq:fattening1}
        \Pb{\area(\mcalC_\eta^{\eps}) < \pi r^2/4} \leq \Pb{\not\exists \ga \in \mcalL_r:\ga \cap \eta \neq \emptyset} \leq \exp(-\al \tilde c/r).
    \end{equation}
In particular, for every $p\geq 1$ there exists a constant $\const_{\al, p,\eps}<\infty$ (depending only on $\al, \eps$ and $p$, but not on $\eta$) such that
    \begin{equation}\label{eq:fattening2}
        \E{\inv{\area(\mcalC_\eta^{\eps})^p}}\leq \const_{\al, p,\eps}.
    \end{equation}
\end{lemma}

\begin{proof}
Let $0<r<\eps/8$ be arbitrary and let $P_r$ be the set of points $z$ such that $\dist(z,\eta)<r/2$. Notice that $\area(P_r) \geq Cr$ for some constant $C$ independent of $\eta$ since $\diam(\eta)\geq 1/4$ (actually, $\area(P_r)$ is minimized when $\eta$ is a segment).
Recall from Subsection~\ref{subsec:cle} that the Brownian loop measure in $\C$ can be realized as the pushforward of
\[
\abs{\di z}^2 \otimes \inv{4\pi \rho^3} \ind{\rho>0} \di \rho \otimes \mu_{\C, 1}^\#,
\]
by the map $(z,\rho,\gamma)\mapsto z + \rho\gamma$,
where $\mu_{\C, 1}^\#$ is the probability measure on Brownian bridges of duration $1$ from $0$ to $0$ in $\C$.

Any loop of the form $z+\rho \ga$, $z \in P_r$, $\rho \in (r/2,r)$, $\ga$ with outer boundary in $2 \D$ and surrounding $\D$ (such a set having mass $m_0>0$ for $\mu_{\C, 1}^\#$) intersects $\eta$, since it must contain a point of $\eta$ in its filling, and has $\diam(z+\rho \ga) \leq 4r<\eps/2<1/4\leq \diam(\eta)$ so that $\eta$ is forced to cross the loop. Consequently, if the set of such loops is non-empty, then $\area(\mcalC_\eta^\eps) \geq \pi r^2/4$. Since the mass of this set of loops is greater than
\[
m_0 \area(P_r) \int_{r/2}^{r} \inv{\rho^3} \di \rho \geq \frac{\tilde \const}{r},
\]
it follows that under the law of the loop soup, $\Pb{\area(\mcalC_\eta^\eps) < \pi r^2/4} \leq \exp(-\al \tilde c/r)$ for all $0<r<\eps/8$, which is inequality~\eqref{eq:fattening1}. Now for any $p>0$,
\begin{align*}
    \E{\inv{\area(\mcalC_\eta^\eps)^p}} &= \int_{0}^{+\infty} \Pb{\area(\mcalC_\eta^\eps)^{-p}>x} \di x \\
    &= \int_{0}^{+\infty} \Pb{\area(\mcalC_\eta^\eps)<x^{-1/p}} \di x \\
    &\leq \paren{\frac{256}{\pi \eps^2}}^p +  \int_{(\frac{256}{\pi \eps^2})^p}^{+\infty} e^{-\al \tilde \const\sqrt{\pi}x^{1/(2p)}/2} \di x \eqqcolon \const_{\al, p,\eps} < + \infty.\qedhere
\end{align*}
\end{proof}

\begin{proof}[Proof of Lemma~\ref{lem:areacrossingD}]
    We decompose $\mcalL_\D=\mcalL_{\text{round}}\cup\mcalL^\perp$, where $\mcalL_{\text{round}}$ is a PPP of loops in $\D$ of the form $z+\rho \ga$, $z \in \D$, $\rho \in (r/2,r)$, $\ga$ is a Brownian bridge of duration $1$ from $0$ to $0$ in $\C$ with outer boundary in $\ann{1,2}$, and $\mcalL^\perp$ is a PPP of all other Brownian loops in $\D$, so that $\mcalL_{\text{round}}$ and $\mcalL^\perp$ are independent.
    
    Let us start by noticing that if $\mcalK$ is a random crossing cluster (in particular of diameter $\geq 1/4$) independent of $\mcalL_{\text{round}}$,
    then it contains in particular a curve connecting $(1/2)\partial \D$ to $(1/4)\partial \D$ which can be chosen according to an arbitrary deterministic rule, and \eqref{eq:fattening1} from the fattening lemma~\ref{lem:fattening} implies that
    \[
        \Pb{\forall \ga \in \mcalL_{\text{round}}, \mcalK \cap \ga = \emptyset  | \mcalK} \leq \exp(- \al \tilde c/r).
    \]
    Let now $\mcalK$ be the outermost cluster of $\mcalL^\perp$ that surrounds $0$ and recall that $\mcalC$ denotes the outermost cluster of $\mcalL_\D$ that surrounds $0$, with the notation $\area(\mcalC) \coloneqq \area(\fil{\mcalC})$. Let us work on the event
    \[
    \outercross{\mcalL_\D}{C_{1/4}, C_{1/2}} \cap \inset{\area(\mcalC) \leq \pi r^2/4}=\inset{\mcalC \cap C_{1/4} \neq \emptyset, \mcalC \cap C_{1/2} \neq \emptyset} \cap \inset{\area(\mcalC) \leq \pi r^2/4}.
    \]
    First, it must hold that $\mcalK \cap C_{1/2}\neq\emptyset$ and $\mcalK \cap C_{1/4}\neq\emptyset$, as otherwise for $\mcalC$ to cross this annulus we would need to have $\mcalC \neq \mcalK$, i.e. a loop in $\mcalL_{\text{round}}$ must be part of $\mcalC$, which would contradict $\area(\mcalC) \leq \pi r^2/4$. Second, no loop of $\mcalL_{\text{round}}$ can intersect $\mcalK$, as then the cluster $\mcalK'$ thus formed would have $\area(\mcalK')\geq \pi r^2/4$ and would be included in $\fil{\mcalC}$ since $\mcalC$ is by definition the outermost cluster surrounding zero.
    We deduce that
    \[
        \outercross{\mcalL_\D}{C_{1/4}, C_{1/2}} \cap \inset{\area(\mcalC) \leq \pi r^2/4} \subset \inset{\mcalK \cap C_{1/2}\neq\emptyset, \mcalK \cap C_{1/4}\neq\emptyset} \cap \inset{\forall \ga \in \mcalL_{\text{round}}, \mcalK \cap \ga = \emptyset}.
    \]
    We may thus conclude that
    \begin{align*}
        &\Pb{\outercross{\mcalL_\D}{C_{1/4}, C_{1/2}} \cap \inset{ \area(\mcalC) < \pi r^2/4}} \\
        &\qquad\leq \Pb{\inset{\mcalK \cap C_{1/2}\neq\emptyset, \mcalK \cap C_{1/4}\neq\emptyset} \cap \inset{\forall \ga \in \mcalL_{\text{round}}, \mcalK \cap \ga = \emptyset}} \\
        &\qquad= \E{\Pb{\forall \ga \in \mcalL_{\text{round}}, \mcalK \cap \ga = \emptyset |\mcalK}\ind{\mcalK \cap C_{1/2} \neq \emptyset, \mcalK \cap C_{1/4} \neq \emptyset}} \\
        &\qquad\leq \exp(- \al \tilde c/r).
        \qedhere
    \end{align*}
    \end{proof}

\begin{remark}
	One may proceed differently in the proof of Lemma~\ref{lem:fattening}: by fitting $O(1/r)$ pairwise disjoint annuli $\ann{r/2,r}$ along $\eta$, the probability $p_0$ that each fixed annulus contains a non-contractible round loop is independent of $r$, and Chernoff's bound yields exponential decay of the probability that less than $p_0/(2r)$ annuli contain a round loop. This in fact establishes exponential decay of the tails of $1/\area(\mcalC_\eta^\eps)$: we are grateful to Émile Averous for suggesting this improvement. Establishing such decay in Lemma~\ref{lem:areacrossingD} however would require additional ideas, and since polynomial decay is sufficient for our purposes, we do not prove exponential moments in Proposition~\ref{prop:estimatedisk}.
	\end{remark}

\subsection{Global square summability: the general case}

\subsubsection{Proof of Theorem~\ref{thm:estimatecleintext} conditional on technical lemmas}

For the general case, the main step remains the same -- the lower tail for the area of a crossing cluster decays fast enough for integrability. However, there are a few differences that require new ingredients. 

First, for the area bounds one needs to control the area of crossings near the boundary, uniformly in the form of the boundary. To do so, we first bound the probability that crossings remain close to the boundary.

\begin{lemma}[Crossings close to the boundary are uniformly unlikely]\label{lem:boundaryPPP}
    Let $U \subset \D$ be a connected and simply connected subdomain of the unit disk and denote, for $\eps>0$,
    \[
        U_\eps \coloneqq \inset{z \in U: \dist(z, \partial U) \geq \eps}.
    \]
    Let $\mcalL_{\partial \eps}$ be the Brownian loop soup in $U \setminus U_\eps$ of intensity $\al \leq 1/2$. There exists a constant $\const >0$ independent of $U$ such that
    \[
        \Pb{\cross{\mcalL_{\partial \eps}}{C_{1/4}, C_{1/2}}} \leq \inv{\const} e^{-\const \eps^{-1/4}}.
    \]
\end{lemma}

For all other crossings, the fattening Lemma~\ref{lem:fattening} provides the necessary control, and we prove the following lemma at the end of this section. It can be viewed as a generalization of Lemma~\ref{lem:areacrossingD} for arbitrary domains.

\begin{lemma}\label{lem:areacrossingU}
    Let $U \subset \D$ be a connected and simply connected subdomain of the unit disk and let $\outercross{\mcalL_U}{C_{1/4}(0), C_{1/2}(0)}$ be the event that $\mcalC$, the outermost cluster surrounding the origin relative to a Brownian loop soup $\mcalL_U$ in $U$, crosses $\ann{1/4, 1/2}$.
    Then there exists a constant $\bar \const$ independent of $U$ such that for all $r>0$,
    \[
        \Pb{\outercross{\mcalL_U}{C_{1/4}, C_{1/2}} \cap \inset{\area(\mcalC) < r}}\leq \inv{\bar \const}e^{- \al \bar \const r^{-1/10}}.
    \]
    In particular, for each $q \geq 1$ there exists $\const_q$ such that for any $x \geq 1$,
    \[
        \E{\inv{\area(\mcalC)^q} \ind{\outercross{\mcalL_U}{C_{1/4}, C_{1/2}}, \area(\mcalC) \leq 1/x}} \leq \inv{\const_q} e^{-\al \const_q x^{1/10}}.
    \]
\end{lemma}

The second difference from the bulk-case proof of Proposition~\ref{prop:estimatedisk} is that the loop around a point near the boundary no longer has a uniformly positive chance to be of unit size. In fact, the probability that the cluster has diameter $\eps$ is maximal for $\eps$ of order $\dist(z, \partial U)$. Write $T_z=-\log_2\dist(z,\partial U)$. At scales finer than $T_z$, the disk-case estimates apply. For coarser scales $n\ll T_z$, a surrounding cluster of diameter comparable to $2^{-n}$ forces a two-arm crossing, centered at $z$, between radii comparable to $\dist(z,\partial U)$ and $2^{-n}$. The probability of this crossing decays exponentially in $T-n$, uniformly over simply connected domains.

\begin{lemma}[Uniform two-arm event]\label{lem:unif2arm}
    Let $U \subset \D$ be a connected and simply connected subdomain of the unit disk.
    There exist $\overline{\xi_2}>0$ and $\const>0$ independent of $U,r,R$ such that for all $0<r<R<1$,
    \[
        \Pb{\exists \, \om \in \clek(U): \om \cap C_r(0) \neq \emptyset, \om \cap C_R(0) \neq \emptyset} \leq \const (r/R)^{\overline{\xi_2}}.
    \]
\end{lemma}

The proof of this last lemma is deferred to Section~\ref{sec:spiky}, where we discuss CLE arm events (events for certain crossing configurations in CLE) more generally. We finish the proof of Theorem~\ref{thm:estimatecleintext} before turning to the proof of the lemmas~\ref{lem:boundaryPPP} and \ref{lem:areacrossingU}.

\begin{proof}[Proof of Theorem~\ref{thm:estimatecleintext}]
    Fix $8/3<\ka\leq 4$, and couple $\cle_\ka$ in $U$ with a Brownian loop soup $\mcalL$ of intensity $\al=\al(\ka)\leq 1/2$. Given $z \in U$, write $D_0 \coloneqq \D$ and, for $j\geq 1$,
    \[
        D_j:=D_{2^{-j}}(z),\qquad C_j:=\partial D_j,\qquad
    \mcalL_j:=\inset{\ga\in\mcalL:\ga\subset D_j},
    \]
    and let $\mcalF_j:=\si(\mcalL_j)$. Let $T \in \N$ be such that $D_{T} \subset U, D_{T-1} \not \subset U$.

    Let $\mcalC_j$ denote the outermost cluster of $\mcalL_j$ surrounding $z$, $\om_j=\partial(\fil{\mcalC_j})$.
    We have to prove that for each $q \geq 1$,
    \[
        \E{\frac{\diam(\om_0)^{2q}}{\area(\om_0)^q}}< \const_q.
    \]

The events
\begin{align*}
B_{s} = \inset{\om_0 \subset D_{s}, \om_0 \not \subset D_{s+1}}, \quad 0 \leq s \leq T-1
\end{align*}
form a partition together with $B_{T}\coloneqq\inset{\om_0 \subset D_{T}}$. First observe that
\begin{equation}
    \om_0\cap D_{T-1}\neq\emptyset.
\end{equation}
Indeed, if $\om_0$ were disjoint from $D_{T-1}$, then the disk $D_{T-1}$, which contains $z$, would be contained in $\fil{\om_0} \subset U$, which is impossible since $D_{T-1} \not \subset U$ by definition of $T$. This implies in particular that for $s \leq T-3$,
\begin{equation}\label{eq:Bs}
        B_{s} \subset \armE_2^{V_s}(2^{-T+1}, 2^{-s-1})(\mcalL_{s}),
    \end{equation}
    where $V_s$ is the connected component of $z$ in $U \cap D_{s}$, and $\armE_2^{V_s}(2^{-T+1}, 2^{-s-1})(\mcalL_{s})$ is the two-arm event that a cluster of $\mcalL_{s}$ in $V_s$ has its outer boundary crossing $D_{T-1}, D_{s+1}$. Notably, $V_s$ is simply connected because any curve $\eta \subset V_s$ bounds a region contained in both simply connected domains $U$ and $D_s$, hence in the same component $V_s$.

We further decompose
\begin{align*}
    B_s&=B_s^{\text{thin}} \cup B_s^{\text{fat}}, \\
    B_s^{\text{thin}}&=B_s \cap \inset{\area(\om_0)\leq 2^{-2s-\overline{\xi_2} (T-s)/(2q)}}, \\
    B_s^{\text{fat}}&=B_s \cap \inset{\area(\om_0)>2^{-2s-\overline{\xi_2} (T-s)/(2q)}}.
\end{align*}

Let us now explain how to bound $\E{\diam(\om_0)^{2q}/\area(\om_0)^q \ind{E}}$, where $E$ ranges over the events appearing in the decomposition
\[
    B_T \cup B_{T-1} \cup B_{T-2} \cup \bigcup_{s=0}^{T-3} (B_s^{\text{thin}} \cup B_s^{\text{fat}}).
\]

\begin{itemize}
    \item $E=B_T$: Proposition~\ref{prop:estimatedisk} with scale invariance of the loop soup shows that
    \[
    \E{\frac{\diam(\om_0)^{2q}}{\area(\om_0)^q} \ind{B_T}} \leq \E{\frac{\diam(\om_T)^{2q}}{\area(\om_T)^q}} \leq \const_q
    \]
    with $\const_q$ independent of $T$ and $U$.

    \item $E=B_{T-1}$: either $D_{T+1} \subset \fil{\om_0}$, in which case $\diam(\om_0)^{2q}/\area(\om_0)^q\leq (64/\pi)^q$, or $\om_0$ intersects both $C_{T+1}$ and $C_T$. When scaling $D_{T-1}$ by $2^{T-1}$, $2^{T-1} \om_0$ is the outermost cluster of $2^{T-1} \mcalL_{T-1} \laweq \mcalL_{2^{T-1}V_{T}}$ that surrounds zero and crosses $C_{1/2}$ and $C_{1/4}$: Lemma~\ref{lem:areacrossingU} implies that
    \[
        \E{\inv{\area(2^{T-1}\om_0)^q}} = 2^{-2q(T-1)} \E{\inv{\area(\om_0)^q}} \leq \const_{q}.
    \]
    Together with the bound $\diam(\om_0)\leq 2^{-T+2}$, we obtain
    \[
         \E{\frac{\diam(\om_0)^{2q}}{\area(\om_0)^q} \ind{B_{T-1}, \om_0 \cap C_{T} \neq \emptyset}} \leq 2^{2q} \const_{q}.
    \]
    The exact same argument (shifting the indices by $-1$) covers the case $E=B_{T-2}$.
    
    \item $E=B_{s}^{\text{fat}}$, $s \leq T-2$: let us prove that
    \begin{equation}\label{eq:B_sTc}
        \E{\frac{\diam(\om_0)^{2q}}{\area(\om_0)^q} \ind{B_{s}^{\text{fat}}}} \leq \const_q 2^{- \overline{\xi_2} (T-s)/2}.
    \end{equation}
    Indeed, on $B_{s}^{\text{fat}}$, we can bound $\diam(\om_0)^{2q}/\area(\om_0)^q$ by $2^{\overline{\xi_2} (T-s)/2 + 4q}$ since also $\diam(\om_0)^{2q} \leq 2^{-2qs+2q}$. We can bound the probability of $B_{s}^{\text{fat}}$ by applying Lemma~\ref{lem:unif2arm} to the two-arm event $\armE_2^{V_s}(2^{-T+1}, 2^{-s-1})(\mcalL_{s})$ appearing in \eqref{eq:Bs}. When scaling by $2^{s-1}$, $C_{2^{-T+1}}$ and $C_{2^{-s-1}}$ are sent to $C_{2^{-(T-s)}}$ and $C_{1/4}$ respectively, and since $2^{s-1} {V_s}$ is connected and simply connected, we are exactly in the setting of Lemma~\ref{lem:unif2arm}. We obtain that
    \begin{equation*}
        \Pb{B_{s}} \leq \const 2^{- \overline{\xi_2} (T-s)}.
    \end{equation*}

    We conclude this subcase with
    \begin{align*}
        \E{\frac{\diam(\om_0)^{2q}}{\area(\om_0)^q} \ind{B_{s}^{\text{fat}}}}\leq 2^{\overline{\xi_2} (T-s)/2 + 4q} \Pb{B_{s}}
        \leq \const 2^{\overline{\xi_2} (T-s)/2 + 4q} 2^{-\overline{\xi_2} (T-s)} \leq \const_q 2^{- \overline{\xi_2} (T-s)/2}. 
    \end{align*}
    
    \item $E=B_{s}^{\text{thin}}$, $s \leq T-3$: we claim that
    \begin{equation}\label{eq:B_sT}
        \E{\frac{\diam(\om_0)^{2q}}{\area(\om_0)^q} \ind{B_{s}^{\text{thin}}}} \leq \inv{\const_q} e^{- \const_q 2^{\overline{\xi_2} (T-s)/(20q)}}.
    \end{equation}
    On $B_{s}^{\text{thin}}$, when scaling $D_{s-1}$ by $2^{s-1}$, $2^{s-1} \om_0$ is the outermost cluster of $2^{s-1} \mcalL_{s-1} \laweq \mcalL_{2^{s-1}{V_s}}$ that surrounds zero, crosses $C_{1/2}$ and $C_{1/4}$, and has area $\leq 2^{-\overline{\xi_2} (T-s)/(2q)-2}$.
    Applying Lemma~\ref{lem:areacrossingU} to the simply connected domain $2^{s-1}{V_s}$ gives
    \begin{align*}
        \E{\inv{\area(\om_0)^q} \ind{B_{s}^{\text{thin}}}} &\leq \E{\inv{\area(\om_0)^q} \ind{\outercrossz{\mcalL_{s-1}}{C_s,C_{s+1}}} \ind{\area(\om_0)\leq  2^{-2s-\overline{\xi_2} (T-s)/(2q)}}} \\
        &\leq 2^{2qs-2q} \E{\inv{\area(2^{s-1}\om_0)^q} \ind{\outercrossz{\mcalL_{2^{s-1}V_s}}{C_{1/2},C_{1/4}}} \ind{\area(2^{s-1}\om_0)\leq 2^{-\overline{\xi_2} (T-s)/(2q)-2}}} \\
        &\leq \inv{\const} 2^{2qs-2q}e^{- \const 2^{\overline{\xi_2} (T-s)/(20q)}}.
    \end{align*}
    Since $\diam(\om_0)^{2q}\leq 2^{-2qs+2q}$ on $B_s$, we conclude that
    \begin{align*}
        \E{\frac{\diam(\om_0)^{2q}}{\area(\om_0)^q} \ind{B_s^{\text{thin}}}} \leq \inv{\const_q} e^{- \const_q 2^{\overline{\xi_2} (T-s)/(20q)}}.
    \end{align*}
    \end{itemize}

We finally complete the proof using the decomposition:
\begin{align*}
    \E{\frac{\diam(\om_0)^{2q}}{\area(\om_0)^q}}
    &\leq \E{\frac{\diam(\om_0)^{2q}}{\area(\om_0)^q} \ind{B_{T}}} + \E{\frac{\diam(\om_0)^{2q}}{\area(\om_0)^q} \ind{B_{T-1} \cup B_{T-2}}} \\
    &\qquad\qquad+ \sum_{s=0}^{T-3} \paren{\E{\frac{\diam(\om_0)^{2q}}{\area(\om_0)^q} \ind{B_s^{\text{fat}}}} + \E{\frac{\diam(\om_0)^{2q}}{\area(\om_0)^q} \ind{B_s^{\text{thin}}}}} \\
    &\leq \const_q + \sum_{s=0}^{T-3} (\const_q 2^{- \overline{\xi_2} (T-s)/2} + \inv{\const} e^{- \const_q 2^{\overline{\xi_2} (T-s)/(20q)}})
\end{align*}
which is bounded uniformly over $T$.
\end{proof}

\subsubsection{Technical lemmas}

\begin{proof}[Proof of Lemma~\ref{lem:boundaryPPP}]
We first prove that loops of diameter $\geq \sqrt{\eps}$ are very unlikely: the probability that the remaining loops realize a crossing then decays superpolynomially in $\eps$, even after relaxing the hypothesis that these loops remain in $U \setminus U_\eps$.
    \emph{Step 1: loops of diameter $\geq \sqrt{\eps}$ are unlikely.} Fix $x \in \D$ and let $Q_i, Q_o$ be squares of side length $\sqrt{\eps}/\sqrt{8}$ (resp. $\sqrt{\eps}/\sqrt{2}$) centered at $x$. Let us start by arguing that
    \begin{equation}\label{eq:boundbb}
        \mloop_{U \setminus U_\eps}(\partial Q_i, \partial Q_o) \leq \inv{\const} e^{- \const/\sqrt{\eps}}.
    \end{equation}
     We use the bound given by Lemma~\ref{lem:decomploopmeas}:
    \begin{equation}\label{eq:decompmu}
        \mloop_{U \setminus U_\eps}(\partial Q_i, \partial Q_o) \leq -\log(1-p_{\partial Q_i, \partial Q_o,U\setminus U_\eps}'),
    \end{equation}
    where $p_{\partial Q_i, \partial Q_o,U\setminus U_\eps}'$ is the supremum of the probabilities that a Brownian motion started at a point of $\partial  Q_i$ (resp. $\partial  Q_o$) hits $\partial Q_o$ (resp. $\partial Q_i$) before exiting $U \setminus U_\eps$.

Notice that at each point $y \in Q_o \cap (U \setminus U_\eps)$, we have $\dist(y,\C \setminus U) < \eps$, and $\C \setminus U$ is connected since $U$ is simply connected: the Beurling estimate thus implies the existence of a constant $p'$ such that the probability that a Brownian motion started at $y$ hits $\C \setminus U$ before exiting $D_{2\eps}(y)$ is bounded below uniformly by $p'$. By scale invariance, $p'$ is independent of $\eps$. If we define $(Q_j)_{j=1}^N$ to be squares centered at $x$ of side length $\sqrt{\eps}/\sqrt{8} + 4j \eps$, $N=\lfloor 1/(4 \sqrt{8 \eps}) \rfloor$, then a Brownian path $B$ started at $w \in \partial Q_o$ that hits $\partial Q_i$ must successively hit $\partial Q_j$, and at each hitting point has a probability uniformly bounded from below by $p'$ of exiting $U$ before hitting $\partial Q_{j+1}$. By the strong Markov property, the probability that it reaches $\partial Q_i$ before exiting $U \setminus U_\eps$ is therefore bounded by $(1-p')^{1/(2 \sqrt{8 \eps})}$. A similar bound on the probability with $\partial Q_i$ and $\partial Q_o$ reversed follows by the exact same considerations. We conclude from \eqref{eq:decompmu} that for $\eps$ small enough, $\mloop_{U \setminus U_\eps}(\partial Q_i, \partial Q_o) \leq e^{- \const/\sqrt{\eps}}/c$.

    Now, $\D$ can be covered by $O(\eps^{-1})$ pairwise interior-disjoint squares $Q_i(z_j)$ of side length $\sqrt{\eps}/\sqrt{8}$ and centers $(z_j)_{j=1}^{O(\eps^{-1})}$. If $Q_o(z_j)$ denotes the square with the same center and side length $\sqrt{\eps}/\sqrt{2}$, then given any loop $\ga$ of diameter $\geq \sqrt{\eps}$, an arbitrary point $z \in \ga$ must lie in $Q_i(z_j)$ for some $z_j$, and since the diameter of $\ga$ is at least as large as that of $Q_o(z_j)$, it must intersect both $Q_i(z_j)$ and $Q_o(z_j)$. The union bound then entails that the mass of loops of diameter greater than $\sqrt{\eps}$ is bounded by $\exp(-\const/\eps^{1/2})/(c \eps)$. We conclude that
    \begin{equation}\label{eq:boundppp}
        \Pb{\exists \gamma \in \mcalL_{\partial \eps}: \diam(\ga) \geq \sqrt{\eps}} \leq 1-\exp(-\frac{\al}{\const \eps} e^{-\const/\sqrt{\eps}} ) \leq \frac{1}{\const'} e^{-\const'/\sqrt{\eps}},
    \end{equation}
    absorbing polynomial terms by changing the constant.
    
    \emph{Step 2: crossings with loops of diameter $< \sqrt{\eps}$ are unlikely.} Decompose $\mcalL_{\partial \eps}=\mcalL_{\partial \eps, \geq \sqrt{\eps}} \cup \mcalL_{\partial \eps, < \sqrt{\eps}}$ as a sum of two Poisson point processes of loops of diameter greater than (resp. less than) $\sqrt{\eps}$. Also let $\mcalL_{< \sqrt{\eps}}$ denote the Brownian loop soup in the unit disk restricted to loops of diameter $<\sqrt{\eps}$, but not necessarily remaining in $U \setminus U_\eps$. We claim the following:
    \begin{claim}\label{claim:crossingloopsoup}
        The following bound holds:
        \[
        \Pb{\cross{\mcalL_{\partial \eps, <\sqrt{\eps}}}{C_{1/4}, C_{1/2}}} \leq \Pb{\cross{\mcalL_{<\sqrt{\eps}}}{C_{1/4}, C_{1/2}}} \leq \const^{-1} e^{-\const \eps^{-1/4}}.
        \]
    \end{claim}
    Together with \eqref{eq:boundppp}, we would conclude that
    \begin{align*}
        \Pb{\cross{\mcalL_{\partial \eps}}{C_{1/4}, C_{1/2}}}\leq \Pb{\mcalL_{\partial \eps, \geq \sqrt{\eps}} \neq \emptyset} + \Pb{\mcalL_{\partial \eps, \geq \sqrt{\eps}} = \emptyset, \cross{\mcalL_{\partial \eps, < \sqrt{\eps}}}{C_{1/4}, C_{1/2}}} \leq \const'^{-1} e^{-\const' \eps^{-1/4}}.
    \end{align*}

    \emph{Step 3: proof of the claim \ref{claim:crossingloopsoup}.}
    Let us define a discrete percolation model in the unit square such that the event $\cross{\mcalL_{<\sqrt{\eps}}}{C_{1/4}, C_{1/2}}$ is included in the event that the percolation model contains an open path from $C_{1/4}$ to $C_{1/2}$ (see Fig~\ref{fig:perco}). Tile the unit square with squares of side length $\eps^{1/4}/3$: there are $O(\eps^{-1/4})\times O(\eps^{-1/4})=O(\eps^{-1/2})$ such squares. Given such a square $Q$, let the vertices of our percolation model be the set of squares $Q'$ such that $Q'$ has the same center as $Q$ and three times the side length. We put an edge between the squares $Q_1', Q_2'$ if the corresponding $Q_1,Q_2$ share a vertex: in particular, each $Q'$ has at most 8 neighbors.
    
    In what follows it is also useful to define a normalized $\ell_\infty$-distance as
    \[
        \dist_\infty(Q_1,Q_2) = \abs{\mathrm{center}(Q_1)- \mathrm{center}(Q_2)}_\infty\cdot \frac{3}{\eps^{1/4}},
    \]
    together with $\dist_\infty(Q_1',Q_2')\coloneqq \dist_\infty(Q_1,Q_2)$. In particular, $Q_1'$ and $Q_2'$ are neighbors iff their $\ell_\infty$-distance is equal to one.

    Now declare $Q'$ to be open if $\mcalL_{<\sqrt{\eps}}$ crosses the annular region bounded by $\partial Q'$ and $\partial Q$. Let us list a few key properties that the percolation model satisfies:
    \begin{itemize}
        \item The probability $p_0(\eps)$ that a given square $Q'$ is open is $o_\eps(1)$. Indeed, since the loops in $\mcalL_{<\sqrt{\eps}}$ have diameter $<\sqrt{\eps}$ by assumption, after scaling by $2\eps^{-1/4}$, the probability that $Q'$ is open can be bounded by the probability that the loop soup in $[-3,3]^2$ restricted to loops of diameter $< 2\eps^{1/4}$ crosses $\partial([-1,1]^2)$ and $\partial([-1/3,1/3]^2)$. This probability goes to zero by continuity since $\cross{\mcalL_{[-3,3]^2}}{\partial([-1,1]^2), \partial([-1/3,1/3]^2)}$ has probability zero. This is because $\bigcap_{0<\de<1} \cross{\mcalL_{[-3,3]^2, <\de}}{\partial([-1,1]^2), \partial([-1/3,1/3]^2)} = \bigcap_{n \geq 1} \cross{\mcalL_{[-3,3]^2, <2^{-n}}}{\partial([-1,1]^2), \partial([-1/3,1/3]^2)}$ is a tail event for the sequence of independent $\sigma$-algebras generated by loops of diameter $\in (2^{-n}, 2^{-n+1}]$, so that by Kolmogorov's 0-1 law its probability is either zero or one. But the event is also included in the crossing event for the loop-soup with no radius restriction, which has probability less than one by subcriticality.

        \item The percolation model is 4-dependent, in the sense that if $Q_1',Q_2'$ are such that $\dist_\infty(Q_1',Q_2') \geq 4$, then one being open is independent of the other being open. Indeed, they are at Euclidean distance $\geq 4\eps^{1/4}/3$ from each other, and since all loops in $\mcalL_{<\sqrt{\eps}}$ have diameter $<\sqrt{\eps} < \eps^{1/4}$, to know whether the two squares are open it suffices to look at the restrictions of the loop soup to each square and its neighbors, which are independent. We remark for later that a square $Q'$ admits at most $17=9^2-8^2$ squares at $\ell_\infty$-distance equal to 4.
        \item On the event $\cross{\mcalL_{<\sqrt{\eps}}}{C_{1/4}, C_{1/2}}$, by definition there is a continuous path $\eta$ in $\mcalL_{<\sqrt{\eps}}$ from $C_{1/4}$ to $C_{1/2}$. The squares $C$ that it intersects constitute a discrete path from $C_{1/4}$ to $C_{1/2}$, and each corresponding $Q'$ is open since to cross $C_{1/4}, C_{1/2}$ the curve $\eta$ must intersect $\partial Q'$ if it intersects $\partial Q$. It follows that the corresponding family of squares $Q'$ constitutes an open path in the percolation model from left to right.
    \end{itemize}
    
    \begin{figure}
    \begin{center}
        \includegraphics[scale=0.6]{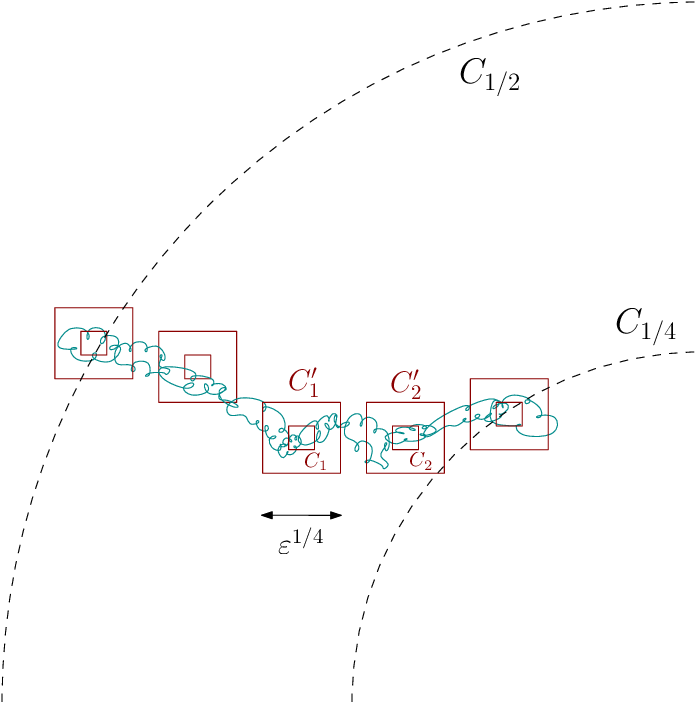}
 \end{center}
    \caption{Each square $Q$ of the grid (side length $\eps^{1/4}/3$) is drawn together with the square $Q'$ of triple side length and the same centre; $Q'$ is open if a loop of $\mcalL_{<\sqrt{\eps}}$ (drawn in blue, each of diameter $< \eps^{1/2}$) intersects $Q$, so a crossing from left to right by $\mcalL_{<\sqrt{\eps}}$ produces an open path in the percolation model. The outermost squares, drawn in red, are open squares $Q'$ that realize the crossing and that are at $\dist_\infty=4$ ($\ell_\infty$ distance in the percolation model) from each other.} 
    \label{fig:perco}
    \end{figure}
    
    We thus need to bound the probability that the discrete model admits a path of pairwise neighboring open squares from left to right. This follows from an easy percolation argument that is common in the literature but that we include here for completeness. Indeed, every such open path must contain a sequence of squares $s=(Q_1', \dots, Q_n')$ at pairwise $\ell_\infty$-distance $4$ from each other, and $n \geq c \eps^{-1/4}$. We can bound the number of such sequences by the number of possibilities for $Q_1'$, which is $O(\eps^{-1/4})$, and the number of possibilities for each neighbor, which is $O(17^n)$ in total. If $S_n$ denotes the set of such sequences of length $n$, then the probability that a fixed $s \in S_n$ is open is $p_0^n$, since each square appearing in the sequence is open independently of the others. We conclude by the union bound that
    \begin{align*}
        \Pb{\exists \text{ an open path from left to right}} \leq \sum_{n \geq c \eps^{-1/4}} \sum_{s \in S_n} \Pb{s \text{ is open}}\leq c \eps^{-1/4} \sum_{n\geq c \eps^{-1/4}} 17^n p_0(\eps)^n.
    \end{align*}
    For $\eps$ small enough that $p_0<1/34$, the right-hand side is bounded by 
    \[
        c \eps^{-1/4} 2^{-c\eps^{-1/4} +1}
    \]
    which gives the claim.\qedhere
\end{proof}

\begin{proof}[Proof of Lemma~\ref{lem:areacrossingU}]
    We proceed similarly to the proof of Lemma~\ref{lem:areacrossingD}. On the event $\outercross{\mcalL_U}{C_{1/4}, C_{1/2}}$ for the Brownian loop soup $\mcalL_U$ (of subcritical intensity), let $\mcalC$ denote the outermost cluster surrounding zero. Let us show that there exists a universal constant $\bar c$ such that for all $r>0$,
    \[
        \Pb{\outercross{\mcalL_U}{C_{1/4}, C_{1/2}} \cap \inset{\area(\mcalC) < \pi r^2/4}} \leq \inv{\bar c}e^{- \al \bar c/r^{1/5}}.
    \]
    We in fact work on the event $B$ that $\mcalC$ crosses $C_{1/2}$ and $C_{1/4}$ (if $\mcalC$ surrounds $C_{1/4}$ then $\area(\mcalC) \geq \pi/16$).

    Consider $\eps = r^{4/5}$ and denote
    \[
        U_\eps=\inset{w \in U: \dist(w,\partial U)\geq \eps}.
    \]

    We decompose $\mcalL_U=\mcalL_{\text{round}}\cup\mcalL_{\partial \eps} \cup\mcalL^\perp$, where $\mcalL_{\text{round}}$ is a PPP of loops of the form $z+\rho \ga$ in $U$, $z \in U$, $\rho \in (r/2,r)$, $\ga$ is a Brownian bridge of time duration $1$ from $0$ to $0$ in $\C$ with outer boundary in $\ann{1,2}$, $\mcalL_{\partial \eps}=\inset{l \in \mcalL_U \setminus \mcalL_{\text{round}}: l \subset U \setminus U_\eps}$, and $\mcalL^\perp$ contains all the other Brownian loops in $\mcalL_U$. Let also
    \[
        B_\eps= \cross{\mcalL_{\partial \eps}}{C_{1/4}, C_{1/2}}, \qquad A= \inset{\area(\mcalC)<\pi r^2/4},
    \]
    and $E$ be the event that the outermost cluster $\mcalK$ of $\mcalL^\perp \cup \mcalL_{\partial \eps}$ surrounding zero crosses $C_{1/2}$ and $C_{1/4}$.
    Let us decompose
    \[
        B \cap A \subset B_\eps \cup (B \cap A \cap E^c) \cup (B_\eps^c \cap A \cap E)
    \]
    and bound the probability of each event on the right-hand side, so that the union bound then provides the conclusion.
    \begin{itemize}
        \item Event $B_\eps:$ by Lemma~\ref{lem:boundaryPPP},
    \begin{equation}\label{eq:Be}
        \Pb{B_\eps} \leq \inv{\const} e^{- \const \eps^{-1/4}}.
    \end{equation}

        \item Event $B \cap A \cap E^c$: since $\mcalC$ crosses $C_{1/2}$ and $C_{1/4}$ but $\mcalK$ doesn't (by $B \cap E^c$), we must have $\mcalK \neq \mcalC$, and thus a loop of $\mcalL_{\text{round}}$ must be part of $\mcalC$ which results in $\area(\mcalC) \geq \pi r^2/4$. The event $B \cap A \cap E^c$ is therefore empty.

        \item Event $B_\eps^c \cap A \cap E$: since $\mcalK$ crosses $C_{1/2}$ and $C_{1/4}$ but no cluster of $\mcalL_{\partial \eps}$ does, $\mcalK$ must contain a point $z$ at distance $\geq\eps$ from $U^c$. By an arbitrary exploration rule one can find a continuous curve $\eta(\mcalK)$ of diameter $=\eps/2$ at distance $\geq \eps/2$ from $\C \setminus U$. On $A$, no loop of $\mcalL_{\text{round}}$ can intersect this curve $\eta$, as otherwise we would have $\area(\mcalC) \geq \pi r^2/4$. Conditionally on $\eta$ (which is measurable w.r.t. $\mcalL_{\partial \eps} \cup\mcalL^\perp$), \eqref{eq:fattening1} from the fattening lemma~\ref{lem:fattening} implies that the probability that no loop of $\mcalL_{\text{round}}$ intersects $\eta$ is bounded by $\exp(- c \al \eps/r)$ after scaling $D_\eps(z)$ by $1/\eps$. Thus,
    \begin{equation}\label{eq:Bec}
        \Pb{B \cap B_\eps^c \cap A \cap E} \leq \E{\Pb{\eta(\mcalK) \cap \mcalL_{\text{round}} = \emptyset | \mcalK}\ind{B_\eps^c \cap E}} \leq e^{- c \al \eps/r}.
    \end{equation}
    \end{itemize}
    
    Combining \eqref{eq:Be} and \eqref{eq:Bec}, we conclude that
    \[
        \Pb{\outercross{\mcalL_U}{C_{1/4}, C_{1/2}} \cap \inset{\area(\mcalC)< \pi r^2/4}} \leq \inv{\const} e^{- \const \eps^{-1/4}} + \inv{\const} e^{- \const \al \eps/r} \leq e^{- \tilde \const r^{-1/5}}
    \]
    with the choice $\eps=r^{4/5}$.
 
    \begin{figure}
        \begin{center}
            \includegraphics[scale=0.2]{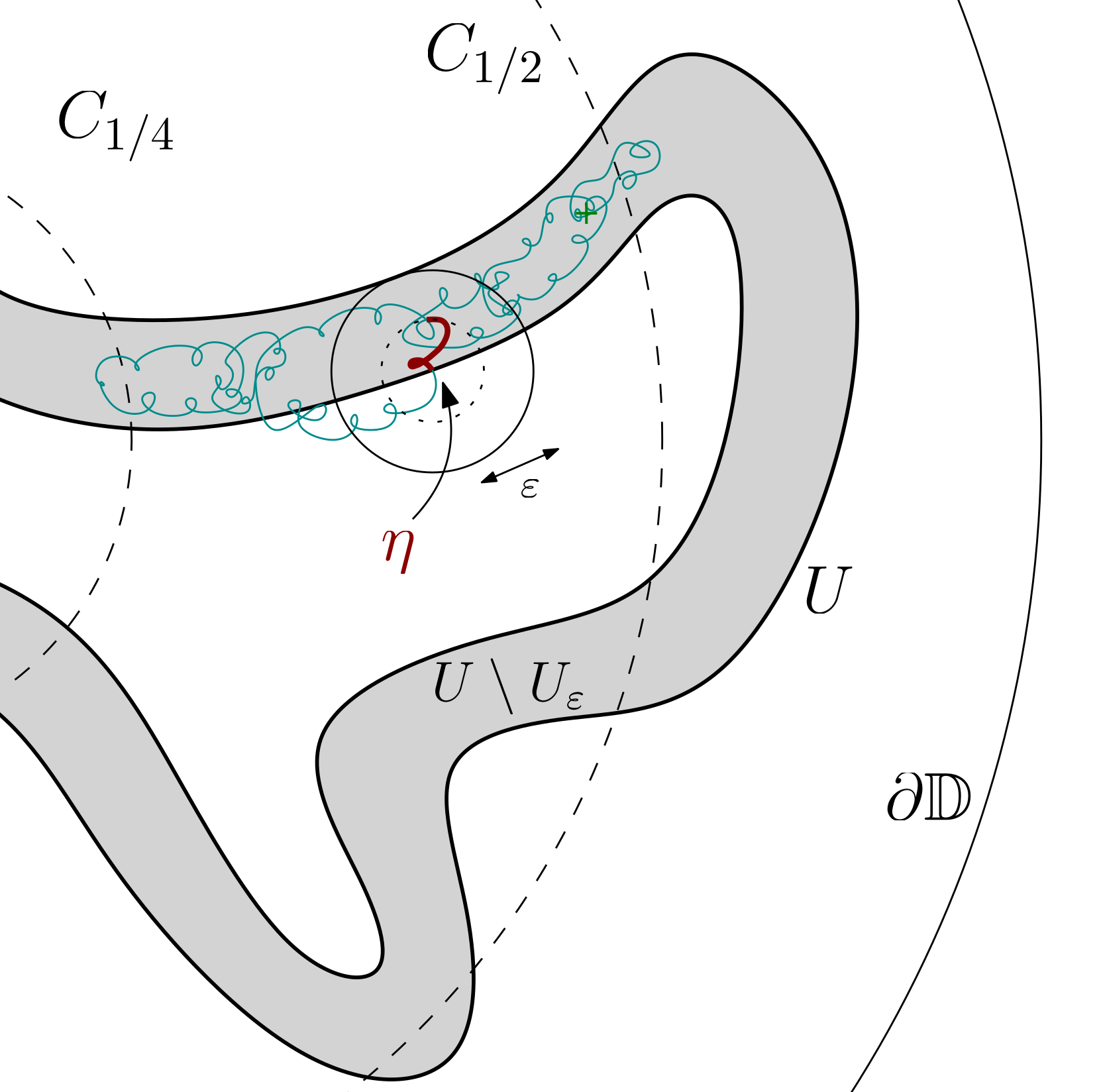}
        \end{center}
        \caption{Strategy for the proof of Lemma~\ref{lem:areacrossingU}: when the crossing from $\mcalL^\perp$ doesn't remain in $U \setminus U_\eps$, we apply the fattening lemma to the curve $\eta$ drawn in dark red.} 
        \label{fig:crossingboundary}
    \end{figure}
   
    The second part of the lemma follows from the following elementary fact:
\begin{lemma}
    Let $X$ be a positive random variable and $\be>0, \const>0$ such that for $x>0$,
    \[
        \Pb{X \geq x} \leq \inv{\const}e^{-\const x^\be}.
    \]
    Then, $X$ is integrable, and furthermore for all $q \geq 1$ there exists $\const_{\be,q}>0$ such that for all $x>1$,
    \[
        \E{X^q \ind{X\geq x}} \leq \inv{\const_{\be,q}}e^{-\const_{\be,q} x^{\be}}.
    \]
    \end{lemma}
    \noindent\textit{Sketch of proof.} For $x>1$,
    \begin{align*}
    \E{X^q\ind{X\geq x}} =x^q \Pb{X \geq x} + \int_{x^q}^\infty \Pb{X^q\ge t}\di t \le \frac{x^q}{\const}e^{-\const x^\be} + \inv{\const} \int_{x^q}^\infty e^{-\const t^{\be/q}}\di t\leq \inv{\const_{\be,q}}e^{-\const_{\be,q}x^{\be}}
    \end{align*}
    after decreasing the constant. \qedhere\qedsymbol
\end{proof}

\section{Quantitative local square summability property of CLE}\label{sec:spiky}

In this section, we prove that the property \eqref{def:LSS} holds quantitatively almost surely for $\clek$ in $\D$. Again, let $\kappa \in (8/3,4]$ be fixed, and consider a $\clek$ in $\D$ whose loops we denote by $\inset{\om}_{\om \in \clek}$ or $\inset{\om_k}_{k \geq 1}$. 
Let $z \in \overline{\D}$, $0<r<1$, and define the random variable
    \[
        X_r^z \coloneqq \inv{r^2} \sum_{\om: \om \cap \ann{r/2,r}(z) \neq \emptyset} \diam(\om \cap \ann{r/2,r}(z))^2.
    \]

The goal of this section is to prove the following proposition. Denote $r_n=2^{-n}.$

\begin{proposition}\label{prop:spikyrevisited}
    There exist a constant $\spiky$ and a random $J \in \N$ for almost every CLE realization such that for all $z\in \overline{\D}$ and each $j \geq J$, there exists $n_j=n_j(z) \in [[2^{j}+1,2^{j+1}]]$ (depending on the realization of the CLE) such that
    \[
        X_{r_{n_j}}^z \leq \spiky.
    \]
    We call such an index $n_j(z)$ (whose radius is $r_{n_j(z)}$) a \emph{non-spiky scale} at level $j$ for $z$.
\end{proposition}

\begin{remark}\label{rem:lsimplieshomeo}
    From this estimate, it also follows that the uniformizing map considered in Ntalampekos' \cite{ntalampekosConformalUniformizationPlanar2023} can be extended to a homeomorphism. In his paper, it is proven that a sufficient condition is that the Sierpiński carpet $Y=\hat \C \setminus \bigcup_{k \geq 1} q_k$ considered is cofat, i.e. that $(q_k)_{k \geq 1}$ are fat in the sense of Definition~\ref{def:fatness}: loosely speaking, this condition prevents outward pointing cusps. The proof of the extension of the uniformizing map then argues by contradiction and concludes by showing (see Section 7 therein) that for any $z \in Y$ and $r>0$, if $\lam(q_k \cap D_r(z))$ denotes the one-dimensional Lebesgue measure of the set of $s \in [0,r]$ such that $C_s(z) \cap q_k \neq \emptyset$, then
    \[
\sum_{k : q_k \cap D_r(z) \neq \emptyset} \lam(q_k \cap D_r(z))^2 \leq \inv{\tau} \sum_{k : q_k \cap D_r(z) \neq \emptyset} \area(q_k \cap D_r(z)) \leq \frac{\pi}{\tau} r^2.
\]
The $\cle$ carpet is almost surely not cofat, and there cannot be a constant $\const <+\infty$ replacing $\pi/\tau$ such that the equation above would hold for all $z,r$; however, the proof of \cite{ntalampekosConformalUniformizationPlanar2023} still reaches a contradiction if
\[
\liminf_{r \to 0} \inv{r^2} \sum_{k : q_k \cap D_r(z) \neq \emptyset} \lam(q_k \cap D_r(z))^2 < + \infty.
\]
With only slight adaptations in the proof, Proposition~\ref{prop:spikyrevisited} can be established with the annulus $\ann{r/2,r}(z)$ in the definition of $X_r^z$ replaced by the disk $D_r(z)$, from which the finiteness of the quantity above then follows.
\end{remark}

\begin{proof}[Proof of Proposition~\ref{prop:spikyrevisited}]
It is helpful to work with a version of $X_r^z$ that looks at CLE loops in a slightly wider annulus, for reasons that will become apparent in Step 3 of the proof below. So let $s_n \coloneqq 8^{-n}$ and
\[
Y_{s_n}^z= \inv{s_n^2} \sum_{\om: \om \cap \ann{s_n/4,2s_n}(z) \neq \emptyset} \diam(\om \cap \ann{s_n/4,2s_n}(z))^2.
\]
The key step of the proof is to establish that, for $z$ fixed, the probability that the random variables $(Y_{s_n}^z)_{n \geq 1}$ remain greater than $\spiky$ at $N$ successive scales $(s_n)$ decays exponentially fast in $N$, where the exponent can be chosen arbitrarily large by increasing $\spiky$. 

\begin{lemma}\label{lem:technical}
    Let $z \in \overline{\D}$. There exists a function $f$ independent of $z$ with $f(\const)\xrightarrow[\const \to +\infty]{}+\infty$ such that for any integers $1\leq M_1 < M_2$,
    \[
        \Pb{Y_{s_n}^{z} \geq \const \; \forall \, M_1 \leq n \leq M_2} \leq \exp(-f(\const)(M_2-M_1)).
    \]
\end{lemma}

Given this, the proposition follows from a classical discretization argument to upgrade this fixed point bound to an almost-sure result over all $z \in \overline{\D}$. Let us spell this out before proving the lemma.

\begin{enumerate}
    \item Discretize $\overline{\D}$ with nets $(\Lambda_n)_{n \geq 1}$ consisting of points spaced by $s_n/4 = 8^{-n}/4$ (so that $\abs{\Lambda_n} \leq 8^{2n+2}$).
    
    \item The probability that there exists a "spiky" point $z \in \Lambda_{N_j}$ with $Y_{s_n}^{z} \geq \spiky$ for all $N_{j-1} \leq n \leq N_j-1$ is bounded by $\exp(-f(\spiky)(N_j -N_{j-1})) \cdot 8^{2N_{j}}$, by Lemma~\ref{lem:technical} and the union bound. If we set $N_j = \lceil 2^{j+1}/3 \rceil$ for all $j \geq 1$, then for $\spiky$ sufficiently large, this is summable, so that by Borel-Cantelli, for almost every CLE configuration there exists $J$ large enough so that for all $j \geq J$ and every $z_j \in \Lambda_{N_j}$ there exists $k \in [[N_{j-1},N_j-1]]$ such that $Y_{s_k}^{z_j} \leq \spiky$.
    
    \item We conclude using the inclusion of annuli: let $z \in \overline{\D}$ and for any $j \geq J$ as above, let $z_j \in \Lambda_{N_j}$ be such that $\abs{z-z_j} \leq 8^{-N_j}/4$. By the above, there must exist $k \in [[N_{j-1},N_j-1]]$ such that $Y_{s_k}^{z_j} \leq \spiky$. Now $\ann{s_k/2, s_k}(z) \subset \ann{s_k/4, 2s_k}(z_j)$ given that
    \begin{align*}
        \dist(z, D(z_j, 2s_{k})^c) &\geq 2s_{k} - \abs{z-z_j} = 2 \cdot 8^{-k} -8^{-N_j}/4 \geq 8^{-k}=s_k, \\
        \dist(z_j, (D(z, s_k/2))^c) &\geq s_{k}/2 - \abs{z-z_j} = 8^{-k}/2 -8^{-N_j}/4 \geq 8^{-k}/4=s_k /4,
    \end{align*}
    and it follows that
    \begin{align*}
        X_{r_{3k}}^z = X_{s_k}^z &= \inv{s_k^2} \sum_{\om \in \clek: \om \cap \ann{s_k/2,s_k}(z) \neq \emptyset} \diam(\om \cap \ann{s_k/2,s_k}(z))^2 \\
        &\leq \inv{s_k^2} \sum_{\om \in \cle: \om \cap \ann{s_k/4, 2s_k}(z_j) \neq \emptyset} \diam(\om \cap \ann{s_k/4, 2s_k}(z_j))^2 = Y_{s_{k}}^{z_j} \leq \spiky.
    \end{align*}
    This proves the result. \qedhere
\end{enumerate}
\end{proof}

It remains to prove Lemma \ref{lem:technical}.
\begin{proof}
\noindent Fix integers $1 \leq M_1 < M_2$ and define for $0 \leq n \leq M_2-M_1 \eqqcolon N$,
\[
s_n \coloneqq s_{M_1+n}, Y_n \coloneqq Y_{s_n}^z, D_n \coloneqq D_{2s_n}(z), C_n \coloneqq C_{2s_n}(z), \ann{n}\coloneqq\ann{s_{n}/4,2s_n}(z)=\ann{2s_{n+1},2s_n}(z),
\]
so that using these notations
\[
Y_n = \inv{s_n^2} \sum_{\om:\,\om \cap \ann{n}\neq\emptyset} \diam(\om \cap \ann{n})^2.
\]
Defining $\Theta_n \coloneqq \abs{\inset{ \om : \om \cap C_{n} \neq \emptyset, \om \cap C_{n+1} \neq \emptyset}}$, we first decompose $Y_n$ as a sum of short and long crossing loops:
\[
Y_n \leq \underbrace{\inv{s_n^2} \sum_{\substack{\om \cap \ann{n} \neq \emptyset \\ \om \cap C_{n-1} = \emptyset \\ \om \cap C_{n+2} = \emptyset}}\diam(\om \cap \ann{n})^2}_{\eqqcolon \overline{Y}_n} + 8^2 (\Theta_{n-1} + \Theta_{n+1}),
\]
so that $\overline{Y}_n$ is measurable with respect to the filtration
\[
\mcalF_n \coloneqq \sigma \paren{\inset{\om: \om \cap D_{n+1}^c \neq \emptyset}}.
\]

We may then bound:
\begin{align*}
    \Pb{Y_n \geq \const \; \forall \, 0 \leq n \leq N}
    &\leq\Pb{\sum_{n=0}^{N} \ind{Y_n \geq \const} \geq N} \\
    &\leq \Pb{\sum_{n=0}^{N} \ind{\overline{Y}_n \geq \const/2} \geq N/2} + \Pb{\sum_{n=0}^{N} \ind{\Theta_n \geq \const 8^{-2}/8} \geq N/4} \\
    &\eqqcolon I + II
\end{align*}
Both sets of random variables $(\overline{Y_n})_n$ and $(\Theta_n)_n$ have different features which can be exploited to show the exponential decay with arbitrarily large exponent. For the first random variables $\overline{Y_n}$ representing small loops, a form of conditional independence between scales together with the exponential Markov inequality applied to $(\ind{\overline{Y_n} \geq c/2})_n$ establishes the bound. On the other hand, the random variables $\Theta_n$ themselves have exponential moments, and the bound will follow from an explicit calculation of their generating function.

\underline{Step 1: Estimating term I:} First, define $D_{n}^*$ to be the random set obtained by removing from $D_{n}\cap\D$ the filling of all the CLE loops $\om$ that do not stay in $D_{n}$. It may be disconnected, but each connected component is simply connected. By the Markov property of CLE, of the remaining loops inside $D_n$ given $D_n^*$ is equal to the law of CLE inside $D_n^*$. This yields
\[
\E{\overline{Y}_n | \mcalF_{n-2}} = \Expec_{\cle(D_{n-1}^*)}[\overline{Y}_n] \leq \Expec_{\cle(D_{n-1}^*)}\left[\inv{s_{n}^2} \sdiam_{D_{n-1}^*}\right] = 256 \; \Expec_{\cle(\inv{2 s_{n-1}}D_{n-1}^*)}\left[\sdiam_{\inv{2 s_{n-1}}D_{n-1}^*}\right] \leq 256\pi \spikytot
\]
by Theorem~\ref{thm:estimatecleintext} (applied to each connected component of the random domain $\inv{2 s_{n-1}}D_{n-1}^*$), where we used that $\sdiam_U =\sum_{\om \in \cle_U} \diam(\om)^2$ satisfies $\sdiam_{aU}=a^2\sdiam_U$ in law for all $a>0$ by scale invariance of $\cle$.

Now for $t>0$,
\begin{align*}
	\E{e^{t \ind{\overline{Y}_n \geq \const/2}} | \mcalF_{n-2}} \leq 1+e^t \Pb{\overline{Y}_n \geq \const/2 | \mcalF_{n-2}} \leq 1 + e^t \frac{512\pi\spikytot}{\const},
\end{align*}
so that inductively
\begin{align*}
	\E{\exp(t\sum_{n=0}^{N/2} \ind{\overline{Y}_{2n} \geq \const/2})}
	&= \E{\prod_{n=0}^{N/2} e^{t \ind{\overline{Y}_{2n} \geq \const/2}}} \\
	&= \E{\prod_{n=0}^{N/2-1} e^{t \ind{\overline{Y}_{2n} \geq \const/2}} \E{e^{t \ind{\overline{Y}_N \geq \const/2}} | \mcalF_{N-2}}} \\
    &\leq \paren{1+e^t\frac{512\pi \spikytot}{\const}}^{N/2}.
\end{align*}
Choosing $t=\log \bigl(\const/(512\pi \spikytot)\bigr)$, we conclude by the exponential Markov inequality that
\begin{align*}
	\Pb{\sum_{n=0}^{N} \ind{\overline{Y}_n \geq \const/2} \geq N/2} &\leq \Pb{\sum_{n=0}^{N/2} \ind{\overline{Y}_{2n} \geq \const/2} \geq N/4} + \Pb{\sum_{n=0}^{N/2-1} \ind{\overline{Y}_{2n+1} \geq \const/2} \geq N/4} \\
    &\leq \exp(N(2\log 2  - \log \frac{\const}{512\pi \spikytot})/4).
\end{align*}

\underline{Step 2: Estimating term II:} For the second term we may first bound
\begin{align}
II &\leq \Pb{\sum_{n=0}^{N} \Theta_n \geq \const N/10^{4}}. \label{eq:termII}
\end{align}

We will leverage the fact that the variables $(\Theta_n)_{n=0}^{N}$ have exponential moments. Let $\mcalL$ be the set of loops corresponding to the points of a Poisson point process of Brownian loops, of intensity measure $\al(\kappa) \cdot \mloop_\D$. Denote also by
\[
\mcalL_n^{\text{loop}}=\inset{l \in \mcalL: l \cap C_{n} \neq \emptyset, l \cap C_{n+1} \neq \emptyset, \fil{l} \not \supset C_{n+1}} = \mcalL(\mcalC_n)
\]
the loops of $\mcalL$ lying in the set $\mcalC_n$ of single loops crossing $C_{n}$ and $C_{n+1}$, but whose outer boundary does not surround $C_{n+1}$. Finally, let $\mcalL^{\text{loop}} = \bigcup_{n=0}^{N} \mcalL_n^{\text{loop}}$, $\mcalL_n' = \inset{l \in \mcalL \setminus \mcalL^{\text{loop}} : l \subset \ann{2s_{n+2},2s_{n-1}}(z)}$ and consider
\[
    \mcalL_n^{\text{clust}} \coloneqq \inset{\text{clusters in } \mcalL_n' \text{ crossing } C_{n}, C_{n+1}}.
\]
If a cluster of loops in $\mcalL$ crosses $C_{n}$ and $C_{n+1}$, then either it contains a single loop crossing $C_{n}$ and $C_{n+1}$, or a single loop crossing $C_{n-1}$ and $C_{n}$ or $C_{n+1}$ and $C_{n+2}$, or it contains a crossing using only loops in $\mcalL^{\text{clust}}= \bigcup_{n=0}^N \mcalL_n^{\text{clust}}$. Therefore,
\[
\Theta_n \leq \abs{\mcalL_{n-1}^{\text{loop}}} + \abs{\mcalL_{n}^{\text{loop}}} + \abs{\mcalL_{n+1}^{\text{loop}}} + \abs{\mcalL_n^{\text{clust}}}.
\]
We can hence bound \eqref{eq:termII} by
\begin{align*}
\Pb{\sum_{n=0}^{N} \Theta_n \geq \const N/10^4}\leq 3\Pb{\sum_{n=0}^{N} \abs{\mcalL_{n}^{\text{loop}}} \geq \const N/10^5} + \Pb{\sum_{n=0}^{N} \abs{\mcalL_n^{\text{clust}}} \geq \const N/10^5}
\end{align*}
Furthermore, the event that $\abs{\mcalL_n^{\text{clust}}} \geq k$, where $k \in \N$, corresponds to the disjoint occurrence of $k$ crossings of $C_n$ and $C_{n+1}$ (without single loop crossings), each of which is an increasing event in the set of loops in $\D$ that do not cross $C_n,C_{n+1}$: by the BKR inequality for Poisson point processes (see for instance \cite{berg_note_1996} and the references therein) it therefore holds that
\[
\Pb{\abs{\mcalL_n^{\text{clust}}} \geq k} \leq p_0^k
\]
where $p_0<1$ upper bounds the probability of having a cluster in $\mcalL_n'$ that crosses $C_n$ and $C_{n+1}$ (which is constant over $n$ by scale invariance). It follows that for $s$ small enough $\E{e^{s\abs{\mcalL_n^{\text{clust}}}}} \leq 2$ and since $\paren{\abs{\mcalL_{3n}^{\text{clust}}}}_{3n \in [[0, N]]}$ are independent we get
\[
\Pb{\sum_{n=0}^{N} \abs{\mcalL_n^{\text{clust}}} \geq \const N/10^5} \leq \exp(-N\paren{\frac{s\const }{10^6}-\log 2}/3).
\]
It remains to prove the exponential bound for $\abs{\mcalL^{\text{loop}}}$. We write
\[
\sum_{n=0}^{N} \abs{\mcalL_{n}^{\text{loop}}} = \int \sum_{n=0}^{N} \ind{\mcalC_n}(l) \mcalL(\di l).
\]
Using the formula for the Laplace transform of functionals of Poisson point processes \cite[Section 3.2]{alma991057930849506011}, and denoting by $\mcalC_{n,n+k}$ the set of loops whose outer boundary intersects $C_n$ and $C_{n+k}$, we may compute
\begin{align}\label{eq:termIIA}
    \E{\exp(\int t \sum_{n=0}^{N} \ind{\mcalC_n}(l) \mcalL(\di l))}
    &=\exp(- \al \int (1-e^{t \sum_{n=0}^{N} \ind{\mcalC_n}(l)}) \mloop_\D(\di l)) \nonumber\\
    &\leq \exp(\al\sum_{k=1}^{N} (e^{t k}-1) \sum_{n=0}^{N - k}\mloop_\D(\mcalC_{n,n+k})).
\end{align}
By Lemma~\ref{lem:decayloopmeas}, there exist $\beta, \tilde \const>0$ such that for all $k \geq 1$ and $n \geq 0$,
\[
    \mloop_\D(\mcalC_{n,n+k}) \leq \tilde \const e^{- \be k}.
\]
Upon taking for instance $t=\beta/2$, \eqref{eq:termIIA} can be bounded by
\begin{align*}
    \leq \exp(\al \tilde \const \sum_{k=1}^{N} (e^{\be k/2}-1)\sum_{n=0}^{N-k} \tilde \const e^{-\be k})\leq \exp(\al\tilde \const \sum_{k=1}^{N} e^{-\be k/2}N)\leq \exp(\al\tilde \const N \inv{1-e^{-\be/2}}),
\end{align*}
and we conclude
\[
\Pb{\sum_{n=0}^{N} \abs{\mcalL_{n}^{\text{loop}}} \geq \const N/10^5} \leq e^{-N\paren{\frac{\const\be}{2 \cdot 10^5}-\frac{\al \tilde c}{1-e^{-\be/2}}}}.\qedhere
\]
\end{proof}

\section{Arm events for CLE}\label{sec:arms}

In this section we study arm-events for $\clek, \kappa \in (8/3,4]$. Recall that a curve \emph{crosses} the annulus $\ann{r,R}(z)$ if it intersects both $C_r(z)$ and $C_R(z)$. Let $0<r<R<1$ and denote the following events for $\cle$:
\begin{enumerate}
    \item $\armA_4(r,R,z)$ (resp. $\armA_4^+(r,R,w)$), $z \in \D$ (resp. $w \in \partial \D$): there exists a loop $\ell$ such that $\ell \cap D_{R}(z)$ (resp. $\ell \cap D_{R}(w)$) has two connected components that cross $\ann{r,R}(z)$ (resp. $\ann{r,R}(w)$).
    \item $\armE_{2j}(r,R,z)$ (resp. $\armE_{2j}^+(r,R,w)$), $j\in \inset{1,2,3}$, $z \in \D$ (resp. $w \in \partial \D$): there exist $j$ loops crossing $\ann{r,R}(z)$ (resp. $\ann{r,R}(w)$).
\end{enumerate}
It was computed in \cite{wuAlternatingArmExponents2016, gao_up--constants_2025} that for any $\kappa \in (8/3,4]$, as $r \to 0$, 
\begin{align}
\Pb{\armE_2(r,R,0)} \asymp_R r^{\xi_{2}(\ka)}, \quad \xi_{2}(\ka) = \frac{16-(\ka-4)^2}{8\ka}, \label{eq:2arms}\\
\Pb{\armE_4(r,R,0)} \asymp_R \Pb{\armA_4(r,R,0)} \asymp_R r^{\xi_{4}(\ka)}, \quad \xi_{4}(\ka) = \frac{64-(\ka-4)^2}{8\ka}, \label{eq:4arms}\\
\Pb{\armE_4^+(r,R,-1)} \asymp_R \Pb{\armA_4^+(r,R,-1)}\asymp_R r^{\xi_4^+(\ka)}, \quad \xi_4^+(\ka) = 2\frac{12-\ka}{\ka},
\end{align}
where $\asymp_R$ means that the ratios remain bounded away from zero and infinity as $r \to 0$, with implicit constants potentially depending on $R$.
Note that all these exponents are decreasing on $(8/3,4]$, and that $\xi_2(4)=1/2$, $\xi_4(4)=2$ and $\xi_4^+(4)=4$, so that these three values constitute lower bounds over the entire range.

The goal of this section is threefold: 1) summarize these results and explain why the upper bounds in these asymptotics only depend on the ratio $r/R$; 2) prove an upper bound in the case of the two-arm event which is uniform in the domain considered: this has been previously stated as Lemma~\ref{lem:unif2arm}; 3) prove a weaker than conjectured upper bound in the case of the six-arm event. Together, the points 1) and 3) allow us to establish what we previously called a three-loop crossing estimate and a bottleneck estimate (see Assumption~\ref{assumption}) for $\clek$, $\ka \in (8/3,4)$ (the three-loop part holding up to $\ka=4$, see Proposition~\ref{prop:armscle}). Furthermore, 2) is used to prove global square summability for CLE uniformly in the domain.

\begin{remark}
    The results of \cite{wuAlternatingArmExponents2016, gao_up--constants_2025} that concern the boundary arm events are stated in the upper half-plane, but they can be recast in our framework. It can be easily checked that the conformal equivalence $\phi:\Hp \to \D$, $\phi(z)=(z-i)/(z+i)$ that sends $0$ to $-1 \in \partial \D$ satisfies $D_{r}(-1)\cap \D \subset \phi(D_r(0)\cap \Hp) \subset D_{4r}(-1)\cap \D$ for $r\leq 1/4$, so that if $\tilde \armE_4^+(r,R,0)$ denotes the boundary four-arm event in the upper half-plane,
    \[
        \Pb{\tilde \armE_4^+(r/4,R,0)} \leq \Pb{\armE_4^+(r,R,-1)} \leq \Pb{\tilde \armE_4^+(r,R/4,0)}.
    \]
    In our case, scale invariance of $\clek$ in the upper half-plane readily implies the existence of $c,C$ independent of $R$ such that
    \begin{equation}\label{eq:4arms+}
    c\paren{r/R}^{\xi_4^+(\ka)} \leq \Pb{\armE_4^+(r,R,-1)} \leq C \paren{r/R}^{\xi_4^+(\ka)}
    \end{equation}
    for $\kappa \in (8/3,4]$. The same conclusion holds for the other boundary arm event $\armA_4^+$.
\end{remark}

\subsection{Scale-invariant upper bounds on $2$-arm, $4$-arm and $6$-arm events}

We argue that the upper bounds in \eqref{eq:2arms}, \eqref{eq:4arms} and \eqref{eq:4arms+} in fact hold with an upper bound of the form $c_\ka (r/R)^\xi$, with $c_\ka$ independent of $r,R$.

\begin{lemma}\label{lem:4arms}
    For all $\ka \in (8/3,4]$, there exist $c_\ka,c_\ka'$ such that for all $0<2r<R<1/2$, $j=1,2$,
    \begin{align*}
        \Pb{\armE_{2j}(r,R,0)} &\leq \const_\kappa \paren{\frac{r}{R}}^{\xi_{2j}(\kappa)} \\
        \Pb{\armA_4(r,R,0)} &\leq \const_\kappa' \paren{\frac{r}{R}}^{\xi_{4}(\kappa)}
    \end{align*}
    where $\const_\kappa, \const_\kappa'$ are independent of $n$.
\end{lemma}

Denote by $\mcalL_D$ the Brownian loop soup in a domain $D$ and by $\mathrm{F}^{\mcalL_D}(r,R)$, $\mathrm{F} \in \inset{\armE_2,\armE_4,\armA_4}$ the corresponding arm event for the clusters in $\mcalL_D$. By scale invariance of the Brownian loop soup the bounds follow from the "locality" property of these crossing events: the crossing clusters do not wander far from the annulus $\ann{r,R}$, i.e., there exists a universal constant $c>0$ such that
\[
\Pb{\mathrm{F}^{\mcalL_{N \D}}(r,R)} \leq c \Pb{\mathrm{F}^{\mcalL_{\D}}(r,R)}
\]
for $0<2r<R<1/2$ and $N \geq 1$. The exact analogue of this statement in the case of the four-arm event for the discrete loop soup is proved in \cite[Section 5]{gao_percolation_2024}. Their argument can be reproduced in the continuum without any notable difference. We review below their proof strategy and refer the reader to \cite{gao_percolation_2024} for the details. Alternatively, one could probably also obtain the continuum result from a limiting argument together with establishing continuity in $(r, R)$ of the arm events.

\begin{remark}\label{rem:decayarm}
    As noted in \cite[Remark 5.4]{gao_percolation_2024}, in fact $\Pb{\mathrm{F}^{\mcalL_{N \D}}(r,R)}$ (and the quantities in Lemma~\ref{lem:4arms}) also decrease polynomially in $N$ (resp. in $n$), given e.g. that 
    \[
        \Pb{\mathrm{F}^{\mcalL_{N \D}}(r,R)} \leq \Pb{\mcalL_\D \text{ has no cluster surrounding } D_{R/N}(0)} \leq (R/N)^\const
    \]
    for some exponent $\const$.
\end{remark}

\begin{proof}[Proof of Lemma~\ref{lem:4arms}]
By scale invariance of the Brownian loop soup, it suffices to show that
\[
\Pb{\mathrm{F}^{\mcalL_{N \D}}(r,1/2)} \leq c \Pb{\mathrm{F}^{\mcalL_{\D}}(r,1/2)}
\]
for $N\geq 2$, where $c$ is a constant independent of $N$.
Decompose the loop soup $\mcalL_{N \D}$ as $\mcalL_{\D} \cup \mcalL_{(1/2) \partial \D, \partial \D} \cup \mcalL_{N \D}^\perp$, where $\mcalL_{\D}$ is the loop soup in $\D$, $\mcalL_{(1/2) \partial \D, \partial \D}$ the set of loops in $\mcalL_{N \D}$ that cross $\ann{1/2,1}$ but do not surround $0$, and $\mcalL_{N \D}^\perp$ the rest of the loops. Let us observe for later that the law of $\mcalL_{(1/2) \partial \D, \partial \D}$ is that of a PPP of intensity $\al \cdot \mloop_{N\D, \C^*}((1/2) \partial \D, \partial \D)$, with $\mloop_{N\D, \C^*}((1/2) \partial \D, \partial \D)$ the Brownian loop measure of loops that cross $\ann{1/2,1}$ but do not surround $0$, the mass of which is bounded from above uniformly in $N$ by Lemma~\ref{lem:decayloopmeas} and scale invariance.

Let us now sample $\mcalL_{N \D}$ by first revealing $\mcalL_{\D}$. On the event that $\mathrm{F}^{\mcalL_{N \D}}(r,1/2)$ is realized, either $\mathrm{F}^{\mcalL_{\D}}(r,1/2)$ is already realized, or $\mathrm{F}^{\mcalL_{N \D}}(r,1/2)$ needs the loops in $\mcalL_{(1/2) \partial \D, \partial \D} \cup \mcalL_{N \D}^\perp$. In the latter case, there are several possibilities:

\begin{itemize}
	\item In the case of $\armE_2$, the cluster $\mcalC$ that witnesses $\armE_2^{\mcalL_{N \D}}(r,1/2)$ must use a loop $\ga \in \mcalL_{(1/2) \partial \D, \partial \D}$.
    
	\item In the case of $\armE_4$, the two clusters $\mcalC_1, \mcalC_2$ that witness $\armE_4^{\mcalL_{N \D}}(r,1/2)$ must be such that either 1) $\mcalC_1$ uses a loop $\ga_1 \in \mcalL_{(1/2) \partial \D, \partial \D}$ but $\mcalC_2$ does not, or vice versa; or 2) both $\mcalC_1$ and $\mcalC_2$ use disjoint loops $\ga_1, \ga_2 \in \mcalL_{(1/2) \partial \D, \partial \D}$. Denote these two cases $\armE_{4,1}^{\mcalL_{N \D}}(r,1/2)$ and $\armE_{4,2}^{\mcalL_{N \D}}(r,1/2)$ respectively.
	\item In the case of $\armA_4$, the cluster $\mcalC$ witnessing $\armA_4^{\mcalL_{N \D}}(r,1/2)$ must use either one loop $\ga_1 \in \mcalL_{(1/2) \partial \D, \partial \D}$ or two non-intersecting loops $\ga_1, \ga_2 \in \mcalL_{(1/2) \partial \D, \partial \D}$.
\end{itemize}

Let us review the argument of \cite{gao_percolation_2024} in the case of $\armE_{4,2}^{\mcalL_{N \D}}(r,1/2)$.
\begin{enumerate}
    \item The first step, corresponding to Lemma 5.7 therein, is to reduce to the case 
    in which there are just two crossing loops: one argues that on $\armE_{4,2}^{\mcalL_{N \D}}(r,1/2)$ there is a uniformly positive probability that $\mcalL_{(1/2)\partial\D,\partial\D} = \inset{\ga_1,\ga_2}$. By "conditioning" on $\inset{\ga_1,\ga_2}$ via Palm's formula, the probability that there are no other crossing loops can be bounded below by
    \[
    \exp(-\al \mloop_{N\D, \C^*}((1/2) \partial \D, \partial \D))\cdot \Pb{\armE_{4,2}^{\mcalL_{N \D}}(r,1/2)} \geq c \Pb{\armE_{4,2}^{\mcalL_{N \D}}(r,1/2)}.
    \]
    \item On the event $\armE_{4,2}^{\mcalL_{N \D}}(r,1/2)$, let $\mcalC_1^\D$ (resp. $\mcalC_2^\D$) be the clusters corresponding to $\mcalC_1\setminus \ga_1$ (resp. $\mcalC_2\setminus \ga_2$), realized from loops in $\mcalL_\D$. One can decompose each $\ga_i$ as an excursion $\eta_i$ (chosen arbitrarily if there are several) inside $(1/2)\D$ that intersects $\mcalC_i^\D$ with endpoints $(y_1^i, y_2^i)$, two Brownian paths $\xi_1^i, \xi_2^i$ from $y_1^i$ (resp. $y_2^i$) stopped at their first exit $z_1^i$ (resp. $z_2^i$) of $(3/4)\D$, and a Brownian bridge $\om_i$ from $z_1^i$ to $z_2^i$ in $N\D$. The two pairs of paths $(\xi_1^1, \xi_2^1)$ and $(\xi_1^2, \xi_2^2)$ are non-intersecting, and a technical lemma \cite[Lemma 4.4]{gao_up--constants_2025} (see also \cite[Proposition 4.7]{gao_percolation_2024} for the discrete analogue with random walks) then establishes that with probability uniformly bounded from below one can further assume that the excursions remain at relative distance bounded from below, so that $(y_1^1, y_2^1), (y_1^2, y_2^2)$ are at distance say $\geq 1/10$ from each other.
    \item Finally, each Brownian bridge $\om_i$ can be resampled to remain in a neighborhood of width $1/100$ of the arc $(z_1^i, z_2^i)$ in $(3/4)\partial \D$ (with the two arcs chosen not to intersect), with probability bounded from below uniformly in $N$ since the mass of such bridges that do not surround zero is uniformly bounded as previously explained. The configuration after resampling realizes $\armE_{4,2}^{\mcalL_{\D}}(r,1/2)$, which completes the proof.
\end{enumerate}

The cases of $\armE_{4,1}^{\mcalL_{N \D}}(r,1/2)$ and $\mathrm{F} \in \inset{\armE_2,\armA_4}$ are similar. The only difference for $\armA_4$ is that it can be realized using a loop $\ga \in \mcalL_{(1/2) \partial \D, \partial \D}$ that crosses $\ann{1/2,1}$ twice: in this case it can be decomposed as above, involving two pairs of Brownian paths from $(1/2)\partial \D$ to their first exit of $(3/4)\D$, that are independent conditionally on non-intersection. One can then apply the separation lemma and the resampling procedure exactly as before.\qedhere
\end{proof}

We next prove polynomial decay for the $6$-arm event with exponent strictly greater than $2$. Conjecturally, the sharp exponent is $\xi_6=(144-(\ka-4)^2)/(8\ka)$.

\begin{lemma}\label{lem:6arms}
    For all $\ka \in (8/3,4]$, there exist $\overline{\xi_6}(\kappa)>2$ and $\const_\kappa$ independent of $r$ and $R$ such that for all $0<r<R<1/2$,
    \[
        \Pb{\armE_6(r,R,0)} \leq \const_\kappa \paren{\frac{r}{R}}^{\overline{\xi_6}(\kappa)}.
    \]
\end{lemma}
The idea of the proof is as follows. We explore the annulus in a Markovian way to reveal a four-arm event realized by two loops crossing the annulus. In the complement of the exploration, there must be another loop crossing giving rise to a two-arm event. We can then use the uniform bound on two-arm events, i.e. Lemma~\ref{lem:unif2arm}, to bound this probability. The statement of the lemma then follows with $\overline{\xi_6} = \xi_4 + \overline{\xi_2}$.
\begin{proof}
	
	Consider the path $\ga$ consisting of the segment from $1$ to $R$, and then of the circle $C_{R}(0)$ with counterclockwise orientation, and reparametrize $\ga$ over $[0,1]$. For $t \in [0,1]$, let $\Omega_t=\inset{\ell \in \clek: \ell \cap \ga_t \neq \emptyset}$ and $\mcalF_t = \sigma(\Omega_t)$ the filtration it generates. Then, define the stopping time
	\[
		\tau = \inf \inset{t \in [0,1] \; | \; \exists \ell \neq \ell' \in \Omega_t \text{ both crossing } \ann{r,R}(0)}.
	\]
	Conditionally on $\Omega_\tau$, the rest of $\clek$ is distributed as an independent $\clek$ in each connected component of $\D \setminus \overline{\ga_\tau \cup \bigcup_{\ell \in \Omega_\tau} \fil{\ell}}$: let $D_\tau$ be the connected component of $\D \setminus (\ga_\tau \cup \bigcup_{\ell \in \Omega_\tau} \fil{\ell})$ containing $0$, so that the event $\armE_6(r,R,0)$ can be decomposed as
    \[
    	\armE_6(r,R,0) = \inset{\tau<1} \cup \inset{\armE_2^{D_\tau}(r,R,0)} = \armE_4(r,R,0) \cup \inset{\armE_2^{D_\tau}(r,R,0)},
    \]
    where we used that $\armE_4(r,R,0)$ is equal to $\inset{\tau<1}$.
    The strong Markov property, Lemmas~\ref{lem:4arms} and \ref{lem:unif2arm} imply that
    \begin{align*}
    	\Pb{\armE_6(r,R,0)} &= \E{\ind{\inset{\tau<1}} \Pb{\armE_2^{D_\tau}(r,R,0) | \mcalF_\tau}} \\
	&= \E{\ind{\inset{\tau<1}} \mbbP_{\clek(D_\tau)}\paren{\armE_2^{D_\tau}(r,R,0)}} \\
	&\leq \Pb{\armE_4(r,R,0)} \cdot c \paren{\frac{r}{R}}^{\overline{\xi_2}} \leq c' \paren{\frac{r}{R}}^{\xi_4 + \overline{\xi_2}}. \qedhere
    \end{align*}
\end{proof}

\subsection{Three-loop crossing and bottleneck estimate: Assumption~\ref{assumption} for \texorpdfstring{$\clek$}{CLE}}

The following proposition establishes what we previously called a three-loop crossing estimate (recall Assumption~\ref{assumption}) for $\clek$, $\ka \in (8/3,4]$, and a bottleneck estimate for $\ka<4$. In the former case, the constant $\be_6$ in the proposition is chosen so that it applies to the whole range $\ka \in (8/3,4]$: for a fixed value of $\kappa$, it can be taken slightly larger, but for all applications, such as the modulus of continuity of the uniformizing map (see Corollary~\ref{cor:explicitmod}), this optimization only results in a better multiplicative constant and is irrelevant.

\begin{proposition}\label{prop:armscle}
    The following hold:
    \begin{enumerate}
        \item For all $\kappa \in (8/3,4]$, there exists $\be_6 \in (0,1)$ and a random $J \geq 1$ such that almost surely, for all $z \in \overline{\D}$ and $j \geq J$, there are no three loops $\ell_1,\ell_2,\ell_3$ (possibly one equal to $\partial \D$) crossing $\ann{2^{-j}, 2^{-\be_6j}}(z)$.
        \item For all $\kappa \in (8/3,4] \setminus \inset{4}$, there exist $\be_4=\be_4(\ka) \in (0,1)$ and a random $J \geq 1$ such that almost surely, for all $z \in \overline{\D}$ and $j \geq J$, there is no loop $\ell$ such that $\ell \cap D_{2^{-\be_4 j}}(z)$ has two connected components crossing $\ann{2^{-j}, 2^{-\be_4j}}(z)$.
    \end{enumerate}
\end{proposition}

\begin{proof}
    We proceed by discretization as in the proof of Proposition~\ref{prop:spikyrevisited}. Let $j \geq j_0(\be,\de)$, $\be,\de \in (0,1)$ parameters to be determined later, and define $\Lambda_j$ by
    \[
    \Lambda_j = \Lambda_j^{\bullet} \cup \Lambda_j^{\circ} \cup \Lambda_j^{\partial}
    \]
    where
    \begin{itemize}
        \item $\Lambda_j^{\bullet}\coloneqq 2^{-j-1}\Z^2 \cap (1-2^{-j+\be j-2})\D$
        \item $\Lambda_j^{\circ}\coloneqq 2^{-j-1}\Z^2 \cap \ann{1-2^{-j+\be j-2}, 1-2^{-j+\de \be j-2}}$,
        \item $\Lambda_j^{\partial}$ is a net of points on $\partial \D$ of spacing $2^{-j+\de \be j}$, i.e. such that for all $w \in \partial \D$, there exists $w_i \in \Lambda_j^{\partial}$ such that $\abs{w-w_i} \leq 2^{-j+\de \be j}$.
    \end{itemize}
    Note that
    \[
        \abs{\Lambda_j^{\bullet}} \approx 2^{2j}, \quad \abs{\Lambda_j^{\circ}} \approx 2^{j+\be j}, \quad \abs{\Lambda_j^{\partial}} \approx 2^{j-\de \be j}.
    \]
    Define the "bad event"
    \[
        \armE_6^j = \bigcup_{z \in \Lambda_j^{\bullet}\cup \Lambda_j^{\circ}} \armE_6(2^{-j+2}, 2^{-j+\be j-2},z)
        \cup \bigcup_{w \in \Lambda_j^{\partial}} \armE_4^+(2^{-j+\de \be j +2}, 2^{-j+\be j-2},w)
    \]
    We claim that if $\armE_6^j$ does not occur, then there is no $z \in \overline{\D}$ such that there are three loops (counting $\partial \D$ as a loop) crossing $\ann{2^{-j}, 2^{-j+\be j}}(z)$. Indeed, if $\dist(z, \partial \D)<2^{-j+\de \be j}$, then there exists $w_i \in \Lambda_j^{\partial}$ with $\abs{z-w_i}<2^{-j+ \de\be j+1}$, and any loop crossing $\ann{2^{-j}, 2^{-j+\be j}}(z)$ must also cross $\ann{2^{-j+ \de\be j+2}, 2^{-j+\be j-2}}(w_i)$. If $\dist(z, \partial \D)\geq2^{-j+\de \be j}$, then there exists $z_i \in \Lambda_j^{\bullet}\cup \Lambda_j^{\circ}$ with $\abs{z-z_i}<2^{-j-1}$, and any loop crossing $\ann{2^{-j}, 2^{-j+\be j}}(z)$ must also cross $\ann{2^{-j+2}, 2^{-j+\be j-2}}(z_i)$.
    We now turn to estimating the probability of $\armE_6^j$. If $w \in \Lambda_j^{\partial}$, then immediately
    \[
        \Pb{\armE_4^+(2^{-j+\de \be j +2}, 2^{-j+\be j-2},w)} \leq c_\ka 2^{-(1-\de)\be\xi_4^+ j},
    \]
    by \eqref{eq:4arms+}.
    
    For $z_\bullet \in \Lambda_j^{\bullet}$, one first easily checks that if $\phi_{z_\bullet}$ is the conformal automorphism $w \mapsto (z_\bullet-w)/(1-\overline{z_\bullet} w)$ sending $z_\bullet$ to $0$, then for $r_j=2^{-j+2}, R_j=2^{-j + \be j -2}$,
    \[
	   \phi_{z_\bullet}(D_{2^{-j+2}}({z_\bullet})) \subset D_{2^{-j+8}/\dist(z_\bullet, \partial \D)}(0), \quad D_{2^{-j + \be j-8}/\dist(z_\bullet, \partial \D)}(0) \subset \phi_{z_\bullet}(D_{2^{-j + \be j -2}}(z_\bullet)).
    \]
    By conformal invariance of CLE, this estimate and Lemma~\ref{lem:6arms} therefore imply that 
    \[
        \Pb{\armE_6(2^{-j+2}, 2^{-j+\be j-2},{z_\bullet})} \leq \Pb{\armE_6\left(\frac{2^{-j + 8}}{\dist(z_\bullet, \partial \D)}, \frac{2^{-j + \be j-8}}{\dist(z_\bullet, \partial \D)},0\right)}
        \leq c_\ka' 2^{-\be \overline{\xi_6} j}.
    \]
    For ${z_\circ} \in \Lambda_j^{\circ}$, one first checks that for $\phi_{z_\circ}$ as above,
    \[
	   \phi_{z_\circ}(D_{2^{-j+2}}({z_\circ})) \subset D_{2^{-\de \be j+10}}(0), \quad D_{2^{-4}}(0) \subset \phi_{z_\circ}(D_{2^{-j+\be j-2}}({z_\circ})).
    \]
    By conformal invariance and Lemma~\ref{lem:6arms}, we again obtain in this case that
    \[
        \Pb{\armE_6(2^{-j+2}, 2^{-j+\be j-2},{z_\circ})} \leq \Pb{\armE_6(2^{-\de \be j+10}, 2^{-4},0)}
        \leq c_\ka'' 2^{-\de \be \overline{\xi_6} j}.
    \]

    Altogether, the union bound yields
    \begin{align*}
        \Pb{\armE_6^j} &\leq \abs{\Lambda_j^{\partial}} c_\ka 2^{-(1-\de) \be \xi_4^+ j} + \abs{\Lambda_j^{\bullet}} c_\ka' 2^{-\be \overline{\xi_6} j} + \abs{\Lambda_j^{\circ}} c_\ka'' 2^{-\de \be \overline{\xi_6} j} \\
        &\leq \tilde c_{\ka}(2^{j(1-\de \be -(1-\de)\be\xi_4^+)} + 2^{j(2-\be \overline{\xi_6})} + 2^{j(1+\be -\de \be \overline{\xi_6})})
    \end{align*}
    For the four-arm event, consider $\armA_4^j$ defined exactly as $\armE_6^j$ but with $\armE_6$ (resp. $\armE_4^+$) replaced with $\armA_4$ (resp. $\armA_4^+$), and $\be$ replaced with $\be' \in (2/\xi_4,1)$, when $\kappa<4$ so that this interval is non-empty\footnote{The extra decay of the arm event probabilities on the outer radius, pointed out in Remark~\ref{rem:decayarm}, does not, however, seem to allow this part of the proof to be extended to $\kappa=4$.}. It follows from Lemma~\ref{lem:4arms} that
    \[
        \Pb{\armA_4^j} \leq c_{\ka}(2^{j(1-\de \be' -(1-\de)\be'\xi_4^+)} + 2^{j(2-\be' \xi_4)} + 2^{j(1+\be' -\de \be' \xi_4)}).
    \]
    In both cases, we can choose $(\be,\de)$ (resp. $(\be', \de')$) so that all the exponents are negative. For instance in the second case, write $\xi_4(\ka)=2+\eps(\ka)$ (the first case is identical, writing $\overline{\xi_6}=2+\eps$ for some $\eps>0$ independent of $\kappa$), and choose $\de=5/(5+\eps)$. It is then easily checked that
    \begin{align*}
        1-\de \be' -(1-\de)\be'\xi_4^+ < 0 &\iff \be' \in (\frac{5+\eps}{5+\eps \xi_4^+},1), \\
        1+\be' -\de \be' \xi_4 < 0 &\iff \be' \in (\frac{5+\eps}{5+4\eps},1), \\
        2-\be' \xi_4 < 0 &\iff \be' \in (\frac{2}{2+\eps},1),
    \end{align*}
    which can be simultaneously guaranteed. The $\be_6$ in the statement (resp. $\be_6$) corresponds here to $1-\be$ (resp. $1-\be'$).

    In both cases, we conclude from Borel-Cantelli that a.s. only finitely many bad events occur.
\end{proof}

\subsection{Domain-uniform two-arm bound: proof of Lemma~\ref{lem:unif2arm}}

We finish with the proof of Lemma~\ref{lem:unif2arm}. Recall that for $U \subset \D$ simply connected, $\armE_2^U(r,R,0)$ denotes the event that a loop of a $\clek$ in $U$ intersects both $C_{r}(0)$ and $C_R(0)$, and that the lemma asserts that there exist $\overline{\xi_2}>0$ and $\const>0$ independent of $U,r,R$ such that
\[
\Pb{\armE_2^U(r,R,0)} \leq \const (r/R)^{\overline{\xi_2}} \qquad \text{for all } 0<r<R<1.
\]

The proof is in spirit similar to that of Lemma~\ref{lem:technical}: we couple $\clek$ with a loop soup, so that for a CLE loop to cross many consecutive scales there must either exist a long loop or a cluster of small loops crossing each scale. In Lemma~\ref{lem:technical}, the parameter we could adjust to get exponential decay was the number of crossings: here it is fixed to one, but we can increase the aspect ratio of scales to obtain exponential decay.

\begin{proof}[Proof of Lemma~\ref{lem:unif2arm}]
    Let $\al=\al(\ka)\leq1/2$, and couple $\clek(U)$ with a Brownian loop soup $\mcalL_U$ of intensity $\al \mloop_U$. 
    
    First notice that it suffices to prove the estimate when $R=2^{-kq}, r=2^{-(k+n)q}$, for some $q>1$ to be fixed below and some $k,n \in \N$.
    Indeed, suppose the result holds in this case. Then for $0<r<R<1$ arbitrary we choose $k$ so that $2^{-qk}\leq R<2^{-q(k-1)}$, and let $n$ be the largest integer such that $2^{-q(k+n)}\geq r$. A loop meeting both $C_r$ and $C_R$ also meets $C_{2^{-q(k+n)}}$ and $C_{2^{-qk}}$, while
    \[
        n\geq \frac{\log(R/r)}{q\log(2)}-2.
    \]
    Applying the claim for dyadic scales (and changing the multiplicative constant) gives the desired bound
    \[
    \Pb{\exists\,\om\in\cle_\ka(U):
    \om\cap C_r\neq\emptyset,\ \om\cap C_R\neq\emptyset}
    \leq c\exp\left(- q \overline{\xi_2}\log(2) \paren{\frac{\log(R/r)}{q\log(2)}-2}\right)
    =c' \paren{\frac{r}{R}}^{\overline{\xi_2}}.
    \]

    So it remains to prove the claim for dyadic scales. For $0 \leq j \leq n+2$, let
    \[
        r_j = 2^{-q(j+k-1)}, \quad C_j = C_{r_j}(0), \quad A_j = \ann{r_{j+1}, r_{j}}(0), \quad A_j^* = \ann{r_{j+2}, r_{j-1}}(0).
    \]
    We proceed analogously to the proof of Lemma~\ref{lem:technical}.
    Let
    \[
        \mcalL_j^{\text{loop}}=\inset{l \in \mcalL_U: l \cap C_{j} \neq \emptyset, l \cap C_{j+1} \neq \emptyset, \fil{l} \not \supset C_{j+1}} = \mcalL(\mcalC_j)
    \]
    be the loops of $\mcalL_U$ lying in the set $\mcalC_j$ of single loops crossing $C_{j+1}$ and $C_{j}$, but whose outer boundary does not surround $C_{j+1}$. Finally, let $\mcalL^{\text{loop}} = \bigcup_{j=1}^{n} \mcalL_j^{\text{loop}}$, $\mcalL_j' = \inset{l \in \mcalL_U \setminus \mcalL^{\text{loop}} : l \subset \ann{r_{j+1}, r_{j-2}}(0)}$ and consider
    \[
        \mcalL_j^{\text{clust}} \coloneqq \inset{\text{clusters in } \mcalL_j' \text{ crossing } C_{j}, C_{j+1}}.
    \]
    For a cluster of loops in $\mcalL_U$ to cross $C_0$ and $C_n$ but not surround $C_n$, it needs to cross $C_{j}$ and $C_{j+1}$ for each $j$. At each such scale, the loops that witness the crossing\footnote{We can work on the complement of the zero-probability event that the boundary of a cluster crosses $C_{j}$ and $C_{j+1}$, but the cluster itself does not, as explained in Subsection~\ref{subsec:cle}.} intersect $A_j$: either they all remain in $A_j^*$ in which case $\mcalL^{\text{clust}}$ contains a crossing, or there is a loop that intersects $C_{j-1}$ and $C_{j}$, or $C_{j}$ and $C_{j+1}$, or $C_{j+1}$ and $C_{j+2}$.
    Therefore,
    \begin{align}
        \armE_2^U(r,R) &\subset \bigcap_{j=1}^{n} \paren{\inset{\abs{\mcalL_j^{\text{clust}}} \geq 1} \cup \inset{\sum_{t=-1}^1 \abs{\mcalL_{j+t}^{\text{loop}}}\geq1}} \nonumber\\
        &\subset \inset{\sum_{j=1}^n \ind{\mcalL_j^{\text{clust}} \neq \emptyset} \geq \de n} \cup \inset{\sum_{j=0}^{n+1} 3\abs{\mcalL_j^{\text{loop}}} \geq (1-\de)n}, \label{eq:E2}
    \end{align}
    with $\de\in(0,1)$ to be determined later.
    
    We first bound the probability of the second event via an explicit PPP computation. Let $\mcalC_{j,j+s}$ denote the set of loops that intersect $C_j$ and $C_{j+s}$ but do not surround $C_{j+s}$. By Lemma~\ref{lem:decayloopmeas}, there exist $\tilde \const, \beta$ (independent of $U$) such that
    \[
        \mloop_U(\mcalC_{j,j+s}) \leq \mloop_\D(\mcalC_{j,j+s}) \leq \tilde \const e^{- \be q s}.
    \]
    We may thus compute, as in the proof of Lemma~\ref{lem:technical}, with the formula for the Laplace transform of functionals of Poisson point processes \cite[Section 3.2]{alma991057930849506011}:
    \begin{align*}
        \E{\exp(t\sum_{j=0}^{n+1} \abs{\mcalL_j^{\text{loop}}})} &\leq \exp(\al \sum_{s=1}^n (e^{ts}-1) \sum_{j=0}^{n-s+1} \mloop_U(\mcalC_{j,j+s})) \\
        &\leq \exp(\al \tilde \const \sum_{s=1}^n e^{ts}\sum_{j=0}^{n-s+1} e^{- \be q s}),
    \end{align*}
    where we used Lemma~\ref{lem:decayloopmeas} to bound the loop measure term in the second inequality. Choosing $t=\be q /2$, this is bounded by
    \begin{align*}
        \leq \exp(\al \tilde \const \sum_{s=1}^n e^{\be q s/2} n e^{-\be q s}) \leq \exp(\al \tilde \const n \frac{e^{-\be q/2}}{1-e^{-\be q/2}}).
    \end{align*}
    Thus by Markov's inequality we conclude that
    \begin{equation}\label{eq:Lloop}
        \Pb{\sum_{j=1}^n \abs{\mcalL_j^{\text{loop}}} \geq n(1-\de)/3} \leq e^{-\be q n(1-\de)/6} \exp(\al \tilde \const n \frac{e^{-\be q/2}}{1-e^{-\be q/2}}).
    \end{equation}

    To bound the probability of the first event in \eqref{eq:E2}, observe that for any integer $1 \leq j \leq n-s$, $\mcalL_j^{\text{clust}}$ is measurable w.r.t. the loops entirely contained in $A_j^*$. Since $A_{j+s}^* \cap A_j^*=\emptyset$ for any integer $s >2$, it follows that $\mcalL_{j}^{\text{clust}}$ and $\mcalL_{j+s}^{\text{clust}}$ are independent. Furthermore, by scale invariance and monotonicity of the crossing event,
    \begin{align*}
        \Pb{\mcalL_{j}^{\text{clust}} \neq \emptyset} &\leq \Pb{\cross{\mcalL_{U \cap \ann{2^{-q(j+1+k)}, 2^{-q(j-2+k)}}}}{C_{2^{-q(j+k)}}, C_{2^{-q(j-1+k)}}}} \\
        &\leq \Pb{\cross{\mcalL_{\ann{2^{-q(j+1+k)}, 2^{-q(j-2+k)}}}}{C_{2^{-q(j+k)}}, C_{2^{-q(j-1+k)}}}} \\
        &= \Pb{\cross{\mcalL_{\ann{2^{-3q}, 1}}}{C_{2^{-2q}}, C_{2^{-q}}}} \\
        &\leq \Pb{\cross{\mcalL_{\D}}{C_{2^{-2q}}, C_{2^{-q}}}}.
    \end{align*}
    By \cite[Theorem 1.3]{jego_crossing_2025}, this last quantity converges to a number in $(0,1)$ as $q \to \infty$ (called $f_\infty(2)$ therein), and is in particular bounded away from $1$ by some $p<1$ for all $q$. We can now control the probability that more than a proportion $p$ of the sets $(\mcalL_j^{\text{clust}})_{j=1}^{n}$ are non-empty using Hoeffding's inequality. Indeed, for $\de>p$, as the scales $j$ and $j+3$ are independent, we can apply Hoeffding's inequality to obtain
    \begin{align*}
        \Pb{\sum_{j=1}^{\lfloor n/3 \rfloor} \ind{\mcalL_{3j}^{\text{clust}} \neq \emptyset} \geq \de (n/3)} \leq e^{-2(\de-p)^2 n/3}. 
    \end{align*}
    We deduce that
    \begin{align}
        \Pb{\sum_{j=1}^n \ind{\mcalL_j^{\text{clust}} \neq \emptyset} \geq \de n} &\leq \sum_{m=1}^3 \Pb{\sum_{j=0}^{\lfloor (n-m)/3 \rfloor} \ind{\mcalL_{3j+m}^{\text{clust}} \neq \emptyset} \geq (\de/3)n} \leq 3 e^{-2(\de-p)^2 n/3}. \label{eq:Lclust1}
    \end{align}
    
    Given this $\de$, choose $q$ large enough so that the right-hand side of \eqref{eq:Lloop} is $\leq \exp(- \be q n (1-\de)/10)$. We conclude from \eqref{eq:E2} that
    \begin{align}
        \Pb{\armE_2^U(r,R)} &\leq \Pb{\sum_{j=1}^n \ind{\mcalL_j^{\text{clust}} \neq \emptyset} \geq \de n} + \Pb{\sum_{j=1}^n \abs{\mcalL_j^{\text{loop}}} \geq (1-\de) n/3} \nonumber\\
        &\leq 3 e^{-2(\de-p)^2 n/3} + e^{- \be q n (1-\de)/10} \leq C_p 2^{-qn\overline{\xi_2}} =C_p (r/R)^{\overline{\xi_2}} \label{eq:E2prob}
    \end{align}
    with the choice
    \[
        \overline{\xi_2} = \min \paren{\frac{2(\de-p)^2}{3 q \log(2)}, \frac{\be (1-\de)}{10 \log(2)}}. \qedhere
    \]
\end{proof}

\appendix

\section{Fat sets}
\label{app:fat}
    \begin{proof}[Proof of Lemma~\ref{lem:fatcrosssize}]
        Consider three such $K_i$ crossing $\ann{r,1}$ and suppose for contradiction that $\min_{i=1,2,3}\tau_i \geq 1/3+\de$. Since $K_i$ is connected and crosses $\ann{r,1}$, we may take $z_i\in K_i$ with $\abs{z_i}=r$; then $D_{1/2-r}(z_i)\subset D_{1/2}(0)$, and the sets $K_i\cap D_{1/2-r}(z_i)$, $i=1,2,3$, are pairwise disjoint because the $K_i$ are. Since $1/2-r \leq \diam(K_i)/2$, fatness of $K_i$ implies
        \[
            \area(K_i \cap D_{1/2-r}(z_i)) \geq \tau_i \area(D_{1/2-r}(z_i)) \geq (1/3 + \de) (1/2-r)^2 \pi.
        \]
        On the other hand, 
        \[
            \area(D_{1/2}(0)) \geq \sum_{i=1}^3 \area(K_i \cap D_{1/2-r}(z_i)),
        \]
        which implies
        \[
            \inv{4}\pi \geq (1+3\de)(1/2-r)^2 \pi,
        \]
        which is clearly violated if $r<r_*$ is small enough.
    \end{proof}

\section{Proof of Lemmas~\ref{lem:1disk} and~\ref{lem:2disks}}\label{app:proofclaim}

\begin{proof}[Proof of Lemma~\ref{lem:1disk}]
    In the first case, write $e^{i \theta_1}, e^{i \theta_2}$ with $0 \leq \theta_1 < \theta_2 < \theta_1+2\pi$ for the endpoints of $\eta$, and concatenate $\eta$ with the circular arc $(e^{i \theta_1}, e^{i \theta_2})$. The resulting curve $\eta'$ is closed and surrounds $u,v$, so that
    \[
        \diam(\eta) + \length((e^{i \theta_1}, e^{i \theta_2})) = \diam(\eta) + \theta_2-\theta_1 \geq \diam(\eta') \geq \abs{u-v}.
    \]
    But if $\theta_2-\theta_1 \leq \pi$, then $\diam(\eta) \geq \abs{e^{i \theta_1}- e^{i \theta_2}}=2 \sin((\theta_2-\theta_1)/2)\geq (\theta_2-\theta_1)/\pi$, and the previous inequality implies that $\diam(\eta)\geq \abs{u-v}/5$. If $\theta_2-\theta_1 > \pi$, then since $\eta'$ doesn't contain $0$ in its interior we must have $\diam(\eta) \geq 1$, and using $\abs{u-v}\leq 2$ also gives the conclusion.

    In the second situation, if $\eta$ separates $u,v$ from $\infty$ in $\C \setminus D$, join its endpoints by a segment to get a closed curve $\eta'$. Its diameter is the same as that of $\eta$ and we get
    \[
        \diam(\eta)=\diam(\eta')\geq\abs{u-v}.\qedhere
    \]

\end{proof}

\begin{proof}[Proof of Lemma~\ref{lem:2disks}]
\begin{figure}[!ht]
	   \centering
	   \includegraphics[scale=0.6]{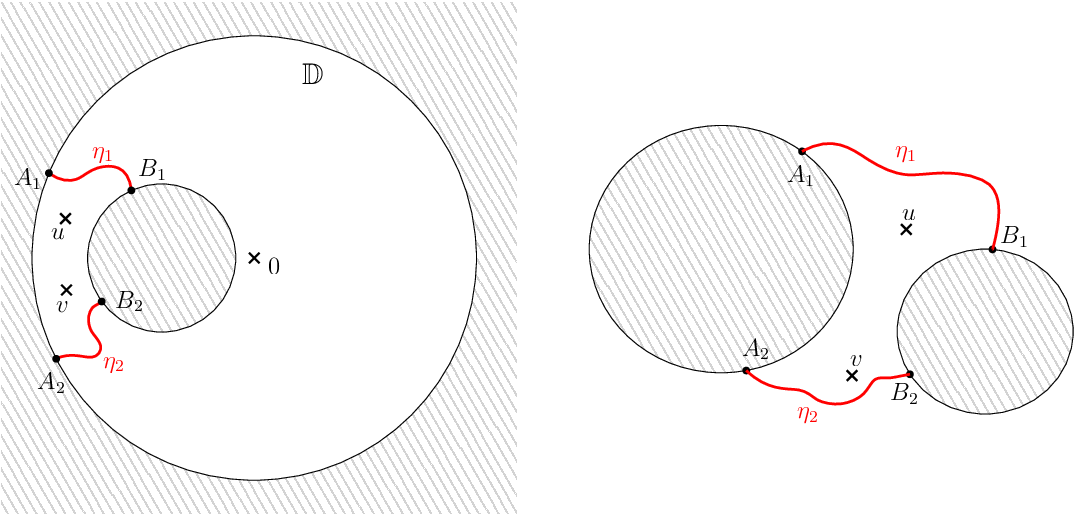}
     \caption{Quantities involved in the proof of Lemma~\ref{lem:2disks}.}
     \label{fig:2disks_labels}
\end{figure}
\vspace{0.1in}

    In the first case, call $A_i \in\partial \D, B_i \in \partial D$ the endpoints of $\eta_i, i=1,2$, such that $\partial \D \cup \partial D \cup \eta_1\cup\eta_2$ separates $u,v$ from $0$ in $\D \setminus D$. In particular, we may join $B_1,B_2$ by the shortest arc between these points in $\partial D$, and $A_1,A_2$ by one of the two arcs in $\partial \D$, such that we obtain a closed curve $\eta'$ which contains $u,v$ in its interior. As such, $\length(\eta') \geq \abs{u-v}$, and in particular
    \begin{equation}\label{eq:leta}
         \diam(\eta_1) + \diam(\eta_2) + \length((A_1,A_2)) + \length((B_1,B_2)) \geq \length(\eta') \geq \abs{u-v}.
    \end{equation}
    If $\length((A_1,A_2)) \geq \pi$, then $\diam(\eta_1 \cup (B_1,B_2)\cup \eta_2) \geq 2$ since $\eta'$ doesn't contain $0$ in its interior, so that $\max(\diam(\eta_1),\diam(\eta_2))\geq 1/5$ given that $\length((B_1,B_2))<\pi/2$, and using $\abs{u-v}\leq 2$ concludes with $c=1/32$. If $\length((A_1,A_2)) < \pi$, then
    \begin{align}\label{eq:AB}
        \length((A_1,A_2)) &\leq 4 \abs{A_1-A_2} \\
        \length((B_1,B_2)) &\leq 4 \abs{B_1-B_2},
    \end{align}
    with the second inequality implied from the choice that $(B_1,B_2)$ is the closest arc between $B_1$ and $B_2$.
    We now claim that we can find $\const$ such that
    \begin{align}
        \diam(\eta_1) + \diam(\eta_2)& \geq \const(\abs{A_1-A_2}^2 + \abs{B_1-B_2}^2) \label{eq:leta2}\\
        &\geq \frac\const{16}(\length((A_1,A_2))^2 + \length((B_1,B_2))^2).\nonumber
    \end{align}
    The conclusion of the claim would follow as then, assuming without loss of generality that $\diam(\eta_1) \geq \diam(\eta_2)$, squaring \eqref{eq:leta} yields
    \begin{align*}
        \inv{4}\abs{u-v}^2 &\leq 2\diam(\eta_1)^2 + \length((A_1,A_2))^2 + \length((B_1,B_2))^2 \\
        &\leq 2\diam(\eta_1)^2 + \frac{32}{\const} \diam(\eta_1).
    \end{align*}
    If $\diam(\eta_1)\geq 1$ then trivially $\diam(\eta_1) \geq \abs{u-v}^2/4$; otherwise, we conclude that $\diam(\eta_1) \geq \abs{u-v}^2/(8+128/\const)$ and the claim follows. It thus remains to establish \eqref{eq:leta2}: since $\eta_i$ connects $A_i$ and $B_i$, it is enough to find $\const$ such that
    \begin{align}\label{eq:leta3}
        \abs{A_1-B_1} + \abs{A_2-B_2} &\geq \const(\abs{A_1-A_2}^2 + \abs{B_1-B_2}^2).
    \end{align}
    Write $z,r$ for the center, resp. radius of $D$, and let $\psi_j$ be s.t. $B_j = z + r e^{i\psi_j}, j=1,2$. We compute
    \[
        \abs{B_1-B_2}^2 =r^2 \abs{e^{i \psi_1} - e^{i \psi_2}}^2 \leq 2 r^2 (\abs{e^{i \psi_1} +1}^2 + \abs{e^{i \psi_2}+1}^2) = 4 r^2 (2 + \cos(\psi_1) + \cos(\psi_2)).
    \]
    On the other hand,
    \[
        1 - \abs{B_j}^2 = 1- \abs{z}^2 +2r\abs{z} \cos(\psi_j) - r^2 \geq 2r^2 + 2r\abs{z} \cos(\psi_j) \geq 2r^2(1+ \cos (\psi_j))
    \]
    using $\abs{z}\leq 1-r$ and $r<1/2$. Since $\abs{B_j} \leq 1$, $1 - \abs{B_j} \geq (1 - \abs{B_j}^2)/2$ and we obtain that
    \[
        \abs{A_1-B_1} +\abs{A_2-B_2} \geq 1 - \abs{B_1} + 1 - \abs{B_2} \geq \abs{B_1-B_2}^2/4.
    \]
    The triangle inequality entails that
    \[
    \abs{A_1-A_2}^2 \leq 2(\abs{A_1-B_1}+\abs{A_2-B_2})^2 + 2 \abs{B_1-B_2}^2 \leq 16(\abs{A_1-B_1}+\abs{A_2-B_2})
    \]
    and \eqref{eq:leta3} follows.
    
    In the second case, one straightforwardly adapts the same argument and is required to prove \eqref{eq:leta3} in the case that $A_1,A_2 \in \partial D$, $B_1,B_2 \in \partial D'$. This crucially uses the fact that $D,D' \subset \D$. Write $z,z',r,r'$ for the centers, resp. radii of $D$ and $D'$, translate and rotate the plane so that $z=0$ and $z' \in \R_+$, and let $A_j = z + re^{i \psi_j}, B_j = z' + r'e^{i \theta_j}$. Proving an inequality of the form \eqref{eq:leta3} again implies the claim in the same way. We compute directly
    \[
        \abs{A_{j}-B_{j}} \geq \abs{\Re(A_{j})-\Re(B_{j})} = z' + r'\cos(\theta_j) - r\cos(\psi_j) \geq r'(1+\cos(\theta_j)) + r(1-\cos(\psi_j))
    \]
    from $z' \geq r+r'$, as well as
    \begin{align*}
        \abs{A_1-A_2}^2 &\leq r^2\abs{e^{i \psi_{1}}-e^{i \psi_2}}^2 \leq 4r^2((1-\cos(\psi_1)) + (1-\cos(\psi_2))), \\
        \abs{B_1-B_2}^2 &\leq (r')^2\abs{e^{i \theta_{1}}-e^{i \theta_2}}^2 \leq 4(r')^2((1+\cos(\theta_1)) + (1+\cos(\theta_2))),
    \end{align*}
    from which \eqref{eq:leta3} holds with $\const=1/4$.
\end{proof}

\section{Travelling outside of a connected compact set: generalization of Lemma~\ref{lem:1disk}}
\label{app:lem1diskgen}

Here we show a generalization of Lemma~\ref{lem:1disk}, consisting of a (domain-dependent) bound on the diameter of crosscuts in the complement of a simply connected (in particular connected and locally connected) non-degenerate compact set in terms of the diameter of the smallest connected component of their complement. This generalization implies Corollary~\ref{cor:uniffatsets}, which extends our uniformization results to carpets whose complementary components are homotheties of a simply connected (non-degenerate) fat set (not necessarily a disk).

\begin{lemma}
    Let $Q$ be a simply connected non-degenerate compact set and $U=\C \setminus Q$. There exists a continuous increasing map $g:[0,+\infty) \to [0,+\infty)$ with $g(0)=0$ such that for all $u,v \in \overline{U}$ and $\eta \subset U$ a path with endpoints on $\partial U$ that separates $u,v$ from $\infty$ in $U$,
    \[
        \diam(\eta) \geq g(\abs{u-v}).
    \]
\end{lemma}

\begin{proof}
    The simply connected assumption on $Q$ implies by classical topology that $\hat \C \setminus Q$ is simply connected: by the Riemann mapping theorem and Carathéodory's theorem, this means that $\partial U = \partial Q$ can be parametrized by a curve $\ell$. Let also $\de<\abs{u-v}/2$ be such that whenever $a,b \in \partial Q$ are s.t. $\abs{a-b}<\de$, then there is an arc $\tilde \ell$ of $\ell$ joining $a$ and $b$ with diameter $\leq \de$.

    Now for any path $\eta \subset U$ with endpoints $x,y$ on $\partial U$, either $\abs{x-y}\geq \de$ in which case $\diam(\eta)>\de$, or $\abs{x-y}<\de$ in which case $\eta \cup \tilde \ell$ separates $u,v$ from $\infty$ and
    \[
        \diam(\eta)+\diam(\tilde \ell) \geq \diam(\eta \cup \tilde \ell) \geq \abs{u-v}.
    \]
    which implies $\diam(\eta)\geq \abs{u-v}-\diam(\tilde \ell) \geq \abs{u-v}/2$.
\end{proof}

\bibliography{references.bib}
\bibliographystyle{alpha}
\end{document}